\documentclass[11pt]{article}
\usepackage[dvipsnames]{xcolor}
\usepackage{amsmath,amssymb,amsfonts}
\usepackage{amsthm}
\usepackage{bm}
\usepackage{geometry}
\usepackage[hidelinks]{hyperref}
\hypersetup{pdftitle={Aliasing in Spherical Needlet Analysis},
  pdfauthor={Claudio Durastanti and Francesco Mari}}
\usepackage{graphicx,subcaption}
\usepackage{authblk}

\title{Aliasing in Spherical Needlet Analysis}

\author[1]{C.~Durastanti\thanks{Corresponding author.
  \href{mailto:claudio.durastanti@uniroma1.it}%
  {\texttt{claudio.durastanti@uniroma1.it}}}}
\author[2]{F.~Mari}
\affil[1]{Dipartimento di Scienze di Base e Applicate per l'Ingegneria,
  Sapienza Universit\`a di Roma}
\affil[2]{Dipartimento di Scienze Statistiche,
  Sapienza Universit\`a di Roma}

\date{December 23, 2026}

\theoremstyle{plain}
\newtheorem{theorem}{Theorem}
\newtheorem{lemma}[theorem]{Lemma}
\newtheorem{proposition}[theorem]{Proposition}
\newtheorem{corollary}[theorem]{Corollary}

\theoremstyle{definition}
\newtheorem{condition}[theorem]{Condition}

\newtheorem{remark}{Remark}

\begin{document}

\maketitle

\begin{abstract}
We study the structural and statistical effects of sampling in spherical needlet analysis. We express quadrature errors in the coefficients through the difference between discrete and continuous needlet Gram matrices.
This representation and the bias formula use positive center cubatures exact through twice the maximal needlet degree at each level. 
For the uniform spherical grid, combining Gauss--Legendre colatitudes with equispaced longitudes, we decompose this correction into primary and secondary aliases and identify their cancellation mechanisms. We give sufficient sampling conditions for exact recovery of the coefficients of band-limited fields and for vanishing of individual aliasing blocks. Two-sided operator norm bounds describe the correction near the block exactness threshold, while spatial localization estimates quantify its decay with the distance between needlet centers.
For centered real isotropic fields with finite variance and zero monopole, we derive an exact expression for the needlet band-power bias. For any finite sampling rule with real weights that integrates constants exactly, the bias is nonnegative and proportional to the total mean squared coefficient error. For power-law angular spectra, we obtain sharp rates for the absolute and relative biases on sufficiently resolved uniform grids. Comparison with equiangular and HEALPix sampling distinguishes grid-specific cancellation from spatial localization under weight regularity.
\end{abstract}

\section{Introduction}

Needlet frames are widely used in the statistical analysis of spherical
data, with notable applications to Cosmic Microwave Background (CMB)
radiation (see, among others,~\cite{planck2018I,mpbb08,rudjord1}), geophysical
measurements (see~\cite{pesenbook}), and related problems
(cf.~\cite{carronduque24,dur26b,dmt24}). Their appeal rests on the simultaneous
concentration in spherical harmonic frequency and angular position
(see~\cite{npw2,npw1}).
Needlet coefficients, defined as
\begin{equation}\label{eq:needlet_coefficients}
\beta_{j,k}=\langle T,\psi_{j,k}\rangle_{L^2(\mathbb{S}^2)}=\int_{\mathbb S^2}T(x)\overline{\psi_{j,k}}(x)  dx,
\end{equation}
are indexed by a resolution scale $j\geq0$ and a spatial center
$\xi_{j,k}$ on the sphere. The needlet $\psi_{j,k}$ concentrates its
energy on harmonics of degree around $2^j$ and is spatially concentrated
near $\xi_{j,k}$.

In the needlet literature, discretization enters at two levels. First, the construction of the
frame requires cubature points and positive weights, whose existence is guaranteed
by~\cite{npw1,npw2}, e.g.\ through maximal $\epsilon$-nets (see~\cite{bkmpAoS,bkmpBer}).
An important advance is proposed by~\cite{brauchart24}, which replaces exact
construction cubatures by Quasi Monte Carlo (QMC) designs and develops an error analysis
for the resulting generalized needlets, including hybrid constructions that retain classical
needlets at coarser levels. This provides a systematic approximation framework beyond
polynomially exact cubature and is a key antecedent of the present study.
Second, the coefficients must be computed from data. Fully discrete needlet approximations,
obtained by replacing the coefficient integrals with a second quadrature rule, were
introduced in~\cite{wlsw17}, where they are shown to coincide with filtered
hyperinterpolation~\cite{sloanwomersley12} and to attain the optimal $L^p$ rates for Sobolev functions
when the rule is exact up to degree $3\cdot 2^{J-1}-1$ in their scale convention; the analysis is extended
to isotropic random fields in~\cite{legia17}. The effect of working on a pixelized
grid was raised in~\cite{bkmpAoS} and addressed through simulations.
The approximation results in~\cite{wlsw17,legia17,brauchart24} concern reconstruction of the field.
Here we study the effect of sampling on individual needlet coefficients and on the
band power estimated from them. Exact quadrature for all products of needlets at level
$j$ does not by itself guarantee exact recovery of the coefficients at that level.
Finer scales of the field can still contribute to the sampling error.

Our main scheme is the uniform spherical grid with $S$ Gauss--Legendre nodes in colatitude and $2Q$
equispaced longitudes. For spherical harmonic regression through degree $d<\min(S,Q)$,
this grid with normalized quadrature weights has the same information matrix as the uniform
distribution on the sphere (Lemma~\ref{lem:grid_exactness}). The resulting approximate design
is therefore optimal for Kiefer's $\Phi_p$-criteria, $p\in[-\infty,1)$~\cite[Theorem~2.1]{dettemelas}.
The $S$-node Gauss--Legendre rule is exact through degree $2S-1$ in the cosine of the
colatitude~\cite[Theorem~3.4.1]{szego}. For equiangular
sampling and the associated sampling theorem, see~\cite{driscollhealy}.

Suppose the needlet centers at each level $j$ carry positive cubature weights exact
through degree $2L_j$, where $L_j=2^{j+1}-1$. The centers need not lie on the sampling
grid. For $Q\geq S$, however, we construct nested sets of such centers on the grid
at all levels with $2^{j+1}\leq S$ (Proposition~\ref{prop:nested_positive}).

Let $\Gamma_{S,Q}$ and $G$ denote the discrete and continuous needlet Gram matrices.
Their difference $\Delta_{S,Q}=\Gamma_{S,Q}-G$ records the quadrature errors for products
of needlets. For an isotropic field of finite variance with zero monopole, the sampled
and exact coefficient vectors at level $j$ satisfy, in mean square,
\[
 \widetilde{\boldsymbol\beta}_j-\boldsymbol\beta_j
 =\sum_{j'\geq0}\Delta_{S,Q}^{(j\to j')}\boldsymbol\beta_{j'} .
\]
Each term gives the contribution of a source level $j'$ to the error at the target level
$j$ (Section~\ref{subsec:needlet_coupling_structure}). This representation links the
harmonic aliasing studied in~\cite{durastanti26,durpat19,LiNorth} to three questions.

\medskip\noindent\textit{When does aliasing vanish?}\enspace
A block vanishes if and only if the sampling rule reproduces all harmonic inner products
selected by the two needlet windows (Proposition~\ref{prop:isometric_reduction}).
On the uniform grid, this holds whenever $S,Q\geq2^j+2^{j'}$ (Lemma~\ref{lem:grid_exactness}).
To recover the coefficients at level $j$, we must account for the contributions of
\emph{all} source levels. For a field band-limited at degree $\ell_{\max}$, taking
$S,Q>\ell_{\max}$ recovers the full harmonic band~\cite[Theorem~4]{durpat19} and hence
every needlet level supported in it. A single level may require fewer samples
(Theorem~\ref{thm:bandlimited_recovery} and Remark~\ref{rem:bandlimited_sharp}).

For $2^{j+1}\leq S$, Theorem~\ref{thm:final_needlet_coupling} separates primary and
secondary aliases. Increasing $Q$ to at least $S$ eliminates the secondary aliases,
while primary aliases with zero longitudinal shift are independent of $Q$.
The direct equiangular quadrature rules in Section~\ref{subsec:equiangular} retain
longitudinal phase cancellation but have lower colatitudinal exactness. On this grid we distinguish direct quadrature from the exact transform
of~\cite{mcewenwiaux}.

\medskip\noindent\textit{How large is the residual error, and where is it concentrated?}\enspace
For $j,j'\geq1$, write $\nu=2^j+2^{j'}-S$ for the shortfall in colatitudes relative
to the exactness threshold. If the needlet window $b$ is positive on $(1/2,2)$, one
missing colatitude ($\nu=1$) suffices to make the block nonzero, however large $Q$ is.
Theorem~\ref{thm:two_sided} bounds the operator norm of the block from above and below
in terms of the behavior of $b$ near the edge of its support. For $Q\geq S$ and $b$
nonincreasing on $[1,2]$, these bounds agree up to absolute constants throughout
$1\leq\nu\leq2^{\min(j,j')}$. For the standard window and $j=j'$ this gives
$\|\Delta_{S,Q}^{(j\to j)}\|_{\mathrm{op}}\asymp\exp(-2^j/\nu)$
uniformly in $j$ and $\nu$ (Remark~\ref{rem:standard_window}).

On HEALPix~\cite{gorski_healpix}, the block norm has order $N_{\mathrm{side}}^{-2}$
for fixed $j,j'\geq1$ and stays bounded away from zero when both $2^j$ and $2^{j'}$
are comparable to $N_{\mathrm{side}}$ and do not exceed it. Both conclusions hold for
exact center cubatures and for equal-weight pixel centers
(Propositions~\ref{prop:healpix_fixed} and~\ref{prop:healpix_growing}).

All three sampling schemes preserve spatial localization. Under the weight and resolution
assumptions of Theorem~\ref{thm:localization} and Proposition~\ref{prop:universal_localization},
the entrywise bounds decay with the geodesic distance $D$ between centers as
$(1+2^{\min(j,j')}D)^{-M}$ for every integer $M\geq1$.

\medskip\noindent\textit{How does aliasing affect needlet band power?}\enspace
Consider a centered real isotropic field of finite variance with $C_0=0$.
We keep the positive, exact center cubatures specified above and allow any finite
sampling rule with real weights summing to $4\pi$. Summing over the centers cancels
the expected cross term between the exact coefficients and their errors.
By Proposition~\ref{prop:ps_bias_exact}, the aliasing bias at level $j$ is therefore
proportional to the total mean squared coefficient error,
\[
 \frac{1}{4\pi}\left(\mathbb E\|\widetilde{\boldsymbol\beta}_j\|^2
                 -\mathbb E\|\boldsymbol\beta_j\|^2\right)
 =\frac{1}{4\pi}\,\mathbb E\bigl\|\widetilde{\boldsymbol\beta}_j-\boldsymbol\beta_j\bigr\|^2
 \geq 0 .
\]
On the uniform grid, if
$C_\ell\asymp\ell^{-\alpha}$ for $\ell\geq1$ with $\alpha>2$ and $Q\geq S\geq3\cdot2^j$,
the absolute and relative biases have exact orders $4^jS^{-\alpha}$ and
$(2^j/S)^\alpha$, respectively (Propositions~\ref{prop:ps_bias_rate}
and~\ref{prop:ps_bias_sharp}\,(c)).

\medskip\noindent\textbf{Plan of the paper.}\enspace
Sections~\ref{sec:background} and~\ref{sec:construction} introduce the sampling grid
and construct nested needlet centers. Section~\ref{sec:coupling} analyzes the aliasing
blocks. Section~\ref{sec:random_fields} treats exact recovery and band-power bias,
and Section~\ref{sec:comparison} compares sampling schemes.
Section~\ref{sec:numerical} presents numerical results. Section~\ref{sec:conclusions}
discusses open problems and extensions to higher-dimensional spheres~\cite{durpat19}
and spin fields~\cite{durastanti26,gelmar,gelmar2010}.
Appendix~\ref{app:examples} illustrates the sampling geometry, contains the formal statements and proofs for HEALPix and equiangular sampling, and reports numerical
checks. To make the paper easier to read, the proofs of the auxiliary lemmas and of Corollaries~\ref{cor:operator_norm}, \ref{cor:explicit_window} and~\ref{cor:ps_bias} are collected in Appendix~\ref{app:auxiliary}.

\section{Background}\label{sec:background}

\subsection{Harmonic analysis of random fields on the sphere}

Before starting, we introduce some notation that is used throughout the paper.
For two positive sequences or functions $f$ and $g$ depending on a
parameter, such as $\ell$, $j$, or $S$, we write $f\lesssim g$ if
$f\leq C\,g$ for a constant $C<\infty$ independent of the parameter, and
$f\asymp g$ if there exist constants $0<c\leq C<\infty$, independent of the
parameter, such that $c\,g\leq f\leq C\,g$; we write $f\approx g$
when equality holds up to a constant factor that we do not track explicitly.

Let $\mathbb{S}^{2}$ denote the unit sphere in $\mathbb{R}^{3}$ endowed with the usual rotation--invariant surface measure $dx$, and let $L^{2}(\mathbb{S}^{2}) = L^{2}(\mathbb{S}^{2},dx)$ denote the Hilbert space of square--integrable functions on the sphere with respect to this measure. Points on the sphere can be conveniently described in spherical angular coordinates
\[
x=(\vartheta,\varphi),
\]
where $\vartheta\in[0,\pi]$ denotes the colatitude and $\varphi\in[0,2\pi)$ denotes the longitude. In these coordinates, the surface element is
\begin{equation}\label{eq:measure}
dx=\sin\vartheta\, d\vartheta\, d\varphi .
\end{equation}

A central tool for the analysis of functions and random fields on the sphere is the system of spherical harmonics
$\{Y_{\ell,m}:\ell \ge 0; m=-\ell,\ldots,\ell\}$, which forms an orthonormal basis of $L^{2}(\mathbb{S}^{2})$ (see, for example, \cite{atkinson,MaPeCUP,yadrenko}). The spherical harmonics are functions of the angular coordinates $(\vartheta,\varphi)$ and can be written as
\begin{equation}\label{eq:spherical_harmonics}
Y_{\ell,m}(\vartheta,\varphi)
=
c_{\ell,m}\,P_{\ell,m}(\cos\vartheta)\,e^{im\varphi},
\qquad
\ell\ge0,\quad -\ell\le m\le\ell,
\end{equation}
where
\begin{equation}\label{eq:c_lm}
c_{\ell,m}
=
\sqrt{
\frac{2\ell+1}{4\pi}
\frac{(\ell-|m|)!}{(\ell+|m|)!}
}
\end{equation}
is the normalization factor, $P_{\ell,m}(t)=(1-t^2)^{|m|/2}\,\frac{d^{|m|}}{dt^{|m|}}P_\ell(t)$ denotes the associated Legendre function of degree $\ell$ and order $m$ (see, e.g.,~\cite{szego}; for $m<0$ we use $|m|$ and omit the Condon--Shortley phase, so that $Y_{\ell,-m}=\overline{Y_{\ell,m}}$), and $P_\ell=P_{\ell,0}$ is the Legendre polynomial of degree $\ell$. For even $m$, $P_{\ell,m}$ is a polynomial of degree $\ell$ in $t$; for odd $m$ it contains the factor $(1-t^2)^{1/2}$. In any case, $P_{\ell,m}P_{\ell',m'}$ is a polynomial in $t$ of degree at most $\ell+\ell'$ whenever $m+m'$ is even.
The orthonormality of the spherical harmonics follows directly from the
definitions; of particular importance for this paper is the addition theorem,
\begin{equation}\label{eq:addition_theorem}
\sum_{m=-\ell}^{\ell}
Y_{\ell,m}(x)
\overline{Y_{\ell,m}(y)}
=
\frac{2\ell+1}{4\pi}
P_{\ell}(x\cdot y),
\qquad x,y\in \mathbb{S}^{2},
\end{equation}
where $x\cdot y$ denotes the usual Euclidean inner product in $\mathbb{R}^{3}$.

Throughout the paper, $T$ denotes a real-valued second-order random field on
$\mathbb{S}^2$, that is, $\mathbb{E}\|T\|^2_{L^2(\mathbb{S}^2)}<\infty$. Every such field admits the harmonic expansion
\[
T(x)=\sum_{\ell=0}^{\infty}\sum_{m=-\ell}^{\ell}
a_{\ell,m}Y_{\ell,m}(x),
\]
where the random spherical harmonic coefficients are given by
\begin{equation}\label{eq:harmexp}
a_{\ell,m}=
\int_{0}^{2\pi}\int_{0}^{\pi}
T(\vartheta,\varphi)
\overline{Y_{\ell,m}(\vartheta,\varphi)}
\sin\vartheta\, d\vartheta\, d\varphi.
\end{equation}
The index $\ell$ is the harmonic degree, determining the angular
frequency of each component, while $m$ indexes the $2\ell+1$ modes
within a given degree.

We assume throughout that $T$ is centered, meaning
$\mathbb{E}[T(x)]=0$ for all $x\in \mathbb{S}^2$, and that it has no monopole,
$a_{0,0}=0$ almost surely. 
We further assume that $T$ is isotropic, that is, its
distribution is invariant under rotations of $\mathbb{S}^2$.
For a centered isotropic field, the harmonic coefficients are
uncorrelated across different degrees and orders:
\begin{equation}\label{eq:isotropic_cov}
\mathbb{E}\left[a_{\ell,m}\overline{a_{\ell',m'}}\right]
=
C_{\ell}\,\delta_{\ell\ell'}\delta_{mm'},
\end{equation}
where $\{C_{\ell}:\ell\geq0\}$ is the \emph{angular power spectrum}
of $T$ (see, among others,~\cite{MaPeCUP,yadrenko}). Under isotropy, the condition $a_{0,0}=0$ a.s.\ is equivalent to $C_0=0$,
because $\mathbb{E}|a_{0,0}|^2=C_0$.

The harmonic expansion converges in $L^2(\Omega\times\mathbb{S}^2)$ and, since $T$ is real-valued,
$a_{\ell,-m}=\overline{a_{\ell,m}}$. When $T$ is evaluated at a point, as at the sampling nodes below,
the expansion is understood in the mean-square sense at that point; this requires
$\sum_{\ell}(2\ell+1)C_\ell<\infty$ (equivalently, $T$ is mean-square continuous), which we assume
throughout and which holds automatically under Condition~\ref{cond:powerlaw} below (see~\cite{MaPeCUP} for background).

For the bias rates in Section~\ref{subsec:needlet_power_spectrum} we consider power-law spectra.

\begin{condition}\label{cond:powerlaw}
The angular power spectrum satisfies
\begin{equation*}
C_\ell \asymp \ell^{-\alpha}, \qquad \ell\geq1,
\end{equation*}
for some $\alpha>2$.
\end{condition}

The condition $\alpha>2$ is exactly what makes the total variance $\sigma_T^2:=\mathbb{E}\|T\|_{L^2(\mathbb{S}^2)}^2/(4\pi)=\sum_{\ell\geq1}\frac{2\ell+1}{4\pi}C_\ell$ finite (cf.~\cite{MaPeCUP}).

We call $T$ band-limited at degree $\ell_{\max}$ if $a_{\ell,m}=0$ for all $\ell>\ell_{\max}$.
In this case exact quadrature for products of harmonics gives sufficient conditions for recovery (see~\cite{LiNorth} and Section~\ref{subsec:band_limited_fields}).

\subsection{Needlet analysis on the sphere}

Needlets were introduced by~\cite{npw2,npw1}
as tight frames on the sphere with simultaneous localization in the
harmonic and spatial domains; extensions to flexible-bandwidth
constructions are developed in~\cite{dur26b,dmt24}.

The needlet system is constructed from a smooth weight (or window) function
\[
b:\mathbb{R}^{+}\rightarrow\mathbb{R},
\]
satisfying the following conditions
\begin{itemize}
\item[(i)] \emph{Compact support:} $b$ is supported in
$[B^{-1},B]$ for some bandwidth parameter $B>1$;

\item[(ii)] \emph{Smoothness:} $b$ is infinitely differentiable;

\item[(iii)] \emph{Partition of unity:}
\[
\sum_{j=0}^{\infty}
b^2\left(\frac{x}{B^j}\right)=1,
\qquad x\in[1,\infty).
\]
\end{itemize}
In this paper we consider the dyadic case $B=2$, and we take $0\leq b\leq 1$.
Since $b$ is continuous and vanishes outside $[1/2,2]$, it vanishes at the endpoints $1/2$ and $2$, hence
\[
\{x:\ b(x)\neq0\}\subset(1/2,2),
\]
and
\[
b\left(\frac{\ell}{2^j}\right)\neq0
\quad\Longrightarrow\quad
2^{j-1}<\ell<2^{j+1}.
\]
Since $\ell$ is integer, the harmonic degrees involved at resolution
level $j$ are consequently
\begin{equation*}
\Lambda_j=\left\{\ell \in \mathbb{N}:2^{j-1}+1\leq\ell\leq2^{j+1}-1\right\},
\end{equation*}
with the convention $\Lambda_0=\{1\}$.
The window thus selects a band of harmonic frequencies at each resolution level.
At each resolution scale $j \geq 0$ and spatial location indexed by
$k=1,\ldots,K_j$, the needlet $\psi_{j,k}$ is centered at a point
$\xi_{j,k}\in \mathbb{S}^2$ and is defined from a cubature rule
$\{(\xi_{j,k},\lambda_{j,k})\}_{k=1}^{K_j}$ on $\mathbb{S}^2$, with
$K_j\asymp 2^{2j}$ points and positive weights $\lambda_{j,k}\leq C_\lambda 2^{-2j}$ for a fixed $C_\lambda$, by
\begin{equation*}
\psi_{j,k}(x)
=
\sqrt{\lambda_{j,k}}
\sum_{\ell\in \Lambda_j}
b\!\left(\frac{\ell}{2^j}\right)
\sum_{m=-\ell}^{\ell}
Y_{\ell,m}(x)
\overline{Y_{\ell,m}(\xi_{j,k})}.
\end{equation*}
By the addition theorem~\eqref{eq:addition_theorem}, this is equivalently
\[
\psi_{j,k}(x)
=
\sqrt{\lambda_{j,k}}
\sum_{\ell\in \Lambda_j}
b\!\left(\frac{\ell}{2^j}\right)
\frac{2\ell+1}{4\pi}
P_\ell(x\cdot\xi_{j,k}).
\]
The window $b(\ell/2^j)$ vanishes for integer degrees outside $\Lambda_j$, so each $\psi_{j,k}$ has harmonic degree at most
\begin{equation}\label{eq:L_j}
L_j := 2^{j+1}-1,
\end{equation}
so that increasing $j$ shifts the spectral content towards higher
frequencies.

At the same time, needlets are strongly localized in the spatial
domain. For every integer $M>0$ there exists a constant
$C_M=C(M,b,C_\lambda)>0$ such that
\begin{equation}\label{eq:localization_needlet}
|\psi_{j,k}(x)|
\leq
\frac{C_M\,2^j}
{\left(1+2^j d(x,\xi_{j,k})\right)^M},
\end{equation}
where $d(x,\xi_{j,k})$ denotes the geodesic distance on $\mathbb{S}^2$ (see again~\cite{npw2,gm2}).
Thus, increasing $j$ simultaneously shifts the harmonic content towards
higher frequencies and concentrates the needlet around its center.

The needlet coefficients $\beta_{j,k}$ in~\eqref{eq:needlet_coefficients} are indexed by resolution $j$ and center $\xi_{j,k}$.

If the cubature rule $\{(\xi_{j,k},\lambda_{j,k})\}_{k}$ is exact for spherical polynomials of degree
at most $2L_j$ at every level $j$ (this degree covers products of spherical polynomials of degree at most $L_j$), the needlets form a
tight frame for the subspace of $L^2(\mathbb{S}^2)$ orthogonal to constants.
Since $C_0=0$ (hence $a_{0,0}=0$ a.s., see Section~\ref{sec:background}), $T$ belongs to this subspace almost surely, and the
needlet expansion starting at $j=0$, which covers all harmonic degrees
$\ell\geq1$, is complete for $T$. Accordingly, the needlet expansion reads
\begin{equation*}
T(x)
=
\sum_{j=0}^{\infty}\sum_{k=1}^{K_j}
\beta_{j,k}\psi_{j,k}(x),
\end{equation*}
with the corresponding Parseval identity~\cite{npw2}
\begin{equation}\label{eq:parseval_tight}
\|T\|_{L^2(\mathbb{S}^2)}^2
=
\sum_{j=0}^{\infty}\sum_{k=1}^{K_j}
|\beta_{j,k}|^2.
\end{equation}

We distinguish the cubature at the needlet centers, used in the frame construction, from the sampling rule used to compute discrete inner products.
Every linear combination of level-$j$ needlets belongs to
$\mathcal H_j=\operatorname{span}\{Y_{\ell,m}:\ell\in\Lambda_j,\ |m|\leq\ell\}$
and has degree at most $L_j$.
Thus exactness of the sampling rule through degree $L_j+L_{j'}$ suffices for the inner product of any two needlets at levels $j,j'$~\cite{npw2}.
At equal levels this degree is $2L_j=2^{j+2}-2$. On the uniform grid below, with $Q\geq S$, the condition $2S-1\geq L_j+L_{j'}$ is equivalent to $S\geq2^j+2^{j'}$.

\subsection{Uniform spherical sampling grids}
\label{subsec:sampling}

The uniform spherical sampling grid consists of $N = 2SQ$ points
arranged in a tensor-product structure: $S$ colatitudinal nodes
$\vartheta_p$, $p=0,\ldots,S-1$, and $2Q$ longitudinal nodes
$\varphi_q$, $q=0,\ldots,2Q-1$. The sampling points are
\begin{equation}\label{eq:sampling_points}
  x_{p,q} = (\vartheta_p,\varphi_q),
  \qquad p=0,\ldots,S-1;\quad q=0,\ldots,2Q-1.
\end{equation}
The key quantity in what follows is the discrete approximation of
integrals on $\mathbb{S}^2$. Following~\cite{LiNorth}, the quadrature rule reads
\begin{equation}\label{eq:quadrature}
\int_{\mathbb{S}^2} f(x)\,dx
\approx
\sum_{p=0}^{S-1}\sum_{q=0}^{2Q-1}
w_{p}^{(\vartheta)}\,w_{q}^{(\varphi)}
f(x_{p,q})\sin\vartheta_p,
\end{equation}
where $w_p^{(\vartheta)}$ and $w_q^{(\varphi)}$ are latitudinal and
longitudinal weights, and the factor $\sin\vartheta_p$ accounts for
the surface measure~\eqref{eq:measure}.
We write $\mathsf W(x_{p,q}):=w_p^{(\vartheta)}\,w_q^{(\varphi)}\sin\vartheta_p$ for the resulting weight of the node $x_{p,q}$.

\noindent
\textit{Gauss--Legendre sampling in colatitude.}
The nodes $\{t_p\}_{p=0}^{S-1}$ are the zeros of the Legendre polynomial
$P_S$, ordered so that $t_0>t_1>\dots>t_{S-1}$. The colatitudes $\vartheta_p=\arccos t_p$ are then increasing,
$0<\vartheta_0<\dots<\vartheta_{S-1}<\pi$ ($\vartheta_0$ is the node closest to the north pole), and symmetric about the
equator: $\vartheta_{S-1-p}=\pi-\vartheta_p$, equivalently $t_{S-1-p}=-t_p$ (the weights $W_p$ below satisfy $W_{S-1-p}=W_p$).
The standard Gauss--Legendre weights are
\[
W_p
=
\frac{2}{(1-t_p^2)\bigl(P'_S(t_p)\bigr)^2},
\qquad
p=0,\ldots,S-1,
\]
and the latitudinal weights in~\eqref{eq:quadrature} are
$w_p^{(\vartheta)}=W_p/\sin\vartheta_p$, so that
\[
\int_0^\pi f(\vartheta)\sin\vartheta\,d\vartheta
=
\int_{-1}^{1} f(\arccos t)\,dt
\approx
\sum_{p=0}^{S-1}
W_p\,f(\arccos t_p),
\qquad t_p=\cos\vartheta_p.
\]
The Gauss--Legendre rule is exact for all polynomials in
$t=\cos\vartheta$ of degree at most $2S-1$.

\noindent
\textit{Equiangular sampling in longitude.}
The longitudinal nodes are
\[
\varphi_q
=
\frac{2\pi q}{2Q},
\qquad
q=0,\ldots,2Q-1,
\]
with constant weights
\begin{equation*}
w_q^{(\varphi)}
=
\frac{2\pi}{2Q}.
\end{equation*}
The phase cancellation identity
\begin{equation}\label{eq:phase_cancel}
\frac{2\pi}{2Q}
\sum_{q=0}^{2Q-1}
e^{ir\varphi_q}
=
\begin{cases}
2\pi, & r\equiv 0\pmod{2Q},\\
0, & \text{otherwise,}
\end{cases}
\end{equation}
showing that the longitudinal rule is exact for all Fourier modes
of order $|r|<2Q$; the first non-trivial aliasing frequencies are
$r=\pm 2Q$.

\noindent
\textit{Tensor-product structure and exactness conditions.}
For the analysis of spherical harmonic coefficients, the
relevant quadrature integrands are products of spherical harmonics, rather than individual spherical harmonics. In particular, the discrete inner products involve terms of the form
\[
Y_{\ell,m}(x)\overline{Y_{\ell',m'}(x)},
\]
as given by \eqref{eq:spherical_harmonics}.
Their latitudinal and longitudinal factors can involve degrees and azimuthal frequencies substantially larger than those of either individual harmonic. Thus, the degree of exactness required for discrete orthogonality, and hence for the absence of aliasing, is stronger than the condition obtained by considering a single spherical harmonic. This distinction is central to the aliasing analysis below; see \cite{LiNorth}.

\begin{lemma}[Exactness of the uniform grid]\label{lem:grid_exactness}
Let $f,g$ be spherical polynomials with $\deg f+\deg g\leq2S-1$ and $\deg f+\deg g<2Q$ (the second condition follows from the first when $Q\geq S$). Then
\[
\sum_{p=0}^{S-1}\sum_{q=0}^{2Q-1}\mathsf W(x_{p,q})\,f(x_{p,q})\overline{g(x_{p,q})}=\int_{\mathbb S^2}f\,\overline g\,dx.
\]
\end{lemma}

\subsection{Aliasing effects in the harmonic domain}
\label{subsec:harmonic_aliasing}

Following~\cite{LiNorth}, we express the sampled harmonic coefficients in terms of the exact ones. Substituting the harmonic expansion of $T$ into the quadrature approximation~\eqref{eq:quadrature} of~\eqref{eq:harmexp} gives, in mean square,
\[
\widetilde a_{\ell,m}
=\sum_{p,q}\mathsf W(x_{p,q})T(x_{p,q})\overline{Y_{\ell,m}(x_{p,q})}
=\sum_{\ell'\geq0}\sum_{m'=-\ell'}^{\ell'} I_{S,Q}(\ell,m;\ell',m')\,a_{\ell',m'} .
\]
Here the sampling grid and weights determine the harmonic aliasing function
\begin{equation}\label{eq:I_SQ}
\begin{aligned}
I_{S,Q}(\ell,m;\ell',m')
={}&
c_{\ell',m'}c_{\ell,m}
\sum_{p=0}^{S-1}\sum_{q=0}^{2Q-1}
w_p^{(\vartheta)}w_q^{(\varphi)}
\sin\vartheta_p
\\
&\quad\times
P_{\ell',m'}(\cos\vartheta_p)
P_{\ell,m}(\cos\vartheta_p)
e^{i(m'-m)\varphi_q}.
\end{aligned}
\end{equation}

For a nonzero coupling, the phase identity~\eqref{eq:phase_cancel} requires $m'=m+2rQ$ for some integer $r$.
Since $m'-m$ is even, the parity relation $P_{\ell,m}(-t)=(-1)^{\ell+m}P_{\ell,m}(t)$
and the symmetry of the nodes and weights cancel all terms with $\ell+\ell'$ odd.
We may therefore write $\ell'=\ell+2s$ with integer $s$ and $\ell+2s\geq0$. Define the longitudinal shift sets by
\[
 R_Q(\ell+2s,m)=\{r\in\mathbb Z:|m+2rQ|\leq\ell+2s\},\qquad
 R_{Q,0}(\ell+2s,m)=R_Q(\ell+2s,m)\setminus\{0\}.
\]

The product of associated Legendre functions in~\eqref{eq:I_SQ} is now a polynomial
of degree at most $2\ell+2s$. The Gauss--Legendre rule is exact when $2\ell+2s\leq2S-1$,
or equivalently $s\leq s^{\max}_{\ell,S}:=S-\ell-1$. This divides the admissible degree shifts into
\begin{align}
 \mathcal A_{\ell,S}&=\{s\in\mathbb Z:\ell+2s\geq0,\ s\leq s^{\max}_{\ell,S}\},\label{eq:A}\\
 \mathcal B_{\ell,S}&=\{s\in\mathbb Z:\ell+2s\geq0,\ s>s^{\max}_{\ell,S}\}.\label{eq:B}
\end{align}
For $\ell\geq S$, only negative shifts can belong to $\mathcal A_{\ell,S}$.

We distinguish two classes of potential aliases~\cite{durpat19}.
\begin{itemize}
\item \emph{Secondary aliases} have $s\in\mathcal A_{\ell,S}$ and $r\in R_{Q,0}(\ell+2s,m)$.
Indeed, for $s\in\mathcal A_{\ell,S}$ and $r=0$ admissible, exactness and harmonic orthogonality~\cite{szego} give
$I_{S,Q}(\ell,m;\ell+2s,m)=\mathbf 1_{\{s=0\}}$.
A sufficient condition to exclude all secondary aliases for a fixed target $(\ell,m)$ is
$2Q>|m|+2S-\ell-2$. For every $r\ne0$ this gives
\[
 |m+2rQ|\geq2Q-|m|>2S-\ell-2\geq\ell+2s
 \qquad(s\in\mathcal A_{\ell,S}).
\]
\item \emph{Primary aliases} have $s\in\mathcal B_{\ell,S}$ and $r\in R_Q(\ell+2s,m)$.
Here the product lies beyond the degree of guaranteed exactness. Even the $r=0$ contribution can be nonzero for $s\neq0$. Increasing $Q$ can suppress nonzero longitudinal shifts but leaves the $r=0$ terms unchanged. A band limit that keeps all relevant products in the exactness range excludes primary aliases.
\end{itemize}
Further cancellations are possible in both classes.

\noindent\textit{Band-limited fields.}
For degrees $\ell,\ell'\leq\ell_{\max}$, the conditions $S\geq\ell_{\max}+1$ and $Q>\ell_{\max}$ imply
$\ell+\ell'\leq2S-2$ and $|m'-m|<2Q$.
The first excludes primary aliases and the second excludes nonzero longitudinal shifts.
Theorem~\ref{thm:bandlimited_recovery} gives the resulting recovery statement.

\noindent\textit{Aliased power spectrum.}
Combining the harmonic sampling formula with isotropy~\eqref{eq:isotropic_cov} gives
\[
\mathbb{E}
\left[
|\widetilde a_{\ell,m}|^2
\right]
=
\sum_{\ell'=0}^{\infty}
\sum_{m'=-\ell'}^{\ell'}
\left|
I_{S,Q}(\ell,m;\ell',m')
\right|^2
C_{\ell'}.
\]
The aliased angular power spectrum $\widetilde C_\ell
=\frac{1}{2\ell+1}\sum_{m}
\mathbb{E}[|\widetilde a_{\ell,m}|^2]$
then decomposes as
\[
\widetilde C_\ell
=
\mathbf 1_{\{\ell\leq S-1\}}\,C_\ell\,+
\sum_{s\in\mathcal A_{\ell,S}}
W_{\ell,s}^{(\mathrm{sec})}
C_{\ell+2s}
+
\sum_{s\in\mathcal B_{\ell,S}}
W_{\ell,s}^{(\mathrm{pri})}
C_{\ell+2s}.
\]
The first term is the contribution of $s=0$, $r=0$ for $\ell\leq S-1$, where $I_{S,Q}(\ell,m;\ell,m)=1$ by
exactness of the quadrature ($2\ell\leq2S-1$). For $\ell\geq S$ one has $0\in\mathcal B_{\ell,S}$, and the term
$s=0$, $r=0$ is part of $W_{\ell,0}^{(\mathrm{pri})}$.
Both sets of weights depend only on the grid and the target degree. With
$R^{(\mathrm{sec})}=R_{Q,0}$ and $R^{(\mathrm{pri})}=R_Q$, they are given by
\[
W_{\ell,s}^{(u)}
=\frac{1}{2\ell+1}\sum_{m=-\ell}^{\ell}
\sum_{r\in R^{(u)}(\ell+2s,m)}
\left|I_{S,Q}(\ell,m;\ell+2s,m+2rQ)\right|^2,
\qquad u\in\{\mathrm{sec},\mathrm{pri}\}.
\]
See also the aliased-spectrum formula in~\cite[Theorem~3.1]{LiNorth}.
In the alias-free regime ($\ell_{\max}\leq S-1$, $Q>\ell_{\max}$),
for a field with $C_{\ell'}=0$ for $\ell'>\ell_{\max}$ and for every $0\leq\ell\leq \ell_{\max}$, all alias terms vanish
(the sets $R_{Q,0}(\ell+2s,m)$ are empty, or $C_{\ell+2s}=0$), so that $\widetilde C_\ell=C_\ell$.

\section{Needlet Centers and Cubature Weights on the Sampling Grid}
\label{sec:construction}

\subsection{Nested needlet centers in the sampling grid}
\label{subsec:needlet_centers}

We now select the needlet centers among the points of the sampling grid $\mathcal G_{S,Q}$ of Section~\ref{subsec:sampling}, assuming $Q\geq S$ for this nested grid-supported construction. We take $S\geq2$, so that the set of admissible levels in the definition of $J_N$ below is nonempty.
At resolution level $j$, the needlet window is supported on harmonic
degrees up to $L_j$~\eqref{eq:L_j}, so the product of two
level-$j$ needlets has degree at most $2L_j=2^{j+2}-2$.
Since the GL rule with $S$ nodes is exact through degree $2S-1$, as discussed in
Section~\ref{subsec:sampling}, we define the finest resolution level
compatible with the colatitudinal quadrature by
\[
J_N
=
\max\left\{
j\in\mathbb N_0:
2^{j+2}-2\leq2S-1
\right\},
\qquad\text{i.e.}\qquad
2^{J_N+2}\leq2S+1.
\]

For the levels $j\leq J_N$ we take nested sets $X_0\subset X_1\subset\dots\subset X_{J_N}\subset\mathcal G_{S,Q}$, $X_j=\{\xi_{j,k}\}_{k=1}^{K_j}$, with positive weights $\lambda_{j,k}$ such that
\begin{equation}\label{eq:center_exactness}
\sum_{k=1}^{K_j}\lambda_{j,k}f(\xi_{j,k})=\int_{\mathbb S^2}f(x)\,dx,
\end{equation}
for every spherical polynomial $f$ of degree at most $2L_j$.\\
These are the cubature weights of the needlet construction, to be distinguished from the product quadrature weights $W_p\,w_q^{(\varphi)}$ used for numerical integration on the full grid (cf.~\eqref{eq:quadrature}).
Taking $f\equiv1$ in~\eqref{eq:center_exactness} gives $\sum_k\lambda_{j,k}=4\pi$.
Since $2^{J_N+2}\leq2S+1$ and $2^{J_N+2}$ is even, $S\geq2^{J_N+1}$, so Proposition~\ref{prop:nested_positive}\,(ii) guarantees the existence of such nested sets.
For the level identities and the completion to a Parseval frame, see Remark~\ref{rem:tightness}.

A regular selection, which is convenient to visualize the hierarchy of scales but for which exactness is not guaranteed, is described in Remark~\ref{rem:strided}.

\begin{figure}[!htbp]
    \centering
    \includegraphics[width=\textwidth]{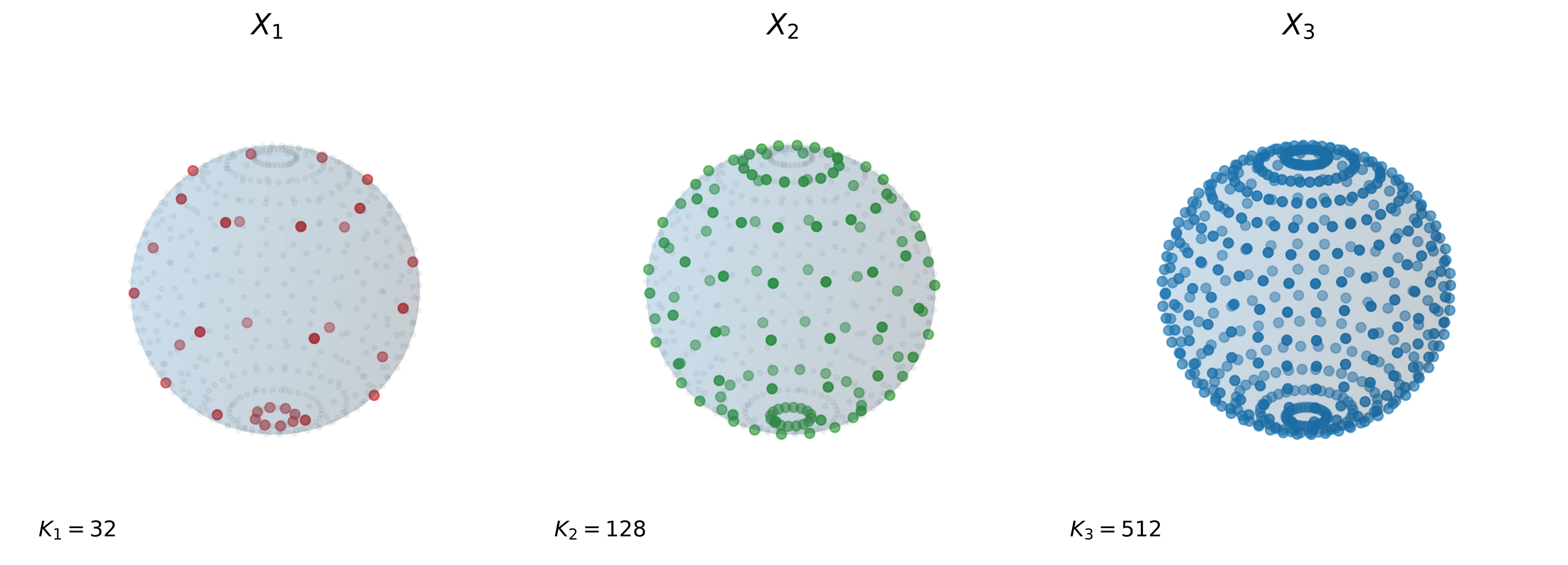}
    \caption{
Dyadic selection of needlet centers on the uniform spherical sampling
grid ($S=16$ Gauss--Legendre nodes in colatitude, $2Q=32$ equiangular
nodes in longitude, $J_N=3$).
Both directions are decimated independently by stride $2^{d_j}$
(Remark~\ref{rem:strided}), giving
$K_j=8\cdot4^j$ in this example. For $j<J_N$, each index cell contains four centers of level $j+1$, including its level-$j$ corner.
The three panels show $X_1$, $X_2$, $X_3$ with
$K_1=32$, $K_2=128$, $K_3=512$ centers; the coarsest level
$X_0$ ($K_0=8$) is omitted for clarity.
The visible density of points near the poles reflects the natural
clustering of Gauss--Legendre nodes.
}
    \label{fig:dyadic_centers}
\end{figure}

\begin{remark}[Strided selection]
\label{rem:strided}
For the regular geometry described below, assume
\[
S\leq Q\leq\kappa S,\qquad
2^{J_N}\mid S,\qquad 2^{J_N}\mid 2Q,
\]
where $\kappa\geq1$ is fixed. The comparison constants may depend on $\kappa$, but not on $S$, $Q$ or $j$. The upper bound $Q\leq\kappa S$ and the divisibility assumptions concern only this illustrative selection; they are not required in Proposition~\ref{prop:nested_positive}.
A regular choice of nested sets keeps all the sampling points at the finest level, $X_{J_N}=\mathcal G_{S,Q}$, and decimates both coordinate directions independently by the stride $2^{d_j}$, $d_j=J_N-j$:
\[
X_j=\left\{\xi_{p,q}\in X_{J_N}:\;2^{d_j}\mid p,\;2^{d_j}\mid q\right\}.
\]
Here $\xi_{p,q}=(\vartheta_p,\varphi_q)$ are the sampling points of~\eqref{eq:sampling_points}.
Every multiple of $2^{d_j}$ is also a multiple of $2^{d_j-1}$, so that $X_j\subset X_{j+1}$ for $j<J_N$.
The numbers of retained colatitudes and longitudes are $S/2^{d_j}$ and $2Q/2^{d_j}$, respectively. Hence $K_j=2SQ/4^{d_j}\asymp4^j$.
The regularity of the index grid does not extend to geodesic distances. In particular, the centers on the northernmost parallel cluster near the pole (Figure~\ref{fig:dyadic_centers}).
Under these assumptions, $K_j\geq2(L_j+1)^2$. Evaluation on $X_j$ is injective on spherical polynomials of degree at most $L_j$.
Indeed, if such a polynomial $f$ vanishes on $X_j$, its $N_j^{(\varphi)}>2L_j$ equispaced zeros on each retained parallel force all Fourier coefficients $f_m(\vartheta_p)$ to vanish there.
Since $f_m(\vartheta)=\sin^{|m|}\!\vartheta\,q_m(\cos\vartheta)$, each polynomial $q_m$ of degree at most $L_j-|m|$ has at least $L_j+1$ distinct zeros and hence vanishes identically.
By injectivity, integration on this space is a real linear combination of the node evaluations.
Averaging the resulting weights over rotations by multiples of $2\pi/N_j^{(\varphi)}$ about the polar axis preserves exactness by rotation invariance and makes the weights constant on each parallel.
Positivity and exactness through $2L_j$ do not follow from this counting argument: a set of nodes contained in an open hemisphere carries no positive weights exact for the polynomial $z$, however many nodes it has, and positive exact weights exist when the mesh norm of the nodes is below $c/L_j$ for a small enough constant $c$ (see~\cite{MNW,MNWcorr02}), a condition that we have not checked for the strided sets, whose mesh norm near the south pole is of the order of the spacing between parallels.
Appendix~\ref{app:strides} gives the spacing estimates, the resulting constraint on the weights near the pole, and the counts when divisibility fails.
\end{remark}

\subsection{Positive exact cubatures supported in the sampling grid}

The following lemma and proposition show that systems of centers and weights as in Section~\ref{subsec:needlet_centers} exist.

\begin{lemma}[Packing of positive cubature weights]
\label{lem:packing}
Let $\{(\xi_k,\lambda_k)\}_{k=1}^K$ be a cubature with $\lambda_k>0$, exact on spherical polynomials of
degree at most $2n$, $n\geq1$. Then for all $\xi\in\mathbb S^2$ and $r>0$
\[
\sum_{k:\ \xi_k\in B(\xi,r)}\lambda_k\;\leq\;C\,\bigl(r^2+n^{-2}\bigr),
\]
with $C$ absolute. Consequently, for a positive cubature of level $j\geq1$ exact at least through degree $L_j=2^{j+1}-1$, taking $n=2^j-1\geq2^{j-1}$ gives $\sum_{\xi_{j,k}\in B(\xi,r)}\lambda_{j,k}\leq C(r^2+4^{-j})$. The standing exactness through $2L_j$ is stronger; for $j=0$ the bound is trivial
since $\sum_k\lambda_{0,k}=4\pi$.
\end{lemma}

The following construction uses the discrete Carath\'eodory--Tchakaloff compression principle
(see~\cite[Theorem~1.1]{catch17}).

\begin{proposition}[Positive exact cubatures supported in the sampling grid]
\label{prop:nested_positive}
Let $Q\geq S$.
\begin{enumerate}
\item[\textup{(i)}] For every integer $0\leq N\leq2S-1$ there exist a set $X\subset\mathcal G_{S,Q}$ with at most $(N+1)^2$ points and weights $\lambda_x>0$, $x\in X$, such that $\sum_{x\in X}\lambda_xf(x)=\int_{\mathbb S^2}f$ for every spherical polynomial $f$ of degree at most $N$.
For every $n\in\mathbb N_0$, any positive cubature on $\mathbb S^2$
that is exact through degree $2n$ satisfies
$\lambda_k\leq 4\pi/(n+1)^2$ at each node and hence has at least $(n+1)^2$ nodes.
\item[\textup{(ii)}] If $S\geq2^{J_N+1}$, there exist sets $X_0\subset X_1\subset\dots\subset X_{J_N}\subset\mathcal G_{S,Q}$ and weights $\lambda_{j,x}>0$, $x\in X_j$, such that, for every $j\leq J_N$:
\begin{enumerate}
\item[\textup{(a)}] $\sum_{x\in X_j}\lambda_{j,x}f(x)=\int_{\mathbb S^2}f$ for every spherical polynomial $f$ of degree at most $2L_j$;
\item[\textup{(b)}] $4^{j+1}\leq|X_j|\leq(2^{j+2}-1)^2$;
\item[\textup{(c)}] $\sum_{x\in X_j\cap B(\xi,r)}\lambda_{j,x}\leq C(r^2+4^{-j})$ for all $\xi\in\mathbb S^2$ and $r>0$, with $C$ absolute. The largest weight satisfies
\[
 \frac{\pi}{4}<4^j\max_{x\in X_j}\lambda_{j,x}\leq\pi .
\]
\end{enumerate}
\end{enumerate}
Consequently the needlets of levels $j\leq J_N$ with centers $X_j$ satisfy the kernel and filtered-energy identities of Remark~\ref{rem:tightness}, and these centers satisfy the center assumptions of Corollary~\ref{cor:operator_norm}.
\end{proposition}

\begin{proof}
(i) By Lemma~\ref{lem:grid_exactness} (with $g\equiv1$), the weights $\mathsf W>0$ of the uniform grid integrate exactly all polynomials of degree at most $2S-1$. Let $\varphi_1,\dots,\varphi_D$, $D=(N+1)^2$, be a real basis of the polynomials of degree at most $N$ and $\Upsilon(x)=(\varphi_i(x))_{i}\in\mathbb R^D$. Then $v:=(\int\varphi_i)_i=\sum_{x\in\mathcal G_{S,Q}}\mathsf W(x)\Upsilon(x)$ lies in the convex cone generated by the vectors $\Upsilon(x)$.
By Carath\'eodory's theorem for cones, $v$ is a positive combination of at most $D$ of them, $v=\sum_{x\in X}\lambda_x\Upsilon(x)$, which is the claim.
With $K_n$ as in the proof of Lemma~\ref{lem:packing}, positivity and exactness through
degree $2n$ give $\lambda_k K_n(1)^2\leq\sum_h\lambda_h K_n(\xi_k\cdot\xi_h)^2
=K_n(1)=(n+1)^2/(4\pi)$ at each node $\xi_k$.
The weight bound follows, and $\sum_k\lambda_k=4\pi$ gives the node count.

(ii) Apply~(i) with $N=2L_{J_N}\leq2S-2$ to obtain $X_{J_N}$.
Proceed downwards. Since the cubature on $X_{j+1}$ is exact through $2L_{j+1}\geq2L_j$,
the moment vector through degree $2L_j$ lies in the cone generated by the evaluation vectors on $X_{j+1}$.
The same argument as in~(i) gives a positive cubature exact through $2L_j$
on a subset $X_j\subset X_{j+1}$ with at most $(2L_j+1)^2$ nodes.
This gives~(a) and the upper bound in~(b). The lower bound follows from~(i) with $n=L_j$.
Lemma~\ref{lem:packing} with $n=L_j\geq2^j$ gives the packing bound in~(c).
Part~(i) gives $\lambda_{j,x}\leq4\pi/(L_j+1)^2=\pi\,4^{-j}$ at every node.
Since the weights sum to $4\pi$, (b) yields
$\max_{x\in X_j}\lambda_{j,x}\geq4\pi/|X_j|\geq4\pi/(2^{j+2}-1)^2>(\pi/4)\,4^{-j}$.
\end{proof}

\noindent\emph{Sharpness of the upper bound.}
For $S=Q=2$ and $j=J_N=0$, take $X_0=\{x_{0,0},x_{0,2},x_{1,1},x_{1,3}\}$.
These four nodes of $\mathcal G_{2,2}$ form a regular tetrahedron.
In Cartesian coordinates, $\sum_{x\in X_0}x=0$ and $\sum_{x\in X_0}xx^\top=\frac43 I_3$.
Giving each node weight $\pi$ therefore integrates all polynomials through degree $2=2L_0$ exactly.
Thus the upper bound in~(ii)(c) is attained at $j=0$, so no smaller constant can hold for all levels.

\begin{remark}[Level identities and the complete Parseval frame]
\label{rem:tightness}
At a fixed level $j$, exactness of the center cubature through degree $2L_j=2^{j+2}-2$, as in~\eqref{eq:center_exactness}, gives
\[
\sum_k\lambda_{j,k}\overline{Y_{\ell,m}(\xi_{j,k})}Y_{\ell',m'}(\xi_{j,k})
=\delta_{\ell\ell'}\delta_{mm'}\qquad(\ell,\ell'\leq L_j).
\]
Expanding the needlets in spherical harmonics then yields the kernel identity
\begin{equation}\label{eq:tight_kernel}
\sum_{k}\psi_{j,k}(x)\psi_{j,k}(y)=G_j(x\cdot y),
\qquad
G_j(t):=\sum_\ell b^2\!\left(\frac{\ell}{2^j}\right)\frac{2\ell+1}{4\pi}P_\ell(t),
\end{equation}
where the needlets are real. For $f\in L^2(\mathbb S^2)$, put $f_{\ell,m}:=\langle f,Y_{\ell,m}\rangle$ and $P_jf:=\sum_k\langle f,\psi_{j,k}\rangle\psi_{j,k}$. The same cubature identity gives
\begin{equation}\label{eq:level_identities}
\begin{aligned}
\sum_k|\langle f,\psi_{j,k}\rangle|^2
&=\sum_{\ell\geq1}b^2\!\left(\frac{\ell}{2^j}\right)\sum_{m=-\ell}^{\ell}|f_{\ell,m}|^2,\\
P_jf&=\sum_{\ell\geq1}b^2\!\left(\frac{\ell}{2^j}\right)\sum_{m=-\ell}^{\ell}f_{\ell,m}Y_{\ell,m}.
\end{aligned}
\end{equation}
Thus the single-level operator $P_j$ is the multiplier $b^2(\ell/2^j)$, which is generally not the identity on the corresponding harmonic band. A single level is therefore not, in general, a Parseval frame for that band.
When the exactness assumption holds at every level, summing~\eqref{eq:level_identities} over $j\geq0$ and using the partition of unity gives the reconstruction formula in $L^2$ and~\eqref{eq:parseval_tight}: the complete family is a Parseval frame for the subspace orthogonal to constants.
For a finite collection of levels $0\leq j\leq J$, the reconstruction operator $\sum_{j=0}^J P_j$ instead has multiplier
\[
q_J(\ell):=\sum_{j=0}^Jb^2(\ell/2^j).
\]
This equals $1$ for $1\leq\ell\leq2^J$, because all higher-level windows vanish there. Hence the finite reconstruction and energy identities hold for functions supported on these degrees, but in general not on the whole nominal band through $L_J=2^{J+1}-1$.

For $Q\geq S\geq2$, Proposition~\ref{prop:nested_positive}\,(ii) provides positive cubatures exact through degree $2L_j$ on nested sets $X_j\subset\mathcal G_{S,Q}$ for $0\leq j\leq J_N$.
These sets need not follow the strided selection of Remark~\ref{rem:strided}.

At any level $j\geq0$, independently of the sampling grid, one can use the tensor Gauss rule with $2^{j+1}$ Gauss--Legendre colatitudes and $2^{j+2}$ equispaced longitudes ($K_j=8\cdot4^j$).
This rule has positive weights $W_p\,2\pi/2^{j+2}$ and is exact through degree $2^{j+2}-1\geq2L_j$ (Lemma~\ref{lem:grid_exactness} with $S=Q=2^{j+1}$).
Both constructions satisfy the packing bound of Lemma~\ref{lem:packing} and the weight bound $\lambda_{j,k}\leq\pi\,4^{-j}$ (Proposition~\ref{prop:nested_positive}\,(i) with $n=L_j$).
Combining the nested cubatures for $j\leq J_N$ with the tensor Gauss rule for $j>J_N$ gives the complete Parseval frame. These higher levels also enter Proposition~\ref{prop:ps_bias_rate}.
\end{remark}

\section{Structure and Localization of the Needlet Aliasing Matrix}
\label{sec:coupling}

\subsection{Structure of the discrete needlet coupling}
\label{subsec:needlet_coupling_structure}

The discrete approximation of the needlet coefficient is obtained by
replacing the continuous inner product $\beta_{j,k}=\langle T,\psi_{j,k}\rangle$
with the quadrature rule of Section~\ref{subsec:sampling} on the full sampling grid $\mathcal G_{S,Q}$:
$\widetilde\beta_{j,k}=\sum_{p,q}\mathsf W(x_{p,q})\,T(x_{p,q})\overline{\psi_{j,k}(x_{p,q})}$.
The reconstruction formulas below use the complete needlet family as a Parseval frame for the subspace orthogonal to constants. This is ensured by positive center cubatures exact through
degree $2L_j$ at every level (Remark~\ref{rem:tightness}).
Substituting the reconstruction $T=\sum_{j',k'}\beta_{j',k'}\psi_{j',k'}$,
which holds by the tight frame property (see~\cite{npw2}) (in mean square at the sampling nodes, see Section~\ref{sec:background}; recall that $a_{0,0}=0$), we obtain
$\widetilde{\beta}_{j,k}=\sum_{j',k'}\Gamma_{S,Q}(j,k;j',k')\,\beta_{j',k'}$,
that is, $\widetilde{\boldsymbol\beta}=\Gamma_{S,Q}\boldsymbol\beta$, where the \emph{discrete needlet coupling} is defined by
\begin{align}
\Gamma_{S,Q}(j,k;j',k')
:=
\sum_{p=0}^{S-1}
\sum_{q=0}^{2Q-1}
\mathsf W(x_{p,q})\,
\psi_{j',k'}(x_{p,q})
\overline{\psi_{j,k}(x_{p,q})}.
\label{eq:Gamma_definition}
\end{align}
(The needlets are real; the conjugation is kept for consistency with~\eqref{eq:needlet_coefficients}.)
Its continuous counterpart is the \emph{needlet Gram matrix}
\begin{equation}
\label{eq:G_definition}
G(j,k;j',k')
:=
\langle\psi_{j',k'},\psi_{j,k}\rangle
=
\int_{\mathbb{S}^2}
\psi_{j',k'}(x)
\overline{\psi_{j,k}(x)}
dx.
\end{equation}
The same tight frame reconstruction gives
$\beta_{j,k}=\sum_{j',k'}G(j,k;j',k')\,\beta_{j',k'}$,
so the discretization error takes the form
\begin{equation}
\widetilde{\beta}_{j,k}-\beta_{j,k}
=
\sum_{j'=0}^{\infty}
\sum_{k'=1}^{K_{j'}}
\Delta_{S,Q}(j,k;j',k')\,\beta_{j',k'},
\label{eq:needlet_aliasing_error}
\end{equation}
where
\begin{equation}
\Delta_{S,Q}(j,k;j',k')
:=
\Gamma_{S,Q}(j,k;j',k')-G(j,k;j',k')
\label{eq:Delta_definition}
\end{equation}
is the \emph{needlet aliasing correction}.

All infinite sums over needlet indices in this subsection are taken over complete levels and converge in $L^2(\Omega)$ for each fixed target coefficient.
Indeed, the reconstruction truncated at level $H$ has harmonic multiplier
$q_H(\ell):=\sum_{h=0}^H b^2(\ell/2^h)$, with $0\leq q_H(\ell)\leq1$ and $q_H(\ell)\to1$ for every $\ell\geq1$.
Writing $T_H:=\sum_{h=0}^H\sum_k\beta_{h,k}\psi_{h,k}$, isotropy gives, at every $x\in\mathbb S^2$,
\[
\mathbb E|T(x)-T_H(x)|^2
=\sum_{\ell\geq1}\frac{2\ell+1}{4\pi}C_\ell\,|1-q_H(\ell)|^2\longrightarrow0
\]
by dominated convergence and the finite total variance.
Since the sampling grid is finite, the discrete coefficient identities follow by passing to this limit at its nodes.
For a fixed target level $j$, we write $\boldsymbol\beta_j=(\beta_{j,k})_k$, $\widetilde{\boldsymbol\beta}_j=(\widetilde\beta_{j,k})_k$ and
$\Delta_{S,Q}^{(j)}:=[\Delta_{S,Q}(j,k;h,k')]_{k,\,(h,k')}$ for the full row of blocks, with all source levels $h\geq0$.
The product $\Delta_{S,Q}^{(j)}\boldsymbol\beta$ is interpreted through the preceding mean-square limit.
This notation does not assert that the full row is a bounded operator on $\ell^2$; the distinction from finite rows is made explicit in Remark~\ref{rem:finite_rows}.

\begin{remark}[Discrete needlet coefficients and discrete harmonic coefficients]
\label{rem:filtered_alm}
Let $\widetilde a_{\ell,m}$ be the discrete harmonic coefficients of Section~\ref{subsec:harmonic_aliasing}.
Substituting the harmonic expansion of $\psi_{j,k}$ (given below) in the definition of $\widetilde\beta_{j,k}$ one finds
\[
\widetilde\beta_{j,k}
=
\sqrt{\lambda_{j,k}}\sum_{\ell\in\Lambda_j}b\!\left(\tfrac{\ell}{2^j}\right)\sum_{m=-\ell}^{\ell}\widetilde a_{\ell,m}\,Y_{\ell,m}(\xi_{j,k}),
\]
and $\beta_{j,k}$ is given by the same expression with $a_{\ell,m}$ in place of $\widetilde a_{\ell,m}$.
Thus $\widetilde\beta_{j,k}$ is what the usual procedure produces (discrete harmonic analysis, filtering with $b(\ell/2^j)$, synthesis at the center $\xi_{j,k}$), and $\widetilde\beta_{j,k}-\beta_{j,k}$ is the image, under the needlet filter, of the harmonic aliasing $\widetilde a_{\ell,m}-a_{\ell,m}$ studied in~\cite{durpat19,durastanti26}.
The aliasing correction $\Delta_{S,Q}$ describes the same error at the level of the needlet coefficients; what is studied below is its spatial structure.
\end{remark}

\medskip\noindent\emph{Harmonic factorization.}
For a pair of levels $j,j'\geq0$, we can separate the sampling rule from the choice of needlet centers.
Let $\mathcal X=\{(x_p,w_p)\}_{p=1}^N$ be any finite sampling rule with real weights.
Define $\Gamma_{\mathcal X}$ by replacing the grid sum in~\eqref{eq:Gamma_definition} by the sum over $\mathcal X$, and write
$\Delta_{\mathcal X}^{(j\to j')}=[(\Gamma_{\mathcal X}-G)(j,k;j',k')]_{k,k'}$.
The harmonic quadrature error is
\begin{equation}\label{eq:cubature_error}
  \mathcal{E}_{\mathcal{X}}(\ell m;\,\ell'm')
  := \sum_{p=1}^N w_p\,\overline{Y_{\ell,m}(x_p)}\,Y_{\ell'm'}(x_p)
     - \delta_{\ell\ell'}\delta_{mm'}.
\end{equation}
Let $\boldsymbol{\mathcal E}_{\mathcal X}^{(j,j')}$ be the submatrix with row indices $(\ell,m)$, $\ell\in\Lambda_j$, $|m|\leq\ell$, and column indices $(\ell',m')$ in the corresponding band at level $j'$.
Write
\[
  (A_j)_{k,(\ell,m)}=\sqrt{\lambda_{j,k}}\,Y_{\ell,m}(\xi_{j,k}),
  \qquad
  (F_j)_{(\ell,m),(\ell,m)}=b(\ell/2^j),
\]
where $F_j$ is diagonal. The expansion
\[
\psi_{j,k}(x)
=
\sqrt{\lambda_{j,k}}
\sum_{\ell\in\Lambda_j}
\sum_{m=-\ell}^{\ell}
b\!\left(\tfrac{\ell}{2^j}\right)
\overline{Y_{\ell,m}(\xi_{j,k})}\,Y_{\ell,m}(x)
\]
gives, by substitution in the two Gram matrices,
\begin{equation}\label{eq:generic_delta}
  \Delta_{\mathcal X}^{(j\to j')}=A_j\,X\,A_{j'}^*,
  \qquad
  X=F_j\,\boldsymbol{\mathcal E}_{\mathcal X}^{(j,j')}\,F_{j'} .
\end{equation}
This identity requires no exactness of the center cubatures. Exactness at the two levels makes it possible to recover $X$ from the block.

\begin{proposition}[Harmonic reduction and vanishing of a block]\label{prop:isometric_reduction}
Suppose the centers at levels $j$ and $j'$ carry positive cubature weights exact through degrees $2L_j$ and $2L_{j'}$, respectively. The centers need not belong to $\mathcal X$. Then
\[
\bigl\|\Delta_{\mathcal X}^{(j\to j')}\bigr\|_{\mathrm{op}}=\bigl\|F_j\,\boldsymbol{\mathcal E}^{(j,j')}_{\mathcal X}\,F_{j'}\bigr\|_{\mathrm{op}} .
\]
In particular, the norm is independent of the choice of such centers and weights.
The block $\Delta_{\mathcal X}^{(j\to j')}$ vanishes if and only if $\mathcal E_{\mathcal X}(\ell m;\ell'm')=0$ for every pair of modes for which $b(\ell/2^j)b(\ell'/2^{j'})\neq0$.
\end{proposition}

\begin{proof}
By the discrete orthogonality in Remark~\ref{rem:tightness}, $A_j^*A_j=I$ and $A_{j'}^*A_{j'}=I$.
Thus~\eqref{eq:generic_delta} gives both $\|\Delta_{\mathcal X}^{(j\to j')}\|_{\mathrm{op}}\leq\|X\|_{\mathrm{op}}$ and
$X=A_j^*\Delta_{\mathcal X}^{(j\to j')}A_{j'}$, which gives the reverse inequality.
The vanishing criterion follows by inspecting the entries of $X$.
\end{proof}

\medskip\noindent\emph{The uniform grid.}
Here $\mathcal E_{S,Q}(\ell m;\ell'm')=I_{S,Q}(\ell,m;\ell',m')-\delta_{\ell\ell'}\delta_{mm'}$
by~\eqref{eq:I_SQ}. Before subtracting the continuous Gram matrix, the expansion reads
\begin{align}
\Gamma_{S,Q}(j,k;j',k')
={}&
\sqrt{\lambda_{j,k}\lambda_{j',k'}}
\sum_{\ell\in\Lambda_j}
\sum_{\ell'\in\Lambda_{j'}}
b\!\left(\frac{\ell}{2^j}\right)
b\!\left(\frac{\ell'}{2^{j'}}\right)
\nonumber\\
&\quad\times
\sum_{m=-\ell}^{\ell}
\sum_{m'=-\ell'}^{\ell'}
Y_{\ell,m}(\xi_{j,k})
\overline{Y_{\ell',m'}(\xi_{j',k'})}
\,I_{S,Q}(\ell,m;\ell',m').
\label{eq:Gamma_harmonic}
\end{align}
By the sampling relations of Section~\ref{subsec:harmonic_aliasing},
$I_{S,Q}(\ell,m;\ell',m')$ is non-zero only for
$\ell'=\ell+2s$ with $s\geq-\lfloor\ell/2\rfloor$ and $m'=m+2rQ$
with $r\in\mathbb{Z}$; the aliasing classification of that section
therefore transfers directly to the needlet coupling, and the precise
three-way decomposition is established in
Theorem~\ref{thm:final_needlet_coupling} below.

For the following decomposition assume $j\leq J_N$. Then $I_{S,Q}(\ell,m;\ell,m)=1$ for $\ell\in\Lambda_j$, and the \emph{zero-shift term} collects the harmonic diagonal pairs $(s,r)=(0,0)$:
\begin{align*}
\Gamma_{S,Q}^{(0)}(j,k;j',k')
={}&
\sqrt{\lambda_{j,k}\lambda_{j',k'}}
\sum_{\ell\in\Lambda_j\cap\Lambda_{j'}}
b\!\left(\frac{\ell}{2^j}\right)
b\!\left(\frac{\ell}{2^{j'}}\right)
\frac{2\ell+1}{4\pi}
P_\ell\!\left(\xi_{j,k}\cdot\xi_{j',k'}\right).
\end{align*}
For $\mathcal C\in\{\mathcal A,\mathcal B\}$ the \emph{secondary-alias} ($\mathcal C=\mathcal A$ as in~\eqref{eq:A}, $r\neq0$) and
\emph{primary-alias} ($\mathcal C=\mathcal B$ as in~\eqref{eq:B}) terms are
\begin{align}
\Gamma_{S,Q}^{(\mathcal{C})}(j,k;j',k')
={}&
\sqrt{\lambda_{j,k}\lambda_{j',k'}}
\sum_{\ell\in\Lambda_j}
\sum_{\substack{s\in\mathcal{C}_{\ell,S}\\\ell+2s\in\Lambda_{j'}}}
b\!\left(\frac{\ell}{2^j}\right)
b\!\left(\frac{\ell+2s}{2^{j'}}\right)
\nonumber\\
&\times
\sum_{m=-\ell}^{\ell}
\sum_{r\in R_{\mathcal C}(\ell+2s,m)}
Y_{\ell,m}(\xi_{j,k})
\overline{Y_{\ell+2s,m+2rQ}(\xi_{j',k'})}
\nonumber\\
&\times
I_{S,Q}(\ell,m;\ell+2s,m+2rQ),
\label{eq:Gamma_A}
\end{align}
with $R_{\mathcal A}:=R_{Q,0}$ and $R_{\mathcal B}:=R_Q$.

The sets of level differences appearing below are defined, for $j\geq0$, by
\begin{align*}
\mathcal H_0(j)&:=\{\tau\in\mathbb Z:\ j+\tau\geq0,\ \Lambda_j\cap\Lambda_{j+\tau}\neq\varnothing\},\\
\mathcal H_{\mathcal A}(j,S)&:=\{\tau:\ j+\tau\geq0,\ \exists\,\ell\in\Lambda_j,\ \ell'\in\Lambda_{j+\tau}\text{ with }\ell'-\ell\in2\mathbb Z,\ \ell+\ell'\leq2S-1\},\\
\mathcal H_{\mathcal B}(j,S)&:=\{\tau:\ j+\tau\geq0,\ \exists\,\ell\in\Lambda_j,\ \ell'\in\Lambda_{j+\tau}\text{ with }\ell'-\ell\in2\mathbb Z,\ \ell+\ell'\geq2S\}.
\end{align*}
These sets give outer bounds on the level differences for the three contributions.
In particular, $\mathcal H_{\mathcal A}$ takes no account of $Q$ or the requirement $r\neq0$,
and the sets use the whole bands $\Lambda_j$ even if the window vanishes at some interior degrees.
For instance, $\mathcal H_0(j)=\{-1,0,1\}$ for $j\geq2$.

\begin{theorem}[Structure of the discrete needlet coupling]
\label{thm:final_needlet_coupling}
For every level $j\leq J_N$ (so that $L_j\leq S-1$), every level $j'=j+\tau\geq0$ and all center indices $k,k'$:
\begin{enumerate}
\item[\textup{(a)}] the discrete needlet coupling admits the decomposition
\[
\Gamma_{S,Q}
=
\Gamma_{S,Q}^{(0)}
+
\Gamma_{S,Q}^{(\mathcal A)}
+
\Gamma_{S,Q}^{(\mathcal B)},
\]
where $\Gamma_{S,Q}^{(0)}$ is the zero-shift contribution, $\Gamma_{S,Q}^{(\mathcal A)}$ contains the secondary aliases and
$\Gamma_{S,Q}^{(\mathcal B)}$ contains the primary aliases, with support conditions
\begin{equation}\label{eq:support_conditions}
\Gamma_{S,Q}^{(0)}\neq0 \;\Rightarrow\; \tau\in\mathcal H_0(j),
\qquad
\Gamma_{S,Q}^{(\mathcal A)}\neq0 \;\Rightarrow\; \tau\in\mathcal H_{\mathcal A}(j,S),
\qquad
\Gamma_{S,Q}^{(\mathcal B)}\neq0 \;\Rightarrow\; \tau\in\mathcal H_{\mathcal B}(j,S).
\end{equation}
Moreover $\Gamma_{S,Q}^{(0)}=G$, so that $\Delta_{S,Q}=\Gamma_{S,Q}^{(\mathcal A)}+\Gamma_{S,Q}^{(\mathcal B)}$;
\item[\textup{(b)}] if $Q\geq S$, the secondary aliases vanish and $\Gamma_{S,Q}=G+\Gamma_{S,Q}^{(\mathcal B)}$;
\item[\textup{(c)}] if $j'\leq J_N$, the primary aliases vanish: $\Gamma_{S,Q}^{(\mathcal B)}=0$, so that $\Delta_{S,Q}=\Gamma_{S,Q}^{(\mathcal A)}$, and $\Delta_{S,Q}=0$ when $Q\geq S$.
In particular, primary aliases enter the coupling of a level $j\leq J_N$ only through levels $j'>J_N$.
\end{enumerate}
\end{theorem}

\begin{proof}
Starting from the harmonic representation~\eqref{eq:Gamma_harmonic},
the sum over $(\ell',m')$ is restricted by the sampling relations
(Section~\ref{subsec:harmonic_aliasing}) to pairs
$(\ell',m')=(\ell+2s,m+2rQ)$ with $s\geq-\lfloor\ell/2\rfloor$
and $r\in R_Q(\ell+2s,m)$. Since $m'-m$ is even, $f=P_{\ell,m}P_{\ell',m'}$ is a polynomial.
Let $h$ be its remainder upon division by $P_S$. At the Gauss--Legendre nodes $h=f$,
and $\deg h<S$. Hence
\[
 I_{S,Q}(\ell,m;\ell',m')=2\pi c_{\ell,m}c_{\ell',m'}\int_{-1}^{1}h(t)\,dt .
\]
Thus an admissible pair has nonzero harmonic coupling exactly when the constant coefficient
in the Legendre expansion of $h$ is nonzero.

\textit{Case $(s,r)=(0,0)$.}
Here $\ell'=\ell$ and $m'=m$, so the term is non-zero only if $\Lambda_j\cap\Lambda_{j'}\neq\varnothing$, that is, $\tau\in\mathcal H_0(j)$ as in~\eqref{eq:support_conditions}, and
the product
$Y_{\ell,m}\overline{Y_{\ell,m}}$ has degree $2\ell\leq2S-1$
(because $\ell\in\Lambda_j$ and $j\leq J_N$, so that $\ell\leq L_j\leq S-1$; in particular $0\in\mathcal A_{\ell,S}$).
Gauss--Legendre exactness in colatitude (since $m'=m$, no condition on $Q$ is needed) therefore gives
\[
I_{S,Q}(\ell,m;\ell,m)
=
\int_{\mathbb{S}^2}|Y_{\ell,m}(x)|^2 dx=1.
\]
Summing over $\ell\in\Lambda_j\cap\Lambda_{j'}$ and $m$ and applying the
addition theorem
$\sum_{m=-\ell}^\ell Y_{\ell,m}(\xi)\overline{Y_{\ell,m}(\xi')}
=\frac{2\ell+1}{4\pi}P_\ell(\xi\cdot\xi')$
yields $\Gamma_{S,Q}^{(0)}$, which is the harmonic expansion of
$\langle\psi_{j',k'},\psi_{j,k}\rangle$: $\Gamma_{S,Q}^{(0)}=G$.

\textit{Case $s\in\mathcal A_{\ell,S}$ with $(s,r)\ne(0,0)$.}
Here $\deg f\leq\ell+\ell'=2\ell+2s\leq2S-1$, so the colatitudinal quadrature is exact and
\[
I_{S,Q}(\ell,m;\ell+2s,m+2rQ)
=2\pi\,c_{\ell,m}c_{\ell+2s,m+2rQ}\int_{-1}^{1}P_{\ell,m}(t)P_{\ell+2s,m+2rQ}(t)\,dt .
\]
For $r=0$ we have $s\ne0$, so orthogonality makes this integral zero.
The terms indexed by $r\in R_{Q,0}(\ell+2s,m)$ form $\Gamma_{S,Q}^{(\mathcal A)}$
in~\eqref{eq:Gamma_A}. They require $2Q\leq |m'-m|\leq\ell+\ell'\leq2S-2$,
so in particular $\tau\in\mathcal H_{\mathcal A}(j,S)$.

\textit{Case $s\in\mathcal{B}_{\ell,S}$.}
Here $\ell+\ell'\geq2S$. The sum defining $\Gamma_{S,Q}^{(\mathcal B)}$ in~\eqref{eq:Gamma_A}
includes every $r\in R_Q(\ell+2s,m)$, and its support in $\tau$ is contained in
$\mathcal H_{\mathcal B}(j,S)$. Individual terms may vanish. For example, take $S=2$, $Q=1$,
$j=0$, $j'=2$ and $(\ell,m;\ell',m')=(1,0;5,2)$. Then $s=2$ and $r=1$ are admissible, yet
$P_{5,2}(t)=\tfrac{105}{2}(1-t^2)t(3t^2-1)$ vanishes at both nodes $\pm1/\sqrt3$.
Thus $I_{2,1}(1,0;5,2)=0$. At the same degrees, $I_{2,1}(1,0;5,0)=-\sqrt{33}/18$.

Since $0\in\mathcal A_{\ell,S}$ for $\ell\in\Lambda_j$ and $j\leq J_N$,
the diagonal, secondary and primary sums are disjoint and exhaust all pairs left
after discarding the zero terms with $s\in\mathcal A_{\ell,S}\setminus\{0\}$ and $r=0$.
This proves~(a).

(b) If $Q\geq S$, the inequalities $2Q\leq\ell+\ell'\leq2S-2$ for secondary aliases
are incompatible. Hence $\Gamma_{S,Q}^{(\mathcal A)}=0$.

(c) If $j'\leq J_N$, then $\ell+\ell'\leq L_j+L_{j'}\leq2S-2$.
Thus no pair can belong to the primary sum, and $\Gamma_{S,Q}^{(\mathcal B)}=0$.
With $Q\geq S$, (b) then gives $\Delta_{S,Q}=0$.
\end{proof}

\begin{remark}
The decomposition holds for any choice of the weights $\lambda_{j,k}$, since $\Gamma^{(0)}_{S,Q}=G$ in all cases: the tightness of the needlet system enters only through
the interpretation~\eqref{eq:needlet_aliasing_error} of $\Delta_{S,Q}$ as the error of the discrete coefficients.
\end{remark}

\subsection{Spatial structure of the aliasing correction}
\label{subsec:spatial_aliasing_structure}

Having established which aliasing shifts are admissible
(Theorem~\ref{thm:final_needlet_coupling}), we now turn to the spatial
distribution of the aliasing correction $\Delta_{S,Q}$.
The results below use only the positivity, exactness and packing of the center cubatures,
together with the localization bound~\eqref{eq:localization_needlet}, by which each $\psi_{j,k}$ is concentrated on a cap of angular radius $O(2^{-j})$ around its center $\xi_{j,k}$.
The subsection is organized as follows. After the regularity of the grid weights (Lemma~\ref{lem:H1}) and the kernel estimates, Theorem~\ref{thm:localization} collects the main results: the vanishing of $\Delta_{S,Q}$ at high resolution, its localization with an explicit amplitude when $Q\geq S$, the absolute decay for arbitrary $S$ and $Q$, and the case of coarse longitudinal sampling; Proposition~\ref{prop:universal_localization} gives the absolute decay for general weights.

For two needlets $\psi_{j,k}$ and $\psi_{j',k'}$ we denote by
\[
D(j,k;j',k')
:=
d_{\mathbb{S}^2}\!\left(\xi_{j,k},\,\xi_{j',k'}\right)
\]
the geodesic distance between their centers; when the indices are fixed, as in the proofs, we simply write $D$.
Throughout this subsection $j,j'\geq0$ are arbitrary levels, $\tau=j'-j$, and
$\mathcal{G}_{S,Q}=\{x_{p,q}\}$ is the sampling grid, with cubature weights $\mathsf{W}$ (Section~\ref{subsec:sampling}), so that
\[
\mathsf{W}(x_{p,q})=\frac{\pi}{Q}\,W_p,
\qquad
\sum_{x\in\mathcal{G}_{S,Q}}\mathsf{W}(x)=4\pi .
\]
For a continuous function $g$ on $\mathbb{S}^2$ let
\[
\mathcal{R}_{S,Q}[g]
:=\sum_{x\in\mathcal{G}_{S,Q}}\mathsf{W}(x)\,g(x)
-\int_{\mathbb{S}^2}g(x)\,dx
\]
be the quadrature remainder. By~\eqref{eq:Gamma_definition},
\eqref{eq:G_definition} and~\eqref{eq:Delta_definition},
\begin{equation}\label{eq:Delta_as_remainder}
\Delta_{S,Q}(j,k;j',k')
=\mathcal{R}_{S,Q}\bigl[\psi_{j',k'}\,\overline{\psi_{j,k}}\bigr].
\end{equation}
The results of this subsection rest on the exactness of the uniform spherical scheme on
polynomials of low degree, on the smoothness of the window $b$, and on the
following standing assumptions, in which $c_0>0$ and $C_W\geq1$ are fixed
constants; each statement says which of them it uses.

\smallskip\noindent
\textbf{(H1)} \emph{Regularity of the weights.}
For every $\xi\in\mathbb{S}^2$ and every $r>0$,
\[
\sum_{x\in\mathcal{G}_{S,Q},\ d(x,\xi)\leq r}|\mathsf{W}(x)|
\;\leq\; C_W\,\bigl(r+S^{-1}\bigr)^2 .
\]
\textbf{(H2)} \emph{Resolution.}\; $S\geq c_0\,2^{\max(j,j')}$.

\smallskip\noindent
\textbf{(H2$'$)} \emph{Refined resolution.}\; For $j\leq j'$, $B:=2S-2^{j+1}\geq c_0\,2^{j'}$.
Since $B\leq2S$, (H2$'$) implies (H2) with $c_0/2$.

\smallskip\noindent
We use only the upper bound $\lambda_{j,k}\leq C_\lambda4^{-j}$ on the
cubature weights of the needlet centers (see~\eqref{eq:localization_needlet}).
For the operator-norm statements we also use that these weights are positive and that the
cubature $\{(\xi_{j,k},\lambda_{j,k})\}_k$ is exact on spherical polynomials of degree at most
$L_j=2^{j+1}-1$.

\begin{lemma}[Regularity of the weights of the uniform spherical grid]
\label{lem:H1}
There is an absolute constant $C_0\geq1$ such that, for all $S,Q\geq1$, every $\xi\in\mathbb{S}^2$ and every $r>0$,
\[
\sum_{x\in\mathcal{G}_{S,Q},\ d(x,\xi)\leq r}\mathsf{W}(x)\;\leq\;C_0\Bigl(r+\frac1{\min(S,Q)}\Bigr)^2 .
\]
In particular \textup{(H1)} holds with $C_W=C_0$ if $Q\geq S$, and, for every $Q$, with $C_W=C_0$ and $S$ replaced by $\min(S,Q)$.
\end{lemma}

To bound the interaction of two needlets, we sum the product of their localization bounds over the grid.
Lemma~\ref{lem:integrability} treats the case where the grid resolves the finer scale.
Lemma~\ref{lem:kernel_sum} retains the grid spacing in the bound when this condition fails.

\begin{lemma}[Discrete integrability]\label{lem:integrability}
Let $\mu$ be a positive measure on $\mathbb{S}^2$ with
$\mu(B(\xi,r))\leq C_W(r+S^{-1})^2$ for all $\xi\in\mathbb{S}^2$, $r>0$
(this holds for $\mu=\sum_x|\mathsf{W}(x)|\delta_x$ under \textup{(H1)},
and, with $C_W=\pi$, for the Lebesgue measure).
Let $c_0>0$ and $d=d_{\mathbb{S}^2}$.
\begin{enumerate}
\item[\textup{(a)}] If $S\geq c_02^J$ and $M>2$, then
$\displaystyle\int\bigl(1+2^Jd(x,\xi)\bigr)^{-M}d\mu(x)\leq C\,2^{-2J}$.
\item[\textup{(b)}] If $j\leq j'$, $S\geq c_02^{j'}$, $M\geq1$ is an integer
and $D=d(\xi,\xi')$, then
\[
\int\bigl(1+2^jd(x,\xi)\bigr)^{-M-2}\bigl(1+2^{j'}d(x,\xi')\bigr)^{-M-2}d\mu(x)
\leq C\,2^{-2j'}\,\bigl(1+2^jD\bigr)^{-M}.
\]
\end{enumerate}
The constants depend only on $M$, $c_0$ and $C_W$.
\end{lemma}

\begin{lemma}[Kernel sums at an arbitrary resolution]\label{lem:kernel_sum}
Let $\mu$ be a positive measure on $\mathbb{S}^2$ and $\eta>0$ such that $\mu(B(\xi,r))\leq C_W(r+\eta)^2$ for all $\xi\in\mathbb S^2$ and $r>0$.
Then, for every $M>2$, $\rho>0$ and $\xi\in\mathbb S^2$,
\[
\int_{\mathbb S^2}\bigl(1+\rho^{-1}d(x,\xi)\bigr)^{-M}d\mu(x)\leq C\,(\rho+\eta)^2,
\]
with $C=C(M,C_W)$. For the Lebesgue measure the bound holds with $\eta$ replaced by $0$ and $C_W=\pi$.
\end{lemma}

In the refined localization bound the multiplier depends on the resolution. We therefore keep track of the dependence on its derivatives.

\begin{lemma}[Localization of kernels with a smooth multiplier]
\label{lem:kernel}
Let $M\geq1$ be an integer and let $\kappa=\kappa(M):=2\lceil(M+2)/2\rceil$ be the least even integer not smaller than $M+2$
(so $\kappa=M+2$ if $M$ is even and $\kappa=M+3$ if $M$ is odd).
There is a constant $C=C(M)$ such that, for every $m\in C^\kappa(\mathbb{R})$ supported in $[\frac14,4]$, every $J\geq0$ and all $x,\xi\in\mathbb{S}^2$,
\[
\Bigl|\sum_{\ell\geq0}m\bigl(\ell/2^J\bigr)\,\frac{2\ell+1}{4\pi}\,
P_\ell(x\cdot\xi)\Bigr|
\;\leq\;C\,\|m\|_{C^\kappa}\,
\frac{2^{2J}}{\bigl(1+2^Jd(x,\xi)\bigr)^{M+2}},
\qquad
\|m\|_{C^\kappa}:=\sum_{i=0}^{\kappa}\sup|m^{(i)}|.
\]
\end{lemma}

\begin{theorem}[Localization of the aliasing correction on the uniform grid]
\label{thm:localization}
Let $M\geq1$ be an integer, let $\kappa=\kappa(M)$ be the even integer of Lemma~\ref{lem:kernel}, and let the standing assumptions above hold, each part using only those it names.
\begin{enumerate}
\item[\textup{(i)}] \emph{Vanishing.} If $Q\geq S$ and $S\geq2^j+2^{j'}$, then $\Delta_{S,Q}(j,k;j',k')=0$ for all centers.
\item[\textup{(ii)}] \emph{Localization with explicit amplitude.} Let $Q\geq S$ and $\theta\in(0,1)$, and assume \textup{(H1)} (for the uniform grid and $Q\geq S$ this is Lemma~\ref{lem:H1}, with $C_W$ absolute) and \textup{(H2$'$)}. For $j\leq j'$ put $B:=2S-2^{j+1}$ and
\begin{equation}\label{eq:epsilon_def}
\varepsilon_{S,\theta}(j,j'):=\sum_{i=0}^{\kappa}\ \sup_{t\geq\theta B/2^{j'}}\bigl|b^{(i)}(t)\bigr| ,
\end{equation}
and extend the definition symmetrically to $j>j'$. Then there is a constant $C$, depending only on $M$, $b$, $c_0$, $C_W$, $C_\lambda$ and $\theta$ and independent of $j,j',k,k',S$ and $Q$, such that
\begin{equation}\label{eq:aliasing_bound}
\bigl|\Delta_{S,Q}(j,k;j',k')\bigr|
\;\leq\;
C\,\varepsilon_{S,\theta}(j,j')\,
2^{-|\tau|}\,
\bigl(1+2^{\min(j,j')}D(j,k;j',k')\bigr)^{-M}.
\end{equation}
More precisely, with a constant independent of $C_\lambda$, the weighted form is
\begin{equation}\label{eq:aliasing_bound_lam}
\bigl|\Delta_{S,Q}(j,k;j',k')\bigr|\leq C\,\varepsilon_{S,\theta}(j,j')\,
\sqrt{\lambda_{j,k}\lambda_{j',k'}}\;4^{\min(j,j')}\,\bigl(1+2^{\min(j,j')}D(j,k;j',k')\bigr)^{-M},
\end{equation}
which gives~\eqref{eq:aliasing_bound} by $\lambda_{j,k}\leq C_\lambda4^{-j}$.
Moreover $\varepsilon_{S,\theta}(j,j')=0$ if $S\geq2^{\min(j,j')}+2^{\max(j,j')}/\theta$, and in particular $\Delta_{S,Q}(j,k;j',k')=0$ in that range, without~(i).
\item[\textup{(iii)}] \emph{Arbitrary resolutions.} Assume $\lambda_{j,k}\leq C_\lambda4^{-j}$ for all levels and centers. There exists $C=C(M,b,C_\lambda)$ such that for all $S,Q\geq1$, all levels $j,j'\geq0$ with $\tau=j'-j$, and all centers,
\begin{multline*}
\bigl|\Gamma_{S,Q}(j,k;j',k')\bigr|,\ \bigl|G(j,k;j',k')\bigr|,\ \bigl|\Delta_{S,Q}(j,k;j',k')\bigr|\\
\leq C\,2^{-|\tau|}\Bigl(1+2^{\max(j,j')}\bigl(\tfrac1S+\tfrac1Q\bigr)\Bigr)^2\bigl(1+2^{\min(j,j')}D(j,k;j',k')\bigr)^{-M}.
\end{multline*}
\item[\textup{(iv)}] \emph{Coarse longitudinal sampling.} Let $S,Q\geq1$ be arbitrary, let $j,j'\geq0$ be levels with $N:=L_j+L_{j'}\leq2S-1$, equivalently $S\geq2^j+2^{j'}$, and let the needlet centers be arbitrary with $\lambda_{j,k}\leq C_\lambda4^{-j}$. Then:
\begin{enumerate}
\item[\textup{(a)}] for all centers,
\begin{equation}\label{eq:secondary_identity}
\Delta_{S,Q}(j,k;j',k')=\sum_{\substack{r\in\mathbb Z\setminus\{0\}\\2|r|Q\leq N}}\ \int_{\mathbb S^2}\psi_{j',k'}(x)\,\overline{\psi_{j,k}(x)}\,e^{-i2rQ\varphi}\,dx ;
\end{equation}
\item[\textup{(b)}] the following bounds hold with $C=C(M,b)$ in the first inequality and $C=C(M,b,C_\lambda)$ in the second, uniformly in $j,j',k,k',S,Q$ and the center positions:
\begin{equation}\label{eq:secondary_bound}
\begin{aligned}
\bigl|\Delta_{S,Q}(j,k;j',k')\bigr|&\leq C\,\frac{L_j+L_{j'}}{Q}\,\sqrt{\lambda_{j,k}\lambda_{j',k'}}\,4^{\min(j,j')}\bigl(1+2^{\min(j,j')}D\bigr)^{-M}\\
&\leq C\,\frac{L_j+L_{j'}}{Q}\,2^{-|\tau|}\bigl(1+2^{\min(j,j')}D\bigr)^{-M};
\end{aligned}
\end{equation}
in particular $\Delta_{S,Q}(j,k;j',k')=0$ if $2Q>L_j+L_{j'}$.
\end{enumerate}
\end{enumerate}
\end{theorem}

\begin{proof} We prove the four parts in order, using only the assumptions stated in each.

 \emph{Part (i).}
By~\eqref{eq:Delta_as_remainder}, $\Delta_{S,Q}(j,k;j',k')=\mathcal R_{S,Q}[\psi_{j',k'}\overline{\psi_{j,k}}]$, and $\psi_{j',k'}\overline{\psi_{j,k}}$ is a polynomial of degree at most $L_j+L_{j'}=2(2^j+2^{j'})-2\leq2S-2$; Lemma~\ref{lem:grid_exactness} (here $Q\geq S$) gives $\mathcal R_{S,Q}=0$ on it.

\emph{Part (ii).}
By the symmetry of $\Delta_{S,Q}$ we may assume $j\leq j'$.

\par\smallskip\noindent Let us first record the exactness of the rule on low degrees.
Let $p,q$ be spherical polynomials with $\deg p+\deg q\leq2S-2$. Since $Q\geq S$, Lemma~\ref{lem:grid_exactness} gives
\begin{equation}\label{eq:low_exact}
\mathcal{R}_{S,Q}[p\bar q]=0.
\end{equation}

\par\smallskip\noindent Next we cut only the finer needlet.
The coarse needlet $\psi_{j,k}$ has degree at most $2^{j+1}-1$ and is not split.
Fix $\chi\in C^\infty(\mathbb{R})$ with $0\leq\chi\leq1$, $\chi=0$ on
$(-\infty,\theta]$ and $\chi=1$ on $[1,\infty)$, and set
\[
\psi^{>}_{j',k'}(x):=\sqrt{\lambda_{j',k'}}\sum_{\ell\geq0}
b\Bigl(\frac\ell{2^{j'}}\Bigr)\chi\Bigl(\frac\ell B\Bigr)\frac{2\ell+1}{4\pi}
P_\ell(x\cdot\xi_{j',k'}),
\qquad
\psi^{\leq}_{j',k'}:=\psi_{j',k'}-\psi^{>}_{j',k'}.
\]
Since $\chi(\ell/B)=1$ for $\ell\geq B$, $\psi^{\leq}_{j',k'}$ is a spherical
polynomial of degree at most $B-1$, and $(2^{j+1}-1)+(B-1)=2S-2$. By~\eqref{eq:low_exact},
$\mathcal{R}_{S,Q}[\psi^{\leq}_{j',k'}\psi_{j,k}]=0$, so that, by~\eqref{eq:Delta_as_remainder},
\begin{equation}\label{eq:split_delta}
\Delta_{S,Q}(j,k;j',k')=\mathcal{R}_{S,Q}\bigl[\psi^{>}_{j',k'}\,\psi_{j,k}\bigr].
\end{equation}

\par\smallskip\noindent We then bound the high part of the finer needlet pointwise.
The multiplier of $\psi^{>}_{j',k'}$ is $m(t)=b(t)\chi(2^{j'}t/B)$, nonnegative
and supported in $[\frac12,2]$. By the Leibniz rule, $m^{(i)}$ is a combination
of terms $b^{(a)}(t)(2^{j'}/B)^{i-a}\chi^{(i-a)}(2^{j'}t/B)$, $a\leq i$, which
vanish unless $t\geq\theta B/2^{j'}$; since $2^{j'}/B\leq c_0^{-1}$ by
(H2$'$), $\|m\|_{C^{\kappa}}\leq C(M,c_0,\theta)\,\varepsilon_{S,\theta}(j,j')$.
Lemma~\ref{lem:kernel} then gives
\begin{equation}\label{eq:pointwise_split}
|\psi^{>}_{j',k'}(x)|\leq
\frac{C\,\varepsilon_{S,\theta}(j,j')\,\sqrt{\lambda_{j',k'}}\,4^{j'}}{(1+2^{j'}d(x,\xi_{j',k'}))^{M+2}},
\end{equation}
while, by the same lemma applied to $m=b$,
\begin{equation}\label{eq:pointwise_coarse}
|\psi_{j,k}(x)|\leq C\sqrt{\lambda_{j,k}}\,4^{j}(1+2^jd(x,\xi_{j,k}))^{-M-2}
\end{equation}
(this is~\eqref{eq:localization_needlet} before using $\sqrt\lambda\leq C2^{-j}$).

\par\smallskip\noindent We conclude by combining the previous bounds.
For a function $f$, $|\mathcal{R}_{S,Q}[f]|\leq\sum_x|\mathsf{W}(x)||f(x)|
+\int|f|$. Apply this to~\eqref{eq:split_delta}, use~\eqref{eq:pointwise_split} and~\eqref{eq:pointwise_coarse},
and apply Lemma~\ref{lem:integrability}\,(b) for $\mu=\sum_x|\mathsf{W}(x)|\delta_x$
(here (H1) enters, and $S\geq B/2\geq(c_0/2)2^{j'}$) and for the Lebesgue
measure:
\[
|\Delta_{S,Q}(j,k;j',k')|
\leq C\,\varepsilon_{S,\theta}(j,j')\,\sqrt{\lambda_{j,k}\lambda_{j',k'}}\,4^{j}4^{j'}\,
4^{-j'}(1+2^jD)^{-M},
\]
which is~\eqref{eq:aliasing_bound_lam}; since $\sqrt{\lambda_{j,k}\lambda_{j',k'}}\leq C2^{-j-j'}$ and
$4^{\min(j,j')}2^{-j-j'}=2^{-|\tau|}$, it implies~\eqref{eq:aliasing_bound}.
Finally $b$ and all its derivatives vanish for arguments at least $2$, so $\varepsilon_{S,\theta}(j,j')=0$
when $\theta B/2^{j'}\geq2$, i.e.\ $S\geq2^j+2^{j'}/\theta$.

\emph{Part (iii).}
It suffices to consider $M\geq3$, since the estimate for $M=3$ implies those for $M=1,2$.
Let $j_*=\min(j,j')$, $j^*=\max(j,j')$, let $\xi$ and $\eta$ be the centers of the needlets of levels $j_*$ and $j^*$, so that $d(\xi,\eta)=D$, and put $a:=\frac1S+\frac1Q$.
Apply~\eqref{eq:localization_needlet} with exponent $M$ to the needlet of level $j_*$ and with exponent $2M$ to the other one; since $2^{j^*}\geq2^{j_*}$,
\[
\bigl|\psi_{j',k'}(x)\overline{\psi_{j,k}(x)}\bigr|\leq C\,2^{j_*+j^*}\bigl(1+2^{j_*}d(x,\xi)\bigr)^{-M}\bigl(1+2^{j_*}d(x,\eta)\bigr)^{-M}\bigl(1+2^{j^*}d(x,\eta)\bigr)^{-M}.
\]
Expanding the product, $(1+2^{j_*}d(x,\xi))(1+2^{j_*}d(x,\eta))\geq1+2^{j_*}(d(x,\xi)+d(x,\eta))\geq1+2^{j_*}D$, so that
\begin{equation}\label{eq:product_pointwise}
\bigl|\psi_{j',k'}(x)\overline{\psi_{j,k}(x)}\bigr|\leq C\,2^{j_*+j^*}\bigl(1+2^{j_*}D\bigr)^{-M}\bigl(1+2^{j^*}d(x,\eta)\bigr)^{-M}.
\end{equation}
Summing~\eqref{eq:product_pointwise} against the weights, with Lemma~\ref{lem:H1} (the measure $\mu=\sum_x\mathsf W(x)\delta_x$ satisfies the hypothesis of Lemma~\ref{lem:kernel_sum} with $\eta=a$) and $\rho=2^{-j^*}$,
\[
|\Gamma_{S,Q}|\leq C\,2^{j_*+j^*}(1+2^{j_*}D)^{-M}\bigl(2^{-j^*}+a\bigr)^2=C\,2^{-|\tau|}\bigl(1+2^{j^*}a\bigr)^2(1+2^{j_*}D)^{-M}.
\]
Integrating~\eqref{eq:product_pointwise} against the Lebesgue measure gives in the same way $|G|\leq C2^{-|\tau|}(1+2^{j_*}D)^{-M}$.
The bound for $\Delta_{S,Q}=\Gamma_{S,Q}-G$ follows.

 \emph{Part (iv).}
(a) Let $\ell\in\Lambda_j$, $\ell'\in\Lambda_{j'}$, so that $\ell+\ell'\leq N\leq2S-1$. We claim that
\begin{equation}\label{eq:I_spatial}
I_{S,Q}(\ell,m;\ell',m')=\sum_{r\in\mathbb Z}\int_{\mathbb S^2}Y_{\ell',m'}(x)\,\overline{Y_{\ell,m}(x)}\,e^{-i2rQ\varphi}\,dx .
\end{equation}
By~\eqref{eq:phase_cancel}, the longitudinal sum $\sum_{q}w^{(\varphi)}_qe^{i(m'-m)\varphi_q}$ in~\eqref{eq:I_SQ} equals $2\pi$ if $m'-m=2rQ$ for some $r\in\mathbb Z$ (necessarily unique), and $0$ otherwise.
In the second case the right-hand side of~\eqref{eq:I_spatial} also vanishes, because the integrand contains the factor $e^{i(m'-m-2rQ)\varphi}$ with $m'-m-2rQ\neq0$ for every $r$.
In the first case $m'-m$ is even, so $P_{\ell',m'}P_{\ell,m}$ is a polynomial in $t=\cos\vartheta$ of degree at most $\ell+\ell'\leq2S-1$ (Section~\ref{sec:background}) and the Gauss--Legendre rule is exact:
\[
I_{S,Q}(\ell,m;\ell',m')=2\pi\,c_{\ell',m'}c_{\ell,m}\sum_{p=0}^{S-1}W_p\,P_{\ell',m'}(t_p)P_{\ell,m}(t_p)=2\pi\,c_{\ell',m'}c_{\ell,m}\int_{-1}^1P_{\ell',m'}(t)P_{\ell,m}(t)\,dt .
\]
The integrand of the right-hand side of~\eqref{eq:I_spatial} for this $r$ equals $c_{\ell',m'}c_{\ell,m}P_{\ell',m'}(\cos\vartheta)P_{\ell,m}(\cos\vartheta)$, independent of $\varphi$, and its integral over $\mathbb S^2$ is the last expression; the terms with other values of $r$ vanish by the first case. This proves~\eqref{eq:I_spatial}.
Insert~\eqref{eq:I_spatial} in~\eqref{eq:Gamma_harmonic} and recognize, by the definition of the needlets, the expansion of $\psi_{j',k'}\overline{\psi_{j,k}}$:
\[
\Gamma_{S,Q}(j,k;j',k')=\sum_{r\in\mathbb Z}\int_{\mathbb S^2}\psi_{j',k'}(x)\,\overline{\psi_{j,k}(x)}\,e^{-i2rQ\varphi}\,dx .
\]
The product $\psi_{j',k'}\overline{\psi_{j,k}}$ is a spherical polynomial of degree at most $N$, so its Fourier modes in $\varphi$ have frequency at most $N$ in modulus and the integral vanishes unless $2|r|Q\leq N$. The term $r=0$ is $G(j,k;j',k')$, and~\eqref{eq:secondary_identity} follows.

(b) For every $r$, $\bigl|\int\psi_{j',k'}\overline{\psi_{j,k}}e^{-i2rQ\varphi}dx\bigr|\leq\int|\psi_{j',k'}||\psi_{j,k}|\,dx$. Using the pointwise bound~\eqref{eq:pointwise_coarse} (exponent $M+2$) for both needlets, and Lemma~\ref{lem:integrability}\,(b) for the Lebesgue measure
(whose hypothesis holds for every value of the parameter $S$, so one may take $S=2^{\max(j,j')}$ and $c_0=1$), this integral is at most
$C\sqrt{\lambda_{j,k}\lambda_{j',k'}}\,4^{\min(j,j')}(1+2^{\min(j,j')}D)^{-M}$, and $\sqrt{\lambda_{j,k}\lambda_{j',k'}}\,4^{\min(j,j')}\leq C2^{-|\tau|}$.
The number of integers $r\neq0$ with $2|r|Q\leq N$ is $2\lfloor N/(2Q)\rfloor\leq N/Q$, which gives~\eqref{eq:secondary_bound}. If $2Q>N$ the sum in~\eqref{eq:secondary_identity} is empty.
\end{proof}

\begin{remark}[On parts~(iii) and~(iv)]
\label{rem:secondary}
Part~(iii) requires no resolution condition: when $S$ or $Q$ is smaller than
$2^{\max(j,j')}$ only the amplitude grows, through the factor
$\bigl(1+2^{\max(j,j')}(\frac1S+\frac1Q)\bigr)^2$, while the decay in $D$ is unchanged.
It does not describe the vanishing of $\Delta_{S,Q}$ at high resolution, which comes
from exactness.
Part~(iv) covers $Q<S$, which part~(ii) does not. Its factor $(L_j+L_{j'})/Q$ is small
only for $Q\gg2^{\max(j,j')}$, whereas~\eqref{eq:secondary_identity} already gives
$\Delta_{S,Q}=0$ for $2Q>L_j+L_{j'}$, that is, for $Q$ of order $2^{\max(j,j')}$.
For positive cubatures exact through $L_j$ and $L_{j'}$ (Lemma~\ref{lem:packing}), the weighted Schur
test~\eqref{eq:schur_test} of Corollary~\ref{cor:operator_norm} applied to the $\lambda$-form of~\eqref{eq:secondary_bound}
gives $\|\Delta_{S,Q}^{(j\to j')}\|_{\mathrm{op}}\leq C\,(L_j+L_{j'})/Q$, for the block notation of Section~\ref{subsec:operator_norm}, whenever
$S\geq2^j+2^{j'}$.
Finally, the term of index $r$ in~\eqref{eq:secondary_identity} collects the secondary
harmonic shifts $m'-m=2rQ$ of Theorem~\ref{thm:final_needlet_coupling} over all degree
shifts $s$, so the bound holds for each $r$ but not for individual $s$.
\end{remark}

\begin{proposition}[Absolute localization for general cubature schemes]
\label{prop:universal_localization}
Let $\{(x,\mathsf{W}(x))\}$ be any finite weighted point set on
$\mathbb{S}^2$ satisfying \textup{(H1)} with a resolution parameter $S$,
and let $\Gamma(j,k;j',k'):=\sum_x\mathsf{W}(x)\psi_{j',k'}(x)\overline{\psi_{j,k}(x)}$.
If \textup{(H2)} holds, then for every integer $M\geq1$
\begin{multline*}
|\Gamma(j,k;j',k')|,\ |G(j,k;j',k')|,\ |\Gamma(j,k;j',k')-G(j,k;j',k')|\\
\leq\;C\,2^{-|\tau|}\bigl(1+2^{\min(j,j')}D(j,k;j',k')\bigr)^{-M},
\end{multline*}
with $C=C(M,b,c_0,C_W,C_\lambda)$. The same bounds hold with $2^{-|\tau|}$ replaced by
$\sqrt{\lambda_{j,k}\lambda_{j',k'}}\,4^{\min(j,j')}$, then with $C$ independent of $C_\lambda$.
\end{proposition}

\begin{proof}
Use~\eqref{eq:localization_needlet} with exponent $M+2$ for both needlets and
Lemma~\ref{lem:integrability}\,(b) for $\mu=\sum_x|\mathsf{W}(x)|\delta_x$ and
for the Lebesgue measure, exactly as in the proof of part~(ii).
The form with $\sqrt{\lambda_{j,k}\lambda_{j',k'}}\,4^{\min(j,j')}$ uses instead the pointwise bound with
$\sqrt\lambda$ of~\eqref{eq:pointwise_coarse}, since~\eqref{eq:localization_needlet} already contains
$\sqrt\lambda\leq C2^{-j}$.
\end{proof}

\begin{remark}[Universality of the localization bounds]
\label{rem:universality}
For a fixed needlet system, the continuous Gram matrix $G$ is independent of the sampling rule.
In Proposition~\ref{prop:universal_localization}, needlet localization~\eqref{eq:localization_needlet}
gives the spatial decay, while the bound on the center weights gives
\[
\sqrt{\lambda_{j,k}\lambda_{j',k'}}\,4^{\min(j,j')}
\leq C_\lambda\,2^{-j-j'+2\min(j,j')}=C_\lambda\,2^{-|j-j'|}.
\]
The number of centers alone does not imply this cross-scale bound.
Both estimates apply to the full couplings after summation over harmonic shifts.
On the uniform grid, the sets $\mathcal H_0$, $\mathcal H_{\mathcal A}$ and
$\mathcal H_{\mathcal B}$ of Theorem~\ref{thm:final_needlet_coupling} further restrict
the admissible level differences for each contribution.
\end{remark}

\begin{remark}[Amplitude of the aliasing correction]
\label{rem:amplitude}
Let $j\leq j'$. The amplitude in Theorem~\ref{thm:localization}\,(ii) can remain positive at exactness.
Indeed, for $Q\geq S=2^j+2^{j'}$ we have $B=2^{j'+1}$. Taking $\theta=1/2$ in
\eqref{eq:epsilon_def} gives $\varepsilon_{S,1/2}(j,j')\geq b(1)=1$ by the partition of unity,
even though the block vanishes.
Under \textup{(H2$'$)} and $Q\geq S$, the suprema in~\eqref{eq:epsilon_def} vanish
once $S\geq2^j+2^{j'}/\theta$. Taking $\theta\uparrow1$ brings this sufficient condition
closer to exactness, but rescaling a fixed smooth cutoff to $[\theta,1]$ introduces
a factor of order $(1-\theta)^{-\kappa}$ in the estimate.
For two-sided bounds just below the threshold, see Theorem~\ref{thm:two_sided}
and Figure~\ref{fig:two_sided}.
In~\eqref{eq:aliasing_bound}, the spatial factor is comparable to one for spatially close centers, $D\lesssim2^{-\min(j,j')}$:
for these the bound reduces to $C\varepsilon_{S,\theta}(j,j')\,2^{-|\tau|}$, although individual entries can still vanish by cancellation even when the block norm is positive.
For $D\geq R\,2^{-\min(j,j')}$, $R\geq1$, the spatial factor is at most $R^{-M}$; thus entries between distant centers,
such as centers at opposite poles, are $O(2^{-M\min(j,j')})$ relative to the amplitude.
\end{remark}

\subsection{Matrix form and operator norms of aliasing blocks}
\label{subsec:operator_norm}

Let $J\geq0$ be the highest level considered. Let
\[
\mathbf t=\bigl(T(x_{0,0}),\ldots,T(x_{0,2Q-1}),T(x_{1,0}),\ldots,T(x_{S-1,2Q-1})\bigr)^{\!\top}
\]
be the vector of the sampled values of the field, with the nodes ordered by increasing $p$ and, for each $p$, by increasing $q$.
Let $\Psi$ be the matrix with $2QS$ rows whose columns are the sampled needlets
$\boldsymbol\psi_{j,k}=\bigl(\psi_{j,k}(x_{p,q})\bigr)_{p,q}$, $0\leq j\leq J$, $k\in\Xi_j$, where $\Xi_j$ is the index set of the centers of level $j$,
and let $\mathbf W=\operatorname{diag}\bigl(\mathsf W(x_{p,q})\bigr)$ be the diagonal matrix of the quadrature weights, with the same ordering.
The definitions of Section~\ref{subsec:needlet_coupling_structure} then read
\[
\widetilde{\boldsymbol\beta}=\Psi^*\mathbf W\,\mathbf t,
\qquad
\Gamma_{S,Q}=\Psi^*\mathbf W\Psi,
\qquad
\Delta_{S,Q}=\Psi^*\mathbf W\Psi-G .
\]
Thus $\Gamma_{S,Q}$ is the Gram matrix of the sampled needlets for the discrete inner product defined by the quadrature rule, while $G$ is their Gram matrix in $L^2(\mathbb S^2)$;
here these matrices and the coefficient vector are restricted to levels $0,\ldots,J$.
Since the needlets are real, both Gram matrices are real symmetric, and so is $\Delta_{S,Q}$.
For levels $j,j'$ we write
$\Delta_{S,Q}^{(j\to j')}:=\bigl[\Delta_{S,Q}(j,k;j',k')\bigr]_{k\in\Xi_j,\,k'\in\Xi_{j'}}$
for the corresponding block, target level first; by symmetry
$\Delta_{S,Q}^{(j'\to j)}=(\Delta_{S,Q}^{(j\to j')})^{\top}$, so it suffices to consider $j\leq j'$.
The entrywise structure of $\Delta_{S,Q}$ is described by Theorem~\ref{thm:final_needlet_coupling} and Theorem~\ref{thm:localization}\,(ii) (for $Q<S$, see Theorem~\ref{thm:localization}\,(iv) and Remark~\ref{rem:secondary}\,(b)).
The following corollary translates the pointwise bound of Theorem~\ref{thm:localization}\,(ii) into an operator-norm estimate for a single block, as used in the
statistical applications in Section~\ref{sec:random_fields}.

\begin{corollary}[Operator norm of an aliasing block]
\label{cor:operator_norm}
Let $Q\geq S$, $\theta\in(0,1)$, and let $j\leq j'$ be levels satisfying \textup{(H2$'$)}.
Assume that the center weights at levels $j$ and $j'$ are positive and that the
corresponding cubatures are exact through degrees $L_j$ and $L_{j'}$. Then
\begin{equation}\label{eq:opnorm_bound}
\bigl\|\Delta_{S,Q}^{(j\to j')}\bigr\|_{\mathrm{op}}\;\leq\;C\,\varepsilon_{S,\theta}(j,j'),
\end{equation}
where $\|\cdot\|_{\mathrm{op}}$ is the operator norm from $\ell^2(\Xi_{j'})$ to
$\ell^2(\Xi_j)$, $\varepsilon_{S,\theta}$ is defined in~\eqref{eq:epsilon_def} with
$M=3$, and $C=C(b,c_0,C_W,\theta)$.
\end{corollary}

By Theorem~\ref{thm:localization}\,(i) the block vanishes for $S\geq2^j+2^{j'}$,
so~\eqref{eq:opnorm_bound} is of interest only below this threshold.

\begin{remark}[Clustering of the centers]
The weighted Schur estimate~\eqref{eq:schur_test} requires only the packing bound
of Lemma~\ref{lem:packing} to control clustering. For the tensor Gauss rule of
Remark~\ref{rem:tightness}, the number of centers within distance $2\cdot2^{-j}$
of a pole is of order $2^j$, yet their total weight is $O(4^{-j})$ by that lemma.
Thus~\eqref{eq:opnorm_bound} holds without quasi-uniformity of the centers.
\end{remark}

\subsection{Sharpness of the operator-norm bound near the exactness threshold}
\label{subsec:sharpness}

Corollary~\ref{cor:operator_norm} bounds $\|\Delta_{S,Q}^{(j\to j')}\|_{\mathrm{op}}$ by the amplitude $\varepsilon_{S,\theta}(j,j')$, which vanishes at the right resolution but is only a switch, not a measure of the size of the block (Remark~\ref{rem:amplitude}).
This subsection gives two-sided bounds for the operator norm in a specified range just below the sufficient colatitudinal threshold $S=2^j+2^{j'}$, in terms of the values taken by the window $b$ near the edges of its support. Theorem~\ref{thm:two_sided}\,(iii) states non-vanishing under an additional positivity assumption on the window.
Throughout, as in Section~\ref{subsec:needlet_coupling_structure}, the complete needlet family is a Parseval frame for the subspace orthogonal to constants. We assume positive center cubatures exact through degree $2L_j$ at every level $j$, which ensure this property.

We apply Proposition~\ref{prop:isometric_reduction} with $\mathcal X=\mathcal G_{S,Q}$ and suppress the grid subscript on $\boldsymbol{\mathcal E}^{(j,j')}_{\mathcal X}$.

For the uniform grid the entries with $m=m'=0$ can be computed in closed form at the first degrees at which the Gauss--Legendre rule fails, and this gives a lower bound that holds for every $Q$.

\begin{lemma}[Gauss--Legendre remainder at degree $2S$]
\label{lem:GL_remainder}
Let $t_p$ and $W_p$ be the nodes and weights of the $S$-point Gauss--Legendre rule, $\mathsf r_S[f]:=\sum_pW_pf(t_p)-\int_{-1}^1f(t)\,dt$, $\widetilde P_\ell:=\sqrt{(2\ell+1)/2}\,P_\ell$ and $\omega_n:=4^{-n}\binom{2n}{n}$.
\begin{enumerate}
\item[\textup{(a)}] If $\ell+\ell'=2S$, then
\begin{equation*}
\mathsf r_S\bigl[\widetilde P_\ell\widetilde P_{\ell'}\bigr]=-\gamma_S(\ell,\ell'),
\end{equation*}
where
\begin{equation*}
\gamma_S(\ell,\ell'):=\frac{\sqrt{(2\ell+1)(2\ell'+1)}}{2S+1}\,\frac{\omega_\ell\,\omega_{\ell'}}{\omega_S^2}\ \geq\ 1-\frac1{4S+2}.
\end{equation*}
\item[\textup{(b)}] $\displaystyle\Bigl(\sum_pW_p\,\widetilde P_{2S}(t_p)\Bigr)^2\geq\frac\pi4\Bigl(\frac{4S+1}{2S+1}\Bigr)^2\geq\frac{25\pi}{36}$.
\end{enumerate}
\end{lemma}

To control the operator norm uniformly in the number of active degrees, we first bound the sampling
operator on the entire space of spherical polynomials of degree at most $2S-1$.

\begin{lemma}[Marcinkiewicz--Zygmund bound for spherical polynomials]
\label{lem:MZ_shell}
There is an absolute constant $C_{\mathrm{MZ}}\geq1$ such that, for $Q\geq S\geq1$ and every
spherical polynomial $f$ of degree at most $2S-1$,
\[
\sum_{x\in\mathcal G_{S,Q}}\mathsf W(x)\,|f(x)|^2
\leq C_{\mathrm{MZ}}\int_{\mathbb S^2}|f(y)|^2\,dy .
\]
For $\deg f\leq S-1$ the discrete and continuous squared norms agree.
\end{lemma}

For degrees below $S$, exactness suffices. For higher degrees, the proof in Appendix~\ref{app:mz} combines a smooth reproducing kernel with the weight estimate of Lemma~\ref{lem:H1}.

The following elementary observation lets us use the zeros of the quadrature error before estimating its norm.

\begin{lemma}[Diagonal weights on the support of a matrix]
\label{lem:diag_weights}
Let $E$ be a rectangular matrix and let $A=\operatorname{diag}(a_i)$ and $B=\operatorname{diag}(b_k)$
have nonnegative entries. If $a_i b_k\leq u$ whenever $E_{ik}\ne0$, with $u\geq0$, then
\[
 \|AEB\|_{\mathrm{op}}\leq u\,\|E\|_{\mathrm{op}} .
\]
\end{lemma}

Throughout the rest of this subsection $\Delta^{(j\to j')}=\Delta_{S,Q}^{(j\to j')}$ is the block of the aliasing correction of the uniform grid $\mathcal G_{S,Q}$, with $\mathsf W=\frac\pi QW_p$, and $\|\cdot\|$ is the operator norm.
For $j,j'\geq1$, $\Lambda_j$ is the set of all integers in the open interval $(2^{j-1},2^{j+1})$; write $b_\ell:=b(\ell/2^j)$ and $b'_{\ell'}:=b(\ell'/2^{j'})$.

\begin{theorem}[Two-sided bounds near the exactness threshold]
\label{thm:two_sided}
Let $j,j'\geq1$, $S\geq1$, and put $\nu:=2^j+2^{j'}-S$ \textup{(}so that $\nu\geq1$ means that $S$ is below the threshold $2^j+2^{j'}$ of Lemma~\ref{lem:grid_exactness}\textup{)}.
Define
\[
\underline\varepsilon_S(j,j'):=\max_{\substack{\ell\in\Lambda_j,\ \ell'\in\Lambda_{j'}\\ \ell+\ell'=2S}}b_\ell\,b'_{\ell'},
\qquad
\overline\varepsilon_S(j,j'):=\max_{\substack{\ell\in\Lambda_j,\ \ell'\in\Lambda_{j'}\\ \ell+\ell'\geq2S}}b_\ell\,b'_{\ell'}
\]
where a maximum over the empty set is zero. Then $0\leq\underline\varepsilon_S\leq\overline\varepsilon_S\leq1$.
\begin{enumerate}
\item[\textup{(i)}] \emph{Lower bound.} For every $Q\geq1$,
\[
\bigl\|\Delta^{(j\to j')}\bigr\|\ \geq\ \Bigl(1-\frac1{4S+2}\Bigr)\,\underline\varepsilon_S(j,j').
\]
\item[\textup{(ii)}] \emph{Upper bound.} If $Q\geq S$ and $1\leq \nu\leq2^{\min(j,j')}$, then
\[
\bigl\|\Delta^{(j\to j')}\bigr\|\ \leq\ C_{\mathrm{MZ}}\,\overline\varepsilon_S(j,j'),
\]
where $C_{\mathrm{MZ}}$ is the absolute constant of Lemma~\ref{lem:MZ_shell}.
\item[\textup{(iii)}] \emph{The threshold is sharp.} If $b>0$ on $(\frac12,2)$, then $\Delta^{(j\to j')}\neq0$ for every $Q\geq1$ and every integer $S$ with $2^{j-2}+2^{j'-2}+1\leq S\leq2^j+2^{j'}-1$.
\item[\textup{(iv)}] \emph{Monotone windows.} If $b$ is nonincreasing on $[1,2]$ and $1\leq \nu\leq2^{\min(j,j')}$, then $\overline\varepsilon_S=\underline\varepsilon_S$, so that for $Q\geq S$
\[
\Bigl(1-\frac1{4S+2}\Bigr)\,\underline\varepsilon_S(j,j')\ \leq\ \bigl\|\Delta^{(j\to j')}\bigr\|\ \leq\ C_{\mathrm{MZ}}\,\underline\varepsilon_S(j,j').
\]
\end{enumerate}
\end{theorem}

\begin{proof}
(i) By Proposition~\ref{prop:isometric_reduction} the norm of $\Delta^{(j\to j')}$ is that of $F_j\boldsymbol{\mathcal E}F_{j'}$, hence at least the modulus of any of its entries.
Take $\ell\in\Lambda_j$, $\ell'\in\Lambda_{j'}$ with $\ell+\ell'=2S$ and the entry with $m=m'=0$.
Since $Y_{\ell,0}(x)=(2\pi)^{-1/2}\widetilde P_\ell(\cos\vartheta)$, the longitudinal weights add up to $2\pi$ for every $Q$, and $\int_{-1}^1\widetilde P_\ell\widetilde P_{\ell'}=\delta_{\ell\ell'}$, this entry is $b_\ell b'_{\ell'}\,\mathsf r_S[\widetilde P_\ell\widetilde P_{\ell'}]$, of modulus $b_\ell b'_{\ell'}\gamma_S(\ell,\ell')\geq(1-\frac1{4S+2})\,b_\ell b'_{\ell'}$ by Lemma~\ref{lem:GL_remainder}. Maximize over $(\ell,\ell')$.

(ii) The condition $\nu\leq2^{\min(j,j')}$ gives $S\geq2^{\max(j,j')}$, so both bands lie in
degrees at most $2S-1$. On the space of all spherical polynomials up to this degree, let
$Vf=(\sqrt{\mathsf W(x)}f(x))_x$. By Lemma~\ref{lem:MZ_shell},
$0\leq V^*V\leq C_{\mathrm{MZ}}I$, whence $\|V^*V-I\|\leq C_{\mathrm{MZ}}$.
In the orthonormal harmonic basis, $E=\boldsymbol{\mathcal E}^{(j,j')}_{S,Q}$ is the submatrix
of $V^*V-I$ with row degrees in $\Lambda_j$ and column degrees in $\Lambda_{j'}$.
In particular $\|E\|\leq C_{\mathrm{MZ}}$, whether or not the two bands overlap.

By Lemma~\ref{lem:grid_exactness}, $E_{\ell m,\ell'm'}\ne0$ requires $\ell+\ell'\geq2S$,
since $Q\geq S$. On these entries $b_\ell b'_{\ell'}\leq\overline\varepsilon_S$.
Lemma~\ref{lem:diag_weights} and Proposition~\ref{prop:isometric_reduction} give
\[
 \|\Delta^{(j\to j')}\|=\|F_j E F_{j'}\|
 \leq\overline\varepsilon_S\,\|E\|\leq C_{\mathrm{MZ}}\,\overline\varepsilon_S .
\]

(iii) Since $b>0$ on $(\frac12,2)$, $b_\ell b'_{\ell'}>0$ for all $\ell\in\Lambda_j$, $\ell'\in\Lambda_{j'}$. The sums $\ell+\ell'$ cover all integers from $2^{j-1}+2^{j'-1}+2$ to $2^{j+1}+2^{j'+1}-2$, so $\underline\varepsilon_S>0$ when $2S$ is in this range, i.e.\ for the integers $S$ of the statement, and (i) applies, for every $Q$.

(iv) Write $n=2^j$, $n'=2^{j'}$. Since $\nu\leq\min(n,n')$, we have $2S\geq n+n'$.
For $\ell\in\Lambda_j$ and $\ell'\in\Lambda_{j'}$ with $\ell+\ell'\geq2S$, choose integers
\[
 k\in[\min(\ell,n),\ell],\qquad k'\in[\min(\ell',n'),\ell'],\qquad k+k'=2S .
\]
Such a pair exists because the two intervals have integer endpoints and the sum of their lower endpoints
is at most $n+n'\leq2S$. Both degrees remain in their respective bands. Each degree that changes
decreases towards the peak of its window while staying on the nonincreasing branch. Hence
$b_\ell b'_{\ell'}\leq b_k b'_{k'}\leq\underline\varepsilon_S$.
Taking the maximum proves the equality, and (i) and (ii) give the bounds.
\end{proof}

\begin{corollary}[Explicit windows]
\label{cor:explicit_window}
Assume that, for some constants $0<a_1\leq a_2$, $0<c_1\leq c_2$ and $v_0\in(0,1]$, the window satisfies
\begin{equation}\label{eq:window_edge}
a_1\,e^{-c_2/v}\ \leq\ b(2-v)\ \leq\ a_2\,e^{-c_1/v},\qquad0<v\leq v_0 .
\end{equation}
Let $j,j'\geq1$, $Q\geq S$ and $S=2^j+2^{j'}-\nu$ with $1\leq \nu\leq\frac{v_0}2\,2^{\min(j,j')}$. Then
\[
a_1^2\Bigl(1-\frac1{4S+2}\Bigr)e^{-c_2\varrho(\nu)}
\ \leq\ \bigl\|\Delta^{(j\to j')}\bigr\|\ \leq\
C_{\mathrm{MZ}}\,a_2^2 e^{-c_1\varrho(\nu)},
\]
where
\[
 \varrho(\nu):=\min_{\substack{r,r'\in\mathbb N,\ r,r'\geq1\\r+r'=2\nu}}
 \left(\frac{2^j}{r}+\frac{2^{j'}}{r'}\right)
 \geq \frac{(2^{j/2}+2^{j'/2})^2}{2\nu}.
\]
For $j=j'$ equality holds and $\varrho(\nu)=2^{j+1}/\nu$.
\end{corollary}

\begin{remark}[The standard window]
\label{rem:standard_window}
Let $s(x):=\bigl(1+\exp(\frac1x-\frac1{1-x})\bigr)^{-1}$ for $0<x<1$, $s:=0$ on $(-\infty,0]$ and $s:=1$ on $[1,\infty)$, and define the \emph{standard window} by $b^2(u):=s(2u-1)$ for $\frac12\leq u\leq1$, $b^2(u):=s(2-u)$ for $1\leq u\leq2$, $b:=0$ elsewhere.
Since $s(x)+s(1-x)=1$, this $b$ is $C^\infty$, $0\leq b\leq1$, $\sum_{j\geq0}b^2(x/2^j)=1$ for $x\geq1$, $b>0$ on $(\frac12,2)$, and $b$ is nonincreasing on $[1,2]$.
For $0<v\leq1/2$, the definition gives $\tfrac e2e^{-1/v}\leq s(v)\leq e^2e^{-1/v}$.
These bounds also hold on $[1/2,1]$ since $\tfrac e2e^{-1/v}\leq1/2\leq s(v)\leq1\leq e^2e^{-1/v}$ there.
Thus~\eqref{eq:window_edge} holds with $a_1=\sqrt{e/2}$, $a_2=e$, $c_1=c_2=1/2$ and $v_0=1$.

For $j=j'$, $Q\geq S$ and $S=2^{j+1}-\nu$, the estimate extends to the full range of
Theorem~\ref{thm:two_sided}\,(ii). In fact,
\[
 \frac e2\Bigl(1-\frac1{4S+2}\Bigr)e^{-2^j/\nu}
 \leq\|\Delta^{(j\to j)}\|
 \leq C_{\mathrm{MZ}}\,e^2 e^{-2^j/\nu},
 \qquad 1\leq\nu\leq2^j .
\]
Indeed, choosing $\ell=\ell'=S$ gives $\underline\varepsilon_S\geq s(\nu/2^j)$.
For the upper bound, $b(2-v)\leq e\,e^{-1/(2v)}$ still holds for $1<v<3/2$ because $b\leq1$.
For $r,r'\geq1$ as in the proof of Corollary~\ref{cor:explicit_window} with $r+r'\leq2\nu$,
$2^j/r+2^j/r'\geq2^{j+1}/\nu$. Hence $\overline\varepsilon_S\leq e^2 e^{-2^j/\nu}$.
The two constants in the comparison $\|\Delta^{(j\to j)}\|\asymp e^{-2^j/\nu}$ are independent
of both $j$ and $\nu$.
\end{remark}

\section{Applications to random fields}
\label{sec:random_fields}

\subsection{Band-limited random fields}
\label{subsec:band_limited_fields}

We work within the framework of Section~\ref{sec:background}:
$T$ is a centered isotropic random field with harmonic
expansion~\eqref{eq:harmexp} and angular power
spectrum $\{C_\ell\}$ as in~\eqref{eq:isotropic_cov}.
The band-limited assumption $a_{\ell,m}=0$ for $\ell>\ell_{\max}$ makes it
possible to formulate exact sampling conditions for the recovery
of harmonic and needlet coefficients;
the following theorem gives a sufficient condition.

\begin{theorem}[Exact recovery of a band-limited random field]
\label{thm:bandlimited_recovery}
Let $T$ be a random field band-limited at degree $\ell_{\max}$, and consider the
uniform spherical sampling grid with $S$ latitudinal
nodes and $2Q$ longitudinal nodes. If
\begin{equation}
\label{eq:band_limit_threshold}
   S\geq \ell_{\max}+1,
\qquad
Q>\ell_{\max}, 
\end{equation}

then the discrete harmonic coefficients are exact,
\[
\widetilde a_{\ell,m}=a_{\ell,m},
\qquad
0\leq\ell\leq \ell_{\max},
\quad
|m|\leq\ell.
\]
Consequently, for every needlet level $j$ whose spectral support is
contained in $\{0,\ldots,\ell_{\max}\}$,
\[
\widetilde\beta_{j,k}=\beta_{j,k}.
\]
\end{theorem}

\begin{proof}
Since $T=\sum_{\ell'\leq\ell_{\max}}\sum_{|m'|\leq\ell'}a_{\ell',m'}Y_{\ell',m'}$, for $0\leq\ell\leq\ell_{\max}$ and $|m|\leq\ell$ we have
\[
\widetilde a_{\ell,m}-a_{\ell,m}
=\sum_{\ell'\leq\ell_{\max}}\sum_{|m'|\leq\ell'}a_{\ell',m'}
\Bigl(\sum_{p=0}^{S-1}\sum_{q=0}^{2Q-1}\mathsf W(x_{p,q})\,Y_{\ell',m'}(x_{p,q})\overline{Y_{\ell,m}(x_{p,q})}-\int_{\mathbb S^2}Y_{\ell',m'}\overline{Y_{\ell,m}}\,dx\Bigr).
\]
Each bracket vanishes by Lemma~\ref{lem:grid_exactness}: the degrees satisfy $\ell+\ell'\leq2\ell_{\max}\leq2S-2$ and $\ell+\ell'\leq2\ell_{\max}<2Q$.
Hence $\widetilde a_{\ell,m}=a_{\ell,m}$.
Finally, the needlet coefficients are finite linear combinations of the harmonic coefficients: whenever the support of the needlet window is contained in the band $0\leq\ell\leq\ell_{\max}$,
exact harmonic recovery implies $\widetilde\beta_{j,k}=\beta_{j,k}$.
\end{proof}

The longitudinal condition $Q>\ell_{\max}$ suffices here because only orders $|m|\leq\ell_{\max}$ occur.
For arbitrary fields Theorem~\ref{thm:final_needlet_coupling}\,(b) uses $Q\geq S$ to suppress secondary aliases.

\begin{remark}[Full-band recovery and individual needlet levels]
\label{rem:bandlimited_sharp}
The conditions in~\eqref{eq:band_limit_threshold} are necessary to guarantee exact recovery of all harmonic coefficients through degree $\ell_{\max}$, uniformly over fields supported in that band. For an individual needlet level, the sufficient conditions in part~(d) can be weaker.

\emph{(a) Colatitudes.} If $S\leq \ell_{\max}$, the $S$ Gauss--Legendre nodes are the zeros of $P_S$, so $Y_{S,0}$ vanishes at every sampling point and
$\widetilde a_{S,0}=0$ for every field. For a centered real isotropic field with spectrum supported at degree $S$ and $C_S>0$, this gives $\mathbb E|\widetilde a_{S,0}-a_{S,0}|^2=C_S>0$; such a field belongs to the prescribed band.

\emph{(b) Longitudes.} It remains to consider $S\geq\ell_{\max}+1$. For any $1\leq Q\leq\ell_{\max}$, take a centered real isotropic field with spectrum supported at degree $Q$ and $C_Q>0$.
The Gauss--Legendre rule is exact for $(1-t^2)^Q$, the colatitudinal factor of $|Y_{Q,Q}|^2$, since $2Q\leq2\ell_{\max}\leq2S-2$.
Also $e^{2iQ\varphi_q}=1$ at every sampled longitude. With the harmonic convention of Section~\ref{sec:background},
\[
I_{S,Q}(Q,-Q;Q,-Q)=I_{S,Q}(Q,-Q;Q,Q)=1.
\]
For the target order $-Q$, the only source orders in $[-Q,Q]$ selected by the longitudinal rule are $-Q$ and $Q$. Hence
\[
\widetilde a_{Q,-Q}=a_{Q,-Q}+a_{Q,Q},
\qquad
\mathbb E|\widetilde a_{Q,-Q}-a_{Q,-Q}|^2=C_Q>0.
\]
This proves failure of uniform harmonic recovery for every $Q\leq\ell_{\max}$, without assuming monotonicity of the aliasing pattern in $Q$.

\emph{(c) Comparison.} For $d=2$ the sufficient condition~\eqref{eq:band_limit_threshold} is the one of Theorem~4 in~\cite{durpat19}
(there $Q>\ell_{\max}$ is the number of Gauss nodes and $M>\ell_{\max}$ is half the number of longitudes, so $S\leftrightarrow Q$ and $Q\leftrightarrow M$):
the two statements agree, and parts~(a)--(b) show necessity for uniform recovery of all harmonic coefficients within the band on the uniform grid.

\emph{(d) Recovery of a single needlet level.} For a fixed $j\geq0$, sufficient conditions for $\widetilde\beta_{j,k}=\beta_{j,k}$ for every $k$ and every field band-limited at $\ell_{\max}$ are
\[
\ell_{\max}+L_j\leq2S-1,
\qquad
\ell_{\max}+L_j<2Q.
\]
Indeed, apply Lemma~\ref{lem:grid_exactness} to $T$ and $\psi_{j,k}$, whose degrees sum to at most $\ell_{\max}+L_j$; for a random field the argument applies realization by realization.
For example, if $\ell_{\max}=4$ and $j=1$, then $L_j=3$ and $S=Q=4$ satisfy these inequalities, since $7\leq7$ and $7<8$. All level-one needlet coefficients are therefore exact, although both conditions in~\eqref{eq:band_limit_threshold} fail.
The criterion in part~(d) is sufficient; no necessity or optimality for an individual level is asserted.
\end{remark}

\subsection{Needlet band-power estimator}
\label{subsec:needlet_power_spectrum}

For an isotropic random field, the harmonic representation of~\eqref{eq:needlet_coefficients} and the covariance~\eqref{eq:isotropic_cov} give
\begin{equation}
\mathbb E|\beta_{j,k}|^2
=
\lambda_{j,k}
\sum_{\ell\in\Lambda_j}
b^2\left(\frac{\ell}{2^j}\right)
\frac{2\ell+1}{4\pi}
C_\ell.
\label{eq:needlet_coeff_variance}
\end{equation}
Indeed, the sum over orders reduces by the addition theorem to
$\sum_{m=-\ell}^{\ell}|Y_{\ell,m}(\xi_{j,k})|^2=(2\ell+1)/(4\pi)$.

This motivates the usual needlet band-power estimator at
resolution level $j$ (see~\cite{bkmpAoS,fay08,fayguilloux11}),
\begin{equation}
\widehat C_j^{\,N}
=
\frac{1}{4\pi}
\sum_{k=1}^{K_j}
|\beta_{j,k}|^2.
\label{eq:needlet_power_estimator}
\end{equation}
The normalization is consistent with the needlet cubature weights,
for which
\[
\sum_{k=1}^{K_j}\lambda_{j,k}=4\pi.
\]
Its expectation is
\begin{align}
\mathbb E\left[\widehat C_j^{\,N}\right]
&=
\frac{1}{4\pi}
\sum_{k=1}^{K_j}
\lambda_{j,k}
\sum_{\ell\in\Lambda_j}
b^2\left(\frac{\ell}{2^j}\right)
\frac{2\ell+1}{4\pi}
C_\ell
\nonumber\\
&=
\sum_{\ell\in\Lambda_j}
b^2\left(\frac{\ell}{2^j}\right)
\frac{2\ell+1}{4\pi}
C_\ell.
\label{eq:needlet_power_expectation}
\end{align}
Thus, $\widehat C_j^{\,N}$ estimates the band power in~\eqref{eq:needlet_power_expectation}, a weighted sum rather than a normalized average of the $C_\ell$.

Under Condition~\ref{cond:powerlaw},
$\mathbb{E}[\widehat{C}_j^{\,N}]\asymp 2^{j(2-\alpha)}$
by~\eqref{eq:needlet_power_expectation}: the window $b^2(\ell/2^j)$ is supported on
$2^{j-1}<\ell<2^{j+1}$, a range of $\asymp2^j$ multipoles on which
$(2\ell+1)C_\ell\asymp2^{j(1-\alpha)}$.

The discrete estimator is obtained by replacing the needlet coefficients $\beta_{j,k}$ in~\eqref{eq:needlet_power_estimator}
with their sampled counterparts $\widetilde\beta_{j,k}$,
\begin{equation*}
\widehat{\widetilde C}_j^{\,N}
=
\frac{1}{4\pi}
\sum_{k=1}^{K_j}
|\widetilde\beta_{j,k}|^2.
\end{equation*}
Because $T$ is centered and both coefficient maps are linear, $\mathbb E(\widetilde\beta_{j,k}-\beta_{j,k})=0$. The aliasing bias below is the difference $\mathbb E[\widehat{\widetilde C}_j^{\,N}]-\mathbb E[\widehat C_j^{\,N}]$ for the quadratic power estimator.

Since $\widetilde{\boldsymbol\beta}=\boldsymbol\beta+\Delta_{S,Q}\boldsymbol\beta$ (see~\eqref{eq:needlet_aliasing_error}), the effect of the sampling scheme on the estimator is governed by the aliasing correction $\Delta_{S,Q}=\Gamma_{S,Q}-G$.
By Theorem~\ref{thm:final_needlet_coupling}, for target levels $j\leq J_N$ this correction contains secondary aliases, which vanish for $Q\geq S$, and primary aliases:
once longitudinal aliasing has been eliminated, any remaining discrepancy between the discrete and the continuous needlet power spectra is due to primary aliasing.
The following results quantify it; see also~\cite{dlmejs} for a related analysis in the
Whittle estimation framework.

\medskip\noindent\emph{The bias for a general sampling rule.}
With exact center cubatures, isotropy and exact integration of constants by the sampling rule determine the sign of the bias.
To quantify it, we separate the quadrature errors at each degree from the contributions of the spectrum and the needlet window.

\begin{proposition}[Exact bias of the needlet band-power estimator]
\label{prop:ps_bias_exact}
Let $T$ be a centered real isotropic random field on $\mathbb S^2$ with angular power spectrum $C_\ell\geq0$, $C_0=0$, $\sum_\ell(2\ell+1)C_\ell<\infty$.
Let $\mathcal X=\{(x,\mathsf W(x))\}$ be a finite set of points with real weights such that $\sum_x\mathsf W(x)=4\pi$ \textup{(}the uniform grid, the equiangular scheme and HEALPix are examples\textup{)}, and let
$\widetilde\beta_{j,k}:=\sum_x\mathsf W(x)T(x)\psi_{j,k}(x)$, where the needlet centers carry positive weights with cubature exact through degree $2L_j$ \textup{(}they need not be related to $\mathcal X$\textup{)}.
For $L\geq0$ and $j\geq0$ put
\[
e_L(\mathcal X):=\sum_{M=-L}^{L}\Bigl|\sum_x\mathsf W(x)Y_{L,M}(x)\Bigr|^2\geq0,
\]
\[
g_L^{(j)}:=\sum_{\ell\in\Lambda_j}\ \sum_{\ell'\geq1}b^2\Bigl(\frac\ell{2^j}\Bigr)C_{\ell'}\,(2\ell+1)(2\ell'+1)\begin{pmatrix}\ell&\ell'&L\\0&0&0\end{pmatrix}^2\geq0 .
\]
Then for every $j\geq0$,
\[
\mathbb E\bigl[\widehat{\widetilde C}_j^{\,N}\bigr]-\mathbb E\bigl[\widehat C_j^{\,N}\bigr]
=\frac1{16\pi^2}\sum_{L\geq1}g_L^{(j)}\,e_L(\mathcal X)\ \geq\ 0 ,
\]
and the cross term $\mathbb E\langle\boldsymbol\beta_j,\widetilde{\boldsymbol\beta}_j-\boldsymbol\beta_j\rangle$ vanishes, so that the bias equals $\frac1{4\pi}\mathbb E\|\widetilde{\boldsymbol\beta}_j-\boldsymbol\beta_j\|^2$.
\end{proposition}

\begin{proof}
\par\smallskip\noindent We first reduce to the harmonic coefficients.
Let $\widetilde a_{\ell,m}:=\sum_x\mathsf W(x)T(x)\overline{Y_{\ell,m}(x)}$. Exactly as in Remark~\ref{rem:filtered_alm}, $\widetilde\beta_{j,k}=\sqrt{\lambda_{j,k}}\sum_{\ell\in\Lambda_j}b(\ell/2^j)\sum_m\widetilde a_{\ell,m}Y_{\ell,m}(\xi_{j,k})$, and the exactness of the center cubature through degree $2L_j$ gives
$\sum_k|\widetilde\beta_{j,k}|^2=\sum_{\ell\in\Lambda_j}b^2(\ell/2^j)\sum_m|\widetilde a_{\ell,m}|^2$ \textup{(}the isometry $A_j^*A_j=I$ of Proposition~\ref{prop:isometric_reduction}\textup{)}; likewise for $\beta_{j,k}$ and $a_{\ell,m}$.
The addition theorem gives $\sum_m|Y_{\ell,m}(x)|^2=\frac{2\ell+1}{4\pi}$, and $\mathbb E[\overline{a_{\ell,m}}\,\widetilde a_{\ell,m}]=C_\ell\sum_x\mathsf W(x)|Y_{\ell,m}(x)|^2$; summing over $m$ and using $\sum_x\mathsf W(x)=4\pi$ one obtains $(2\ell+1)C_\ell=\mathbb E\sum_m|a_{\ell,m}|^2$. Therefore $\mathbb E\langle\boldsymbol\beta_j,\widetilde{\boldsymbol\beta}_j\rangle=\mathbb E\|\boldsymbol\beta_j\|^2$, which is the vanishing of the cross term, and
\begin{equation}\label{eq:bias_harmonic}
4\pi\bigl(\mathbb E[\widehat{\widetilde C}_j^{\,N}]-\mathbb E[\widehat C_j^{\,N}]\bigr)=\sum_{\ell\in\Lambda_j}b^2\Bigl(\frac\ell{2^j}\Bigr)\Bigl[\sum_m\mathbb E|\widetilde a_{\ell,m}|^2-(2\ell+1)C_\ell\Bigr].
\end{equation}

\par\smallskip\noindent Next we compute the sampled spectrum.
The covariance of $T$ is $\mathbb E[T(x)T(y)]=\sum_{\ell'}C_{\ell'}\frac{2\ell'+1}{4\pi}P_{\ell'}(x\cdot y)$, a uniformly convergent series, and $\sum_m\overline{Y_{\ell,m}(x)}Y_{\ell,m}(y)=\frac{2\ell+1}{4\pi}P_\ell(x\cdot y)$. Hence
\[
\sum_m\mathbb E|\widetilde a_{\ell,m}|^2=\frac{2\ell+1}{4\pi}\sum_{\ell'}C_{\ell'}\frac{2\ell'+1}{4\pi}\sum_{x,y}\mathsf W(x)\mathsf W(y)\,P_\ell(x\cdot y)P_{\ell'}(x\cdot y).
\]
For $m_1=m_2=0$, the Clebsch--Gordan expansion yields the Legendre linearization formula in terms of Wigner $3j$ symbols (see~\cite[Eqs.~5.6(9), 5.13(7) and~8.1(12), pp.~144, 157 and~236]{vmk})
\[
P_\ell P_{\ell'}=\sum_L(2L+1)\begin{pmatrix}\ell&\ell'&L\\0&0&0\end{pmatrix}^2P_L.
\]
Combining this with the addition theorem $P_L(x\cdot y)=\frac{4\pi}{2L+1}\sum_MY_{L,M}(x)\overline{Y_{L,M}(y)}$, one obtains $\sum_{x,y}\mathsf W(x)\mathsf W(y)P_\ell(x\cdot y)P_{\ell'}(x\cdot y)=4\pi\sum_L\bigl(\begin{smallmatrix}\ell&\ell'&L\\0&0&0\end{smallmatrix}\bigr)^2e_L$, and so
\[
\sum_m\mathbb E|\widetilde a_{\ell,m}|^2=\frac{2\ell+1}{4\pi}\sum_{\ell'}C_{\ell'}(2\ell'+1)\sum_{L\geq0}\begin{pmatrix}\ell&\ell'&L\\0&0&0\end{pmatrix}^2e_L(\mathcal X).
\]
All the terms are nonnegative, so the order of summation is immaterial.
For $L=0$, $e_0=\frac{(\sum_x\mathsf W)^2}{4\pi}=4\pi$ and $\bigl(\begin{smallmatrix}\ell&\ell'&0\\0&0&0\end{smallmatrix}\bigr)^2=\frac{\delta_{\ell\ell'}}{2\ell+1}$, so the $L=0$ term is exactly $(2\ell+1)C_\ell$ and cancels in~\eqref{eq:bias_harmonic}. The terms $L\geq1$ give the stated formula.
\end{proof}

For $L\geq1$, $e_L(\mathcal X)=\sum_M\bigl|\sum_x\mathsf W(x)Y_{L,M}(x)-\int Y_{L,M}\bigr|^2$ is the squared quadrature defect on the harmonics of degree $L$, so the bias is a nonnegative combination of these defects, with weights $g_L^{(j)}$ determined by the spectrum and the window: a scheme only contributes through the degrees at which it fails to integrate spherical harmonics exactly.

\begin{remark}[On Proposition~\ref{prop:ps_bias_exact}]
\label{rem:ps_bias_exact}
The same bias also has a direct expression in terms of the harmonic error matrix~\eqref{eq:cubature_error}:
\begin{equation}\label{eq:bias_covariance_weighted}
\begin{aligned}
\mathbb E\bigl[\widehat{\widetilde C}_j^{\,N}\bigr]-\mathbb E\bigl[\widehat C_j^{\,N}\bigr]
&=\frac1{4\pi}\sum_{\ell\in\Lambda_j}\sum_{m=-\ell}^{\ell}b^2\Bigl(\frac\ell{2^j}\Bigr)
\sum_{\ell'\geq1}\sum_{m'=-\ell'}^{\ell'}C_{\ell'}\,
\bigl|\mathcal E_{\mathcal X}(\ell m;\ell'm')\bigr|^2\\
&=\frac1{4\pi}\bigl\|\mathcal A_{j,\mathcal X}\mathcal C^{1/2}\bigr\|_{\mathrm{HS}}^2.
\end{aligned}
\end{equation}
Here $\mathcal C$ is diagonal on the harmonic coefficient space, with entry $C_{\ell'}$ at each index $(\ell',m')$, $\ell'\geq1$, and
$\mathcal A_{j,\mathcal X}$ has entries $b(\ell/2^j)\mathcal E_{\mathcal X}(\ell m;\ell'm')$, with rows restricted to $\ell\in\Lambda_j$.
The product in~\eqref{eq:bias_covariance_weighted} denotes the matrix obtained by multiplying each source column by $\sqrt{C_{\ell'}}$.
The identity follows from Proposition~\ref{prop:ps_bias_exact}, the isometry at the needlet centers, and the harmonic aliasing expansion with isotropy.
For each fixed target $(\ell,m)$, the addition theorem and the triangle inequality give
\[
\sum_{m'=-\ell'}^{\ell'}\bigl|\mathcal E_{\mathcal X}(\ell m;\ell'm')\bigr|^2
\leq K_{\ell,m,\mathcal X}(2\ell'+1),\qquad \ell'\geq1.
\]
Since the target band is finite and $\sum_{\ell'}(2\ell'+1)C_{\ell'}<\infty$, the weighted matrix is Hilbert--Schmidt.
This gives a finite statistical quantity even though the unweighted infinite aliasing row need not be bounded on $\ell^2$.
\end{remark}

\medskip\noindent\emph{An upper bound on the uniform grid.}
For the upper bound we use a different description of the same error.
Polynomial exactness removes the low source levels from the block row $\Delta_{S,Q}^{(j)}$.
Localization controls the contributions from the remaining levels, where the spectrum decays.

\begin{proposition}[Upper bound for power-law spectra]
\label{prop:ps_bias_rate}
Let $T$ be a centered real isotropic random field on $\mathbb{S}^2$ whose angular power spectrum satisfies
$C_0=0$ and $0\leq C_\ell\leq c_T\,\ell^{-\alpha}$ for $\ell\geq1$, with $\alpha>2$
(in particular the upper bound in Condition~\ref{cond:powerlaw}). Sample $T$ on the uniform spherical grid with $Q\geq S$.
Assume that, for every level $j'\geq0$, the needlet centers carry positive weights $\lambda_{j',k}$ with cubature exact on
spherical polynomials of degree at most $2L_{j'}$. The complete family $\{\psi_{j',k}:j'\geq0,\ 1\leq k\leq K_{j'}\}$ is then a Parseval frame for the subspace orthogonal to constants, with identity~\eqref{eq:parseval_tight}.
Let $j\geq0$ with $S\geq3\cdot2^{j}$. Then:
\begin{enumerate}
\item[\textup{(i)}] $\displaystyle
\mathbb{E}[\widehat{\widetilde C}_j^{\,N}]-\mathbb{E}[\widehat C_j^{\,N}]
=\frac1{4\pi}\,\mathbb{E}\bigl\|\Delta_{S,Q}^{(j)}\boldsymbol\beta\bigr\|^2\;\geq\;0;$
\item[\textup{(ii)}] $\displaystyle
\mathbb{E}[\widehat{\widetilde C}_j^{\,N}]-\mathbb{E}[\widehat C_j^{\,N}]
\;\leq\;C\,c_T\,4^{j}\,S^{-\alpha},$
with $C=C(\alpha,b,C_W)$ independent of $j$, $S$, $Q$ and of the position of the needlet centers;
\item[\textup{(iii)}] if moreover $C_\ell\geq c_T'\,\ell^{-\alpha}$ for $\ell\geq1$, then
$\mathbb{E}[\widehat C_j^{\,N}]\asymp2^{j(2-\alpha)}$ and the relative bias is at most $C'\,(2^{j}/S)^{\alpha}$, with $C'$ depending also on $c_T/c_T'$.
\end{enumerate}
\end{proposition}

\begin{proof}
\emph{Notation.} The needlets are real. $\mathsf W>0$ are the weights of the uniform grid $\mathcal G_{S,Q}$ (so $\sum_x\mathsf W(x)=4\pi$) and
$\mathcal R[g]:=\sum_{x\in\mathcal G_{S,Q}}\mathsf W(x)g(x)-\int_{\mathbb S^2}g$, so that
$\Delta_{S,Q}(j,k;j',k')=\mathcal R[\psi_{j',k'}\psi_{j,k}]$. Put
$H_{j'}(t):=\sum_\ell b^4(\ell/2^{j'})\frac{2\ell+1}{4\pi}P_\ell(t)$ and let $G_{j'}$ be as in~\eqref{eq:tight_kernel}; by the Funk--Hecke formula
$\int G_{j'}(x\cdot y)G_{j'}(x'\cdot y)\,dy=H_{j'}(x\cdot x')$. Write $\bar C_{j'}:=\max_{\ell\in\Lambda_{j'}}C_\ell\leq c_T2^{\alpha}2^{-j'\alpha}$.

\par\smallskip\noindent Let us first record the identity for analysis followed by synthesis at one level.
By~\eqref{eq:tight_kernel} at level $j'$ (exactness through degree $2L_{j'}$, Remark~\ref{rem:tightness}),
\[
\sum_k\psi_{j',k}(x)\langle f,\psi_{j',k}\rangle=\int G_{j'}(x\cdot y)f(y)\,dy=:(P_{j'}f)(x),
\]
where $P_{j'}$ is the Fourier multiplier $b^2(\ell/2^{j'})$ on $L^2(\mathbb S^2)$.

By Proposition~\ref{prop:ps_bias_exact} and the mean-square identity~\eqref{eq:needlet_aliasing_error},
$\widetilde{\boldsymbol\beta}_j-\boldsymbol\beta_j=\Delta_{S,Q}^{(j)}\boldsymbol\beta$ and
\begin{equation}\label{eq:cross_zero}
\mathbb E\langle\boldsymbol\beta_j,\Delta_{S,Q}^{(j)}\boldsymbol\beta\rangle=0.
\end{equation}
This proves~(i). To bound the mean squared error, first observe that whenever
$2^{j'}\leq S-2^j$ we have $L_j+L_{j'}\leq 2S-2$, so Lemma~\ref{lem:grid_exactness} gives
$\Delta^{(j\to j')}=0$. Since $S\geq3\cdot2^j$, only levels satisfying
\begin{equation}\label{eq:contributing_levels}
2^{j'}>S-2^j\geq\tfrac23S\qquad(\text{hence }j'\geq j+2)
\end{equation}
contribute to $\Delta^{(j)}\boldsymbol\beta$.

\par\smallskip\noindent Next we decorrelate the levels.
Put $y_{j'}:=\Delta^{(j\to j')}\boldsymbol\beta_{j'}$. Since $\mathbb E[\boldsymbol\beta_{j'}\boldsymbol\beta_{j''}^{\top}]=0$ for $|j'-j''|\geq2$ (disjoint harmonic bands),
$\mathbb E\langle y_{j'},y_{j''}\rangle=0$ for $|j'-j''|\geq2$, while for $|j'-j''|\leq1$ the Cauchy--Schwarz inequality gives
$\mathbb E\langle y_{j'},y_{j''}\rangle\leq\frac12(\mathbb E\|y_{j'}\|^2+\mathbb E\|y_{j''}\|^2)$. Summing over the at most three neighbours of each level,
\begin{equation}\label{eq:decorrelation}
\mathbb E\|\Delta^{(j)}\boldsymbol\beta\|^2=\mathbb E\Bigl\|\sum_{j'}y_{j'}\Bigr\|^2\leq3\sum_{j'}\mathbb E\|y_{j'}\|^2 .
\end{equation}

\par\smallskip\noindent We then bound the covariance in the Loewner order and pass to the Hilbert--Schmidt norm.
The covariance matrix of $\boldsymbol\beta_{j'}$ is $\Sigma_{j'}=\sum_\ell C_\ell\,b^2(\ell/2^{j'})M_\ell$ with
\begin{align*}
(M_\ell)_{kk'}&=\sqrt{\lambda_{j',k}\lambda_{j',k'}}\,\frac{2\ell+1}{4\pi}P_\ell(\xi_{j',k}\cdot\xi_{j',k'})\\
&=\sqrt{\lambda_{j',k}\lambda_{j',k'}}\sum_mY_{\ell,m}(\xi_{j',k})\overline{Y_{\ell,m}(\xi_{j',k'})}
\end{align*}
positive semidefinite. Hence $\Sigma_{j'}\leq\bar C_{j'}\sum_\ell b^2(\ell/2^{j'})M_\ell=\bar C_{j'}\,\mathcal G_{j'}$, where
$\mathcal G_{j'}=(\langle\psi_{j',k'},\psi_{j',k}\rangle)_{k,k'}=\mathcal S_{j'}^*\mathcal S_{j'}$ is the Gram matrix of level $j'$
($\mathcal S_{j'}c=\sum_kc_k\psi_{j',k}$). Consequently
\begin{equation}\label{eq:loewner_HS}
\mathbb E\|y_{j'}\|^2=\operatorname{tr}\bigl(\Delta^{(j\to j')}\Sigma_{j'}\Delta^{(j\to j')\top}\bigr)
\leq\bar C_{j'}\,\bigl\|\Delta^{(j\to j')}\mathcal S_{j'}^*\bigr\|_{\mathrm{HS}}^2 ,
\end{equation}
where $\mathcal S_{j'}^*f=(\langle f,\psi_{j',k'}\rangle)_{k'}$. By linearity of $\mathcal R$ and~\eqref{eq:tight_kernel},
\begin{align*}
\bigl(\Delta^{(j\to j')}\mathcal S_{j'}^*f\bigr)_k&=\mathcal R\Bigl[\psi_{j,k}\sum_{k'}\psi_{j',k'}\langle f,\psi_{j',k'}\rangle\Bigr]=\mathcal R\bigl[\psi_{j,k}\,P_{j'}f\bigr]
=\int r_k(y)f(y)\,dy,\\
r_k(y)&:=\mathcal R_x\bigl[\psi_{j,k}(x)G_{j'}(x\cdot y)\bigr],
\end{align*}
so that $\|\Delta^{(j\to j')}\mathcal S_{j'}^*\|_{\mathrm{HS}}^2=\sum_k\|r_k\|_{L^2}^2$.

\par\smallskip\noindent Let us compute the Hilbert--Schmidt norm for $j'\geq j+2$.
Expand $\|r_k\|^2_{L^2}$ using $\int G_{j'}(x\cdot y)G_{j'}(x'\cdot y)dy=H_{j'}(x\cdot x')$ and sum over $k$ with~\eqref{eq:tight_kernel} at level $j$:
\begin{align*}
\sum_k\|r_k\|_{L^2}^2&=\sum_{x,x'}\mathsf W(x)\mathsf W(x')\,G_j(x\cdot x')H_{j'}(x\cdot x')
-2\sum_x\mathsf W(x)\,c+\int c\,dx,\\
c&:=\int G_j(x\cdot x')H_{j'}(x\cdot x')\,dx' ,
\end{align*}
where $c$ does not depend on $x$ by rotation invariance. As a function of $x'$, $G_j(x\cdot x')$ has only harmonic components with $\ell\in\Lambda_j$ and
$H_{j'}(x\cdot x')$ only components with $\ell\in\Lambda_{j'}$; for $j'\geq j+2$ these sets are disjoint, hence $c=0$ and
\[
\sum_k\|r_k\|_{L^2}^2=\sum_{x,x'}\mathsf W(x)\mathsf W(x')\,G_j(x\cdot x')H_{j'}(x\cdot x').
\]
By Lemma~\ref{lem:kernel} (with $M=1$, applied to the nonnegative $C^\infty$ multipliers $b^2$ and $b^4$ supported in $[\frac12,2]$),
$|G_j|\leq C4^{j}$ and $|H_{j'}(x\cdot x')|\leq C4^{j'}(1+2^{j'}d(x,x'))^{-3}$. Splitting into the ball $d\leq2^{-j'}$ and the dyadic annuli
$2^{i-1-j'}<d\leq2^{i-j'}$ and using \textup{(H1)} (Lemma~\ref{lem:H1}) on each of them,
\[
4^{j'}\sum_{x'}\mathsf W(x')\bigl(1+2^{j'}d(x,x')\bigr)^{-3}\leq C\,C_W\sum_{i\geq0}2^{-3i}\bigl(4^{i}+4^{j'}S^{-2}\bigr)\leq C\,\bigl(1+4^{j'}S^{-2}\bigr),
\]
and therefore, using $\sum_x\mathsf W(x)=4\pi$ for the outer sum,
\begin{equation}\label{eq:HS_bound}
\bigl\|\Delta^{(j\to j')}\mathcal S_{j'}^*\bigr\|_{\mathrm{HS}}^2\leq C\,4^{j}\bigl(1+4^{j'}S^{-2}\bigr)\qquad(j'\geq j+2).
\end{equation}

\par\smallskip\noindent Finally we sum over the levels.
By~\eqref{eq:contributing_levels} only the levels with $2^{j'}>\frac23S$ contribute, and they satisfy $j'\geq j+2$. By~\eqref{eq:decorrelation},~\eqref{eq:loewner_HS} and~\eqref{eq:HS_bound},
\begin{align*}
4\pi\,\bigl(\mathbb E[\widehat{\widetilde C}_j^{\,N}]-\mathbb E[\widehat C_j^{\,N}]\bigr)
&\leq C\,c_T\,4^{j}\sum_{2^{j'}>2S/3}2^{-j'\alpha}\bigl(1+4^{j'}S^{-2}\bigr)\\
&\leq C\,c_T\,4^{j}\Bigl[\tfrac{(3/(2S))^{\alpha}}{1-2^{-\alpha}}+\tfrac{(3/(2S))^{\alpha-2}S^{-2}}{1-2^{2-\alpha}}\Bigr]
\leq C(\alpha,b,C_W)\,c_T\,4^{j}S^{-\alpha},
\end{align*}
where $\alpha>2$ was used in the second sum (the series $\sum_{j'}2^{j'(2-\alpha)}$ converges). This is (ii). For (iii), $b^2(\ell/2^j)\geq c>0$ on a set of
$\gtrsim2^j$ integers $\ell\asymp2^j$, so~\eqref{eq:needlet_power_expectation} gives
$\mathbb E[\widehat C_j^{\,N}]\geq c\,c_T'\,2^{j}\cdot2^{j}2^{-j\alpha}$, and
$\mathbb E[\widehat C_j^{\,N}]\leq Cc_T2^{j(2-\alpha)}$; dividing, the relative bias is at most $C'(2^j/S)^{\alpha}$.
\end{proof}

\medskip\noindent\emph{A matching lower bound.}
For $Q\geq S$, the first degree at which the uniform rule fails to integrate all harmonics is $2S$.
Its zonal harmonic alone yields the lower bound. This argument also applies when $Q<S$, since all contributions in Proposition~\ref{prop:ps_bias_exact} are nonnegative.

\begin{proposition}[Quadrature error at degree $2S$ and sharp bias rates]\label{prop:ps_bias_sharp}
Under the assumptions of Proposition~\ref{prop:ps_bias_exact}, take $\mathcal X=\mathcal G_{S,Q}$.
\begin{enumerate}
\item[\textup{(a)}] \emph{Uniform grid.} Write $Y_{L,M}(\vartheta,\varphi)=(2\pi)^{-1/2}\,\widetilde p_{L,M}(\cos\vartheta)\,e^{iM\varphi}$ \textup{(}$\widetilde p_{L,M}$ is real and $\widetilde p_{L,0}=\widetilde P_L$\textup{)}. For $\mathcal X=\mathcal G_{S,Q}$,
\[
e_L=2\pi\sum_{|M|\leq L,\ 2Q\mid M}\Bigl(\sum_pW_p\,\widetilde p_{L,M}(t_p)\Bigr)^2 ,
\]
so that $e_L=0$ for $1\leq L\leq2\min(S,Q)-1$, and $e_{2S}\geq\frac{25\pi^2}{18}$ for every $Q\geq1$.
\item[\textup{(b)}] \emph{Lower bound.} Let $S\geq2^j$ and $Q\geq1$, and let $C_\ell\geq c_T'\,\ell^{-\alpha}$ for $\ell\geq1$ and some $c_T'>0$, $\alpha>2$. Then
\[
\mathbb E\bigl[\widehat{\widetilde C}_j^{\,N}\bigr]-\mathbb E\bigl[\widehat C_j^{\,N}\bigr]\ \geq\ \frac{25}{288}\,c_T'\,\bigl(2S+2^{j+1}\bigr)^{-\alpha}\sum_{\ell\in\Lambda_j}b^2\Bigl(\frac\ell{2^j}\Bigr)(2\ell+1)\ \geq\ c\,c_T'\,4^{j}S^{-\alpha},
\]
with $c=c(\alpha,b)>0$ independent of $j$, $S$ and $Q$.
\item[\textup{(c)}] \emph{Sharp rate.} If $c_T'\ell^{-\alpha}\leq C_\ell\leq c_T\ell^{-\alpha}$ for $\ell\geq1$ with $\alpha>2$, and $Q\geq S\geq3\cdot2^j$, then
\[
c\,c_T'\,4^jS^{-\alpha}\ \leq\ \mathbb E\bigl[\widehat{\widetilde C}_j^{\,N}\bigr]-\mathbb E\bigl[\widehat C_j^{\,N}\bigr]\ \leq\ C\,c_T\,4^jS^{-\alpha},
\]
and the relative bias is of exact order $(2^j/S)^\alpha$.
\end{enumerate}
\end{proposition}

\begin{proof}
\emph{(a)} Here $\mathsf W(x_{p,q})=\frac\pi QW_p$ and $\sum_{q=0}^{2Q-1}e^{iM\varphi_q}=2Q\,\mathbf 1_{\{2Q\mid M\}}$, so that
\[
\sum_x\mathsf W(x)Y_{L,M}(x)=\sqrt{2\pi}\,\mathbf 1_{\{2Q\mid M\}}\sum_pW_p\,\widetilde p_{L,M}(t_p),
\]
which gives the formula for $e_L$.
If $1\leq L\leq2\min(S,Q)-1$, only $M=0$ can contribute, and $\sum_pW_p\widetilde P_L(t_p)=\int_{-1}^1\widetilde P_L=0$ since $L\leq2S-1$.
For every $Q$ the term $M=0$ of $e_{2S}$ is $2\pi\bigl(\sum_pW_p\widetilde P_{2S}(t_p)\bigr)^2\geq2\pi\cdot\frac{25\pi}{36}$ by Lemma~\ref{lem:GL_remainder}\,(b).

\emph{(b)} By Proposition~\ref{prop:ps_bias_exact} all terms are nonnegative. Keeping only $L=2S$ and using part~(a) above, we bound the bias from below by $\frac1{16\pi^2}g^{(j)}_{2S}e_{2S}\geq\frac{25}{288}\,g_{2S}^{(j)}$. Let $\ell\in\Lambda_j$; as $S\geq2^j$, $\ell\leq2S-1$.
The symbol $\bigl(\begin{smallmatrix}\ell&\ell'&2S\\0&0&0\end{smallmatrix}\bigr)$ vanishes unless $2S-\ell\leq\ell'\leq2S+\ell$, so only $1\leq\ell'\leq2S+2^{j+1}$ contribute, and $C_{\ell'}\geq c_T'(2S+2^{j+1})^{-\alpha}$ for those.
Evaluating the linearization formula at $t=1$ gives $\sum_L(2L+1)\bigl(\begin{smallmatrix}\ell&\ell'&L\\0&0&0\end{smallmatrix}\bigr)^2=1$, and by the symmetry of the squared symbol $\sum_{\ell'}(2\ell'+1)\bigl(\begin{smallmatrix}\ell&\ell'&2S\\0&0&0\end{smallmatrix}\bigr)^2=1$. Hence $g_{2S}^{(j)}\geq c_T'(2S+2^{j+1})^{-\alpha}\sum_{\ell\in\Lambda_j}b^2(\ell/2^j)(2\ell+1)$, the first inequality in~(b).
For the second, $b(1)=1$ \textup{(}the partition of unity at $\ell=2^j$, and $b(\frac12)=b(2)=0$\textup{)}, so there is $\delta_b\in(0,\frac12)$ with $b^2\geq\frac12$ on $[1-\delta_b,1+\delta_b]$. If $\delta_b2^j\geq1$, the interval $2^j[1-\delta_b,1+\delta_b]\subset(2^{j-1},2^{j+1})$ has length $\delta_b2^{j+1}\geq2$, hence contains at least $\delta_b2^j$ integers $\ell$, which belong to $\Lambda_j$ and satisfy $b^2(\ell/2^j)\geq\frac12$ and $2\ell+1\geq2^j$; the sum is therefore at least $\frac{\delta_b}2\,4^j$. If $\delta_b2^j<1$, the term $\ell=2^j$ alone gives $2^{j+1}+1\geq\frac{\delta_b}2\,4^j$. Since $2S+2^{j+1}\leq4S$, (b) follows with $c=\frac{25}{576}\,\delta_b\,4^{-\alpha}$.

\emph{(c)} Part~(b) gives the lower bound. For the upper bound we may complete the center cubature at level $j$ by exact positive cubatures at all other levels as in Remark~\ref{rem:tightness}, since this leaves both estimators at level $j$ unchanged.
Proposition~\ref{prop:ps_bias_rate}\,(ii) then gives the upper bound.
Dividing by $\mathbb E[\widehat C_j^{\,N}]\asymp 2^{j(2-\alpha)}$ gives the relative rate.
\end{proof}

\begin{remark}[On Proposition~\ref{prop:ps_bias_rate}]
\label{rem:on_ps_bias_rate}
(a) The proof uses only the positivity and regularity (H1) of the sampling weights, the exactness of the grid rule (Lemma~\ref{lem:grid_exactness}, for the vanishing of $\Delta^{(j\to j')}$ when $2^{j'}\leq S-2^j$), the kernel identity~\eqref{eq:tight_kernel} at each level, and the reconstruction formula for the complete Parseval frame;
it does not use the position of the centers, the bound $\lambda_{j,k}\lesssim4^{-j}$, or the nested structure of the center sets.
(b) The upper bound uses $Q\geq S\geq3\cdot2^j$. The lower bound in Proposition~\ref{prop:ps_bias_sharp}\,(b) requires only $Q\geq1$ and $S\geq2^j$. Contributions from lower degrees when $Q<S$ can increase the bias.
(c) For the equiangular scheme of Section~\ref{subsec:equiangular}, whose weights are positive and satisfy (H1) (Lemma~\ref{lem:H1_equiangular}) and which is exact
through degree $L-1$, the same proof applies with $S$ replaced by $L$ and the vanishing range of Proposition~\ref{prop:eq_localization}: for $L\geq6\cdot2^{j}$ one gets
a nonnegative bias bounded by a constant times $4^{j}L^{-\alpha}$. For equal-weight HEALPix sampling, diagonal blocks remain nonzero at arbitrarily fine resolutions (Section~\ref{subsec:healpix}), so the low source levels cannot in general be discarded as in the proof of Proposition~\ref{prop:ps_bias_rate}, which sums over $j'\geq j+2$ only. For HEALPix, Proposition~\ref{prop:ps_bias_exact} still gives nonnegativity under its center-cubature hypothesis. The argument for the upper bound in Proposition~\ref{prop:ps_bias_rate}\,(ii) does not extend to this setting.

(d)~\emph{Relation with Theorem~3 of~\cite{durpat19}.}
On the uniform grid, $\widetilde C_\ell$ is a weighted sum of the $C_{\ell+2s_0}$.
The weights are normalized sums of squared aliasing intensities.
Under the assumptions of Proposition~\ref{prop:ps_bias_rate},
$\ell\leq L_j<S\leq Q$ for $\ell\in\Lambda_j$, so only primary aliases can contribute to
$\widetilde C_\ell-C_\ell$ (Section~\ref{subsec:harmonic_aliasing}).
By~\eqref{eq:bias_harmonic}, the needlet bias is the sum of these differences
weighted by $b^2(\ell/2^j)(2\ell+1)/(4\pi)$.
The cancellation in~\eqref{eq:cross_zero} holds in expectation. It gives no ordering of the two estimates for an individual realization.

Numerical checks of Propositions~\ref{prop:ps_bias_exact} and~\ref{prop:ps_bias_sharp}\,(b) are reported in Section~\ref{subsec:numerical_bias}.
\end{remark}

\begin{corollary}[Bias bound for band-limited fields]
\label{cor:ps_bias}
Under the assumptions of Proposition~\ref{prop:ps_bias_exact}, assume that the center cubatures at every level $h$ are positive and exact through degree $2L_h$, so that the complete needlet system is a Parseval frame for the subspace of $L^2(\mathbb S^2)$ orthogonal to constants.
Fix a finite integer $J\geq0$ such that $\beta_{h,k}=0$ almost surely for $h>J$; such a $J$ exists for every band-limited field.
For a target level $j\geq0$, define
\[
\Delta_{\mathcal X}^{(j;\leq J)}:=[\Delta_{\mathcal X}^{(j\to h)}]_{0\leq h\leq J},
\qquad
\eta_{j,J}:=\bigl\|\Delta_{\mathcal X}^{(j;\leq J)}\bigr\|_{\mathrm{op}},
\]
where the norm is from $\bigoplus_{h=0}^J\ell^2(\Xi_h)$ to $\ell^2(\Xi_j)$.
With $\sigma_T^2:=\mathbb E\|T\|_{L^2(\mathbb S^2)}^2/(4\pi)$, one has
\begin{equation}\label{eq:ps_bias_bound}
0\leq\mathbb E\bigl[\widehat{\widetilde C}_j^{\,N}\bigr]-\mathbb E\bigl[\widehat C_j^{\,N}\bigr]
\leq\sigma_T^2\eta_{j,J}^2.
\end{equation}
\end{corollary}

\begin{remark}[Finite rows and infinite-level reconstruction]
\label{rem:finite_rows}
On the uniform grid, the finite-row norm in Corollary~\ref{cor:ps_bias} is controlled by Corollary~\ref{cor:operator_norm}:
if $Q\geq S$ and (H2$'$) holds for every pair of levels $j,h$ with $0\leq h\leq J$ (with the smaller level first), then
\[
\eta_{j,J}\leq\Bigl(\sum_{h=0}^J\|\Delta_{S,Q}^{(j\to h)}\|_{\mathrm{op}}^2\Bigr)^{1/2}
\leq C\sqrt{J+1}\,\max_{0\leq h\leq J}\varepsilon_{S,\theta}(j,h).
\]
For $Q\geq S$, one also has $\eta_{j,J}=0$ if $S\geq2^j+2^J$ (Lemma~\ref{lem:grid_exactness}).
For a field of bandwidth $\ell_{\max}$, Theorem~\ref{thm:bandlimited_recovery} gives exact recovery at levels whose spectral support is contained in the field's band as soon as $S\geq\ell_{\max}+1$ and $Q>\ell_{\max}$.

For a fixed uniform grid, the full row $\Delta_{S,Q}^{(j)}$, with all source levels, is not a bounded operator from $\ell^2$ to $\ell^2(\Xi_j)$.
To see this, fix a row $(j,k)$ and write the distinct sampling nodes as $x_i$, with $a_i:=\mathsf W(x_i)\psi_{j,k}(x_i)$.
For $h\geq j+2$, the continuous Gram block vanishes by disjoint harmonic support, and~\eqref{eq:tight_kernel} gives
\[
\sum_{k'}|\Delta_{S,Q}(j,k;h,k')|^2
=\sum_{i,i'}a_i a_{i'}G_h(x_i\cdot x_{i'}).
\]
Here $G_h(1)\asymp4^h$, whereas, for distinct fixed nodes, Lemma~\ref{lem:kernel} applied to $b^2$ gives $G_h(x_i\cdot x_{i'})=o(4^h)$ as $h\to\infty$.
Thus the last display equals $G_h(1)\sum_i a_i^2+o(4^h)$ and is not summable over $h$ whenever some $a_i\neq0$.
For every target level there is at least one such row, since $\sum_k\psi_{j,k}(x_i)^2=G_j(1)>0$ at any sampling node.
The mean-square identities of Section~\ref{subsec:needlet_coupling_structure} nevertheless remain valid for the random coefficient sequence, and~\eqref{eq:bias_covariance_weighted} gives the finite covariance-weighted quantity that controls its error.
\end{remark}

\section{Aliasing Structure for Alternative Sampling Schemes}
\label{sec:comparison}

\subsection{Two cancellation mechanisms}
\label{subsec:two_mechanisms}

The aliasing decomposition and exact-recovery results of
Section~\ref{sec:coupling} rest on two properties of the uniform
spherical sampling grid: Gauss--Legendre (GL) exactness in colatitude,
and equiangular phase cancellation in longitude
(Remark~\ref{rem:universality}). The absolute spatial localization of
Section~\ref{subsec:spatial_aliasing_structure}, by contrast, uses only
the regularity condition~(H1) on the weights; exactness on low degrees enters only through the amplitude.
By Proposition~\ref{prop:isometric_reduction}, when the center cubatures are positive and exact through $2L_j$ and $2L_{j'}$, the question of block exactness reduces to checking~\eqref{eq:cubature_error} on the active pairs of modes.

We now examine which of the two mechanisms are present
in HEALPix (Section~\ref{subsec:healpix}) and in the two equiangular quadrature rules
(Section~\ref{subsec:equiangular}).
The formal statements and their proofs are collected in Appendices~\ref{app:healpix} and~\ref{app:equiangular}.

\subsection{HEALPix}
\label{subsec:healpix}

Put $N=N_{\mathrm{side}}$. HEALPix~\cite{gorski_healpix} partitions
$\mathbb S^2$ into $N_{\mathrm{pix}}=12N^2$ equal-area pixels, whose centers lie on $4N-1$ rings symmetric about the equator.
Ring $r$ carries $n_r$ equispaced pixel centers, where $n_r$ is a multiple of $4$, and all weights equal $4\pi/N_{\mathrm{pix}}$; the ring heights and longitudes are given in Appendix~\ref{app:healpix}.
Neither cancellation mechanism holds in the form used for the uniform grid.
In colatitude, the second moment of the ring heights gives $\mathcal E_H(1,0;1,0)=-(5N^2+1)/(54N^4)\ne0$ for every $N$.
The rule already fails at degree two, which Gauss--Legendre quadrature integrates exactly for $S\geq2$.
In longitude, in the uniform grid all rings have the same number $2Q$ of nodes, so that the single condition $2Q\mid(m'-m)$ selects all rings at once and the sum reduces to one colatitudinal quadrature; for HEALPix the set of rings that contribute depends on $m'-m$.
Since every $n_r$ is a multiple of $4$, $\mathcal{E}_H(\ell m;\ell'm')=0$ unless $m'-m\in4\mathbb Z$, for every $N_{\mathrm{side}}$; and since the pixel set is symmetric under $\vartheta\mapsto\pi-\vartheta$, also $\mathcal{E}_H(\ell m;\ell'm')=0$ when $\ell+\ell'$ is odd.
For $N\geq2$ and $m'-m=\pm4$, however, only the two polar rings $r=1$ and $r=4N-1$ contribute.
They have $n_r=4$ and heights $\pm z_1$ with $z_1=1-1/(3N^2)$, and for $\ell,\ell'\geq2$ with $\ell+\ell'$ even
\begin{equation}\label{eq:healpix_polar}
\mathcal{E}_H(\ell,-2;\ell',2)
=-\frac{32\pi}{N_{\mathrm{pix}}}\,c_{\ell,2}c_{\ell',2}\,P_{\ell,2}(z_1)\,P_{\ell',2}(z_1),
\end{equation}
which is strictly negative whenever $2\leq\ell,\ell'\leq4N$.
These nonzero entries with fixed shift $m'-m=4$ show that the longitudinal selection rule has no shift cutoff growing with $N_{\mathrm{side}}$, as it does with $Q$ for the uniform grid.

These two failures have the following consequences. Throughout, the needlet system satisfies the standing assumption of Section~\ref{subsec:needlet_coupling_structure}.
Only the data are sampled at the HEALPix pixel centers.
There is no general exact-recovery threshold: for any $j,j'\geq1$, the choice $\ell=2^j$ and $\ell'=2^{j'}$ in~\eqref{eq:healpix_polar} gives $\Delta_H^{(j\to j')}\neq0$ whenever $N_{\mathrm{side}}\geq2$ and $2^{\max(j,j')}\leq4N_{\mathrm{side}}$.
In particular, increasing the sampling resolution does not eventually make these fixed blocks zero.
At level zero, $\|\Delta_H^{(0\to0)}\|_{\mathrm{op}}=(5N^2+1)/(54N^4)>0$ for every $N\geq1$.
Individual off-diagonal blocks can nevertheless vanish by symmetry (Remark~\ref{rem:healpix_implications}).

Spatial localization is not lost. The decay of the aliasing
correction does not require phase cancellation: the HEALPix weights satisfy~(H1) with $S=N_{\mathrm{side}}$ (Lemma~\ref{lem:H1_healpix}), so that, by
Proposition~\ref{prop:universal_localization},
$|\Delta_H(j,k;j',k')|\leq C\,2^{-|\tau|}(1+2^{\min(j,j')}D(j,k;j',k'))^{-M}$
whenever $N_{\mathrm{side}}\geq c_02^{\max(j,j')}$, and the weighted Schur argument gives $\|\Delta_H^{(j\to j')}\|_{\mathrm{op}}\leq C$, a bound independent of $N_{\mathrm{side}}$.
What is lost is the \emph{amplitude}: Theorem~\ref{thm:localization}\,(ii)
uses the exactness of the quadrature through a degree that grows with the resolution
(Lemma~\ref{lem:grid_exactness}), which HEALPix does not have, so the HEALPix
aliasing correction is not switched off by a factor $\varepsilon_{S,\theta}$.

The size of the blocks is determined in Appendix~\ref{app:healpix}, both for exact center cubatures and for the equal-weight pixel centers used in Section~\ref{sec:numerical}.
At fixed levels, Proposition~\ref{prop:healpix_fixed} gives
\[
 \|\Delta_H^{(j\to j')}\|_{\mathrm{op}}
 =\frac{\kappa_{jj'}}{N^2}+O(N^{-4}),\qquad N\to\infty,
\]
where $\kappa_{jj'}$ is positive if and only if there are active degrees $\ell\in\Lambda_j$ and $\ell'\in\Lambda_{j'}$ of the same parity, in particular whenever $j,j'\geq1$; otherwise the block vanishes for every $N$.
For levels growing with the resolution, with $n=2^j$, $n'=2^{j'}$ and $2\leq n,n'\leq N$, Proposition~\ref{prop:healpix_growing} gives
\[
 c_b\left(\frac{nn'}{N^2}\right)^3
 \leq\|\Delta_H^{(j\to j')}\|_{\mathrm{op}}\leq C_b ,
\]
so that, for $N=2^J$ and levels at a fixed distance from $J$, the norm is of order one as $J\to\infty$.

\subsection{Equiangular sampling}
\label{subsec:equiangular}

The equiangular sampling scheme of~\cite{mcewenwiaux}
reconstructs band-limited
functions with harmonic degrees strictly below $L$ from approximately $2L^2$ samples, the same order as the
uniform spherical sampling scheme at the same band-limit (and about half of the number required by the
Driscoll--Healy equiangular scheme).
We consider direct quadrature on the Fej\'er grid with $L(2L-1)$ points, formed by $L$ equispaced colatitudes
$\vartheta_p = \pi(2p+1)/(2L)$ and $2L-1$ equiangular longitudes, on the grid of the sampling theorem of~\cite{mcewenwiaux}, with colatitudes $\vartheta_t=\pi(2t+1)/(2L-1)$, and on the square Fej\'er grid with $L$ longitudes used in Section~\ref{sec:numerical}; the rules are given in Appendix~\ref{app:equiangular}.
For the grids with $2L-1$ longitudes, the phase cancellation holds for all
harmonics in the needlet bands of levels $j,j'$ as soon as $L\geq2^j+2^{j'}$.

The colatitudinal nodes are equiangularly spaced, not Gauss--Legendre.
The interpolatory colatitudinal rules considered here integrate polynomials in
$\cos\vartheta$ exactly at least through degree $L-1$, compared to degree
$2L-1$ for a GL rule with the same number of nodes.
Consequently, the block $\Delta_L^{(j\to j')}$ vanishes as soon as
\[
  L\;\geq\;2^{j+1}+2^{j'+1}-1,
\]
and, by Corollary~\ref{cor:eq_sharp}, this condition is also necessary when $b>0$ on $[1,2)$ and the center cubatures are positive and exact through degrees $2L_j$ and $2L_{j'}$.
For the diagonal block at level $j$ the condition is $L\geq2^{j+2}-1$, compared with $S\geq2^{j+1}$ for the uniform scheme with $Q\geq S$.
At equal numbers of colatitudinal nodes, $L=S$, these criteria certify exactness up to a value of $2^j$ about half as large for the equiangular rule, corresponding to roughly one fewer dyadic level.
Exact recovery is still achievable via the two-step SHT of~\cite{mcewenwiaux}, but lies outside the direct-quadrature framework analysed here.

Spatial localization is preserved. The colatitudinal weights are positive and, by
Lemma~\ref{lem:H1_equiangular}, (H1) holds with $S=L$, so that Proposition~\ref{prop:universal_localization} applies as soon as $L\geq c_02^{\max(j,j')}$.
Moreover, the amplitude is switched off as in the uniform scheme, now with exactness degree $L-1$ instead of $2S-2$.
For $j\leq j'$, let $\varepsilon^{\mathrm{eq}}_{L,\theta}(j,j')$ be defined as in~\eqref{eq:epsilon_def}, with $B$ replaced by $B_L:=L-2^{j+1}$.
Proposition~\ref{prop:eq_localization} gives the entrywise bound of Theorem~\ref{thm:localization}\,(ii) with $\varepsilon^{\mathrm{eq}}_{L,\theta}$ in place of $\varepsilon_{S,\theta}$ and, for positive center weights with levelwise packing, $\|\Delta_L^{(j\to j')}\|_{\mathrm{op}}\leq C\,\varepsilon^{\mathrm{eq}}_{L,\theta}(j,j')$.

\subsection{Comparison}
\label{subsec:comparison_summary}

Table~\ref{tab:comparison} compares the three schemes. For the uniform grid the colatitudinal threshold is sharp in the range of Theorem~\ref{thm:two_sided}\,(iii).
For direct equiangular quadrature the threshold is necessary under the hypotheses of Corollary~\ref{cor:eq_sharp}.
Equal-weight HEALPix sampling has no general exactness threshold, although individual blocks can vanish by symmetry (Remark~\ref{rem:healpix_implications}).
Propositions~\ref{prop:healpix_fixed} and~\ref{prop:healpix_growing} distinguish fixed levels from levels growing with the resolution.

\begin{table}[htbp]
\centering
\renewcommand{\arraystretch}{1.3}
\begin{tabular}{lccc}
\hline
Property &
  \shortstack{Uniform\\spherical} &
  \shortstack{Equiangular\\Fej\'er / MW grid} &
  \shortstack{HEALPix\\~\cite{gorski_healpix}} \\[4pt]
\hline
Mechanism~1 (GL exactness)       & \checkmark & partial & $\times$ \\
Mechanism~2 (phase cancellation) & \checkmark & \checkmark & $\times$ \\
Guaranteed exact needlet recovery & \checkmark & \checkmark & $\times$ \\
Sufficient for $\Delta^{(j\to j')}=0$ & \shortstack{$S\geq2^j+2^{j'}$\\$Q\geq2^j+2^{j'}$} & $L\geq2^{j+1}+2^{j'+1}-1$ & \shortstack{no general\\threshold} \\
Absolute decay of $\Delta$ in $D$ & \checkmark & \checkmark & \checkmark \\
Operator norm of $\Delta^{(j\to j')}$ & $O(\varepsilon_{S,\theta}(j,j'))$ & $O(\varepsilon^{\mathrm{eq}}_{L,\theta}(j,j'))$ & $O(1)$ \\
\hline
\end{tabular}
\caption{Needlet aliasing under direct quadrature. The equiangular column covers Fej\'er and McEwen--Wiaux grids. Colatitudinal exactness is guaranteed through degree $L-1$.
For HEALPix the crosses in the first two rows refer to the uniform-grid mechanisms. Partial longitudinal selection and north--south parity survive.
The norm bounds assume positive center weights with levelwise packing. They require $Q\geq S$ and (H2$'$) on the uniform grid, $B_L\geq c_02^{\max(j,j')}$ for equiangular quadrature after ordering the levels, and $N_{\mathrm{side}}\geq c_02^{\max(j,j')}$ for HEALPix.}
\label{tab:comparison}
\end{table}

\section{Numerical Evidence}\label{sec:numerical}

We first compare the exactness thresholds and check the decomposition of the coupling into zero-shift, secondary and primary terms.
We then examine block norms, spatial decay and band-power bias, and compare the three sampling schemes.

\emph{Setup.} All the experiments use $B=2$ and the standard window of Remark~\ref{rem:standard_window}.
The matrix $\Gamma_{S,Q}$ is computed directly, as $\Psi^*\mathbf W\Psi$ from the values of the needlets at the sampling
points, and $G$ from the harmonic expansion of the needlets.
\begin{itemize}
\item \emph{Uniform grid.} Except in Figure~\ref{fig:abs_localization}, we construct nested center sets on
$\mathcal G_{S_0,Q_0}$ following Proposition~\ref{prop:nested_positive}\,(ii) and check the moment conditions numerically.
At the finest level we keep all $2S_0Q_0$ nodes with weights $\pi W_p/Q_0$.
At each lower level $j$ we solve the moment equations on $X_{j+1}$ by nonnegative least squares
(NNLS), retaining only nodes with strictly positive weights.
The moments are the integrals of the real orthonormal spherical harmonics through degree $2L_j$; the moment residuals are at rounding level.
The sampling grid is $\mathcal G_{S,Q}$, with $2SQ$ points.
\item \emph{HEALPix.} In Figures~\ref{fig:alias_free_threshold} and~\ref{fig:aliasing-comparison},
the needlet centers of level $j$ are the pixel centers with $N_{\mathrm{side}}=2^j$ and equal weights
$\pi/(3\cdot4^j)$. Positivity, $\lambda_{j,k}\lesssim4^{-j}$ and the packing of the centers hold
(Lemma~\ref{lem:H1_healpix} with $N_{\mathrm{side}}=2^j$), so the localization bounds of Section~\ref{sec:comparison}
apply under the stated resolution conditions. These center cubatures lack the exactness required by
Proposition~\ref{prop:isometric_reduction} (Remark~\ref{rem:healpix_open}).
The sampling grid has $12N_{\mathrm{side}}^2$ pixels with equal weights.
\item \emph{Equiangular.} We use the square Fej\'er grid of Section~\ref{subsec:equiangular}
for both centers and sampling. At level $j$ the center grid has $2L_j+1$ nodes in each
coordinate, so~\eqref{eq:low_exact_eq} gives exactness through degree $2L_j$.
For the sampling grid of $L^2$ points with $L\geq2$, Corollary~\ref{cor:eq_sharp} gives
$\Gamma=G$ on levels $0\leq j\leq J$ if and only if $L\geq2^{J+2}-1$.
\end{itemize}
\subsection{Alias-free regime and structure of the discrete needlet coupling}
\label{subsec:numerical_structure}

On levels $0\leq j\leq3$, the relative spectral discrepancy $\|\Gamma-G\|_2/\|G\|_2$ reaches rounding level at $S=Q=16$ on the uniform grid and at $L=31$ on the square Fej\'er grid.
For HEALPix with pixel centers the level-zero block prevents exact agreement at any finite resolution.
Figure~\ref{fig:alias_free_threshold} in Appendix~\ref{app:discrepancy} shows how the discrepancy varies with the sampling budget.

On fourteen uniform grids, direct evaluation of $\Gamma_{S,Q}$ and the three sums of Theorem~\ref{thm:final_needlet_coupling}\,(a) agreed entrywise to rounding level.
At $S=16$, increasing $Q$ to $16$ eliminates the secondary aliases. The primary contribution from level $4$ persists even for $Q\geq24$, when only the zero longitudinal shift remains.
Appendix~\ref{app:decomposition} gives the test configurations and the separate contributions (Figure~\ref{fig:structure_Q}).

\subsection{Size and localization of the aliasing correction}
\label{subsec:numerical_operator}
\label{subsec:numerical_bias}

\begin{figure}[!ht]
\centering
\includegraphics[width=\textwidth]{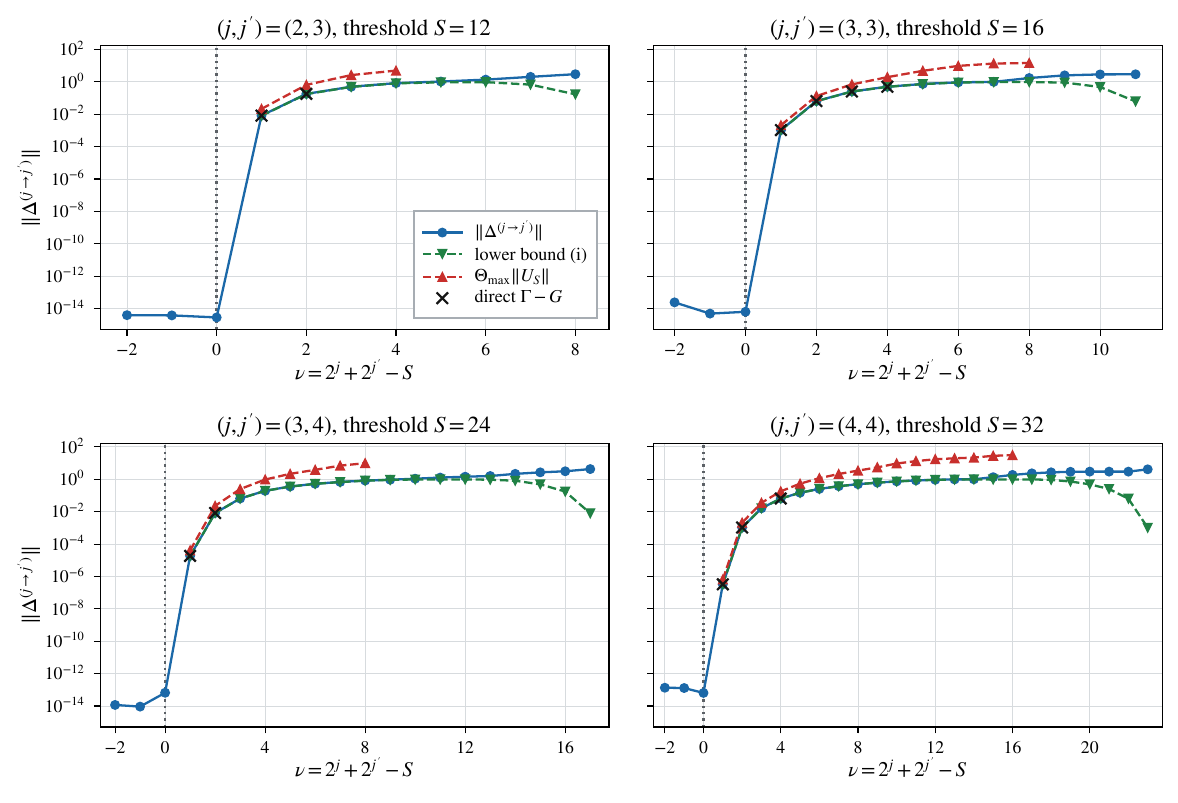}
\caption{Block norm for $Q=S$ and the standard window as a function of $\nu=2^j+2^{j'}-S$.
Circles give the harmonic computation and crosses the direct computations from~\eqref{eq:Delta_definition}.
Downward triangles show the lower bound of Theorem~\ref{thm:two_sided}\,(i).
Upward triangles show the computable upper bound~\eqref{eq:computable_block_bound} in the range of part~(ii).
The dotted line marks exactness at $\nu=0$. The small values at $\nu\leq0$ are numerical residuals.}
\label{fig:two_sided}
\end{figure}

\emph{Operator norm across the exactness threshold.} Figure~\ref{fig:two_sided} shows the block norm
$d=\|\Delta^{(j\to j')}_{S,Q}\|$ for $(j,j')=(2,3),(3,3),(3,4),(4,4)$ and $Q=S$.
For each pair we vary $S$ from the lower endpoint in Theorem~\ref{thm:two_sided}\,(iii)
to two steps above the threshold. We compute the norms using
Proposition~\ref{prop:isometric_reduction}, retaining all azimuthal orders.
For $11$ of these triples we also compute the norm directly from~\eqref{eq:Delta_definition}, with the centers of Figure~\ref{fig:structure_Q};
the two computations agree to within $10^{-14}$.

The lower bound of Theorem~\ref{thm:two_sided}\,(i) is sharp in the tested range: for $1\leq\nu\leq4$ it is within $4\%$ of the norm.
In the cases covered by part~(ii), the ratio $d/\overline\varepsilon_S$ lies between $1$ and $2$.
The norm is positive at all tested points below the threshold and at rounding level for $\nu\leq0$, as predicted by part~(iii) and Lemma~\ref{lem:grid_exactness}.
We also computed the constants $\Theta_\ell$ of Appendix~\ref{app:mz} for $1\leq\ell\leq2S-1$, $S\in\{4,6,8,12,16,24,32\}$ and
$Q\in\{S,S+1,S+2,S+4,2S\}$. It equals $1$ for $\ell\leq S-1$ and never exceeds $3.6$.

\begin{figure}[!htbp]
\centering
\includegraphics[width=\textwidth]{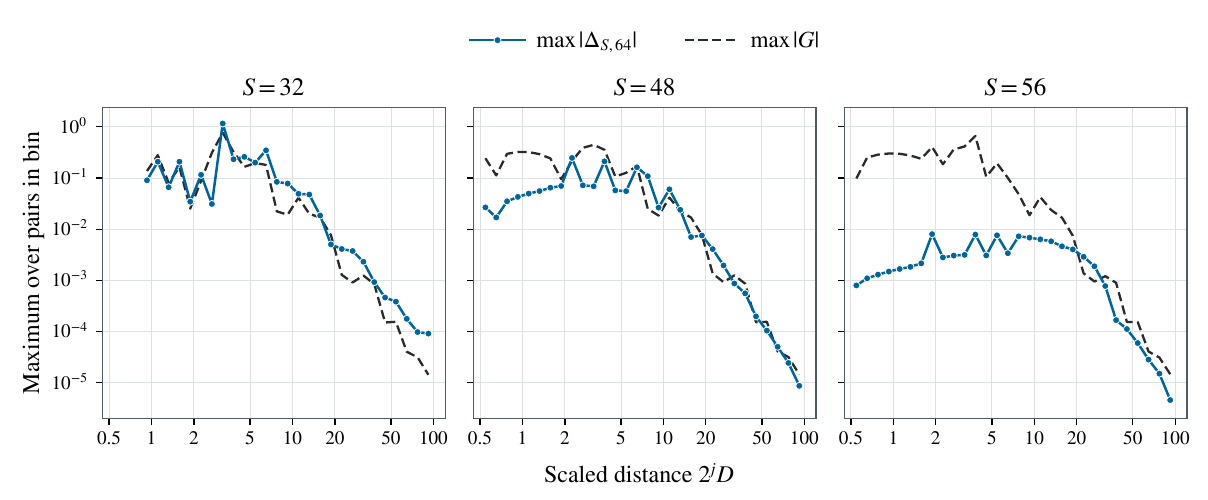}
\caption{Spatial localization for the standard window at $j=j'=5$, $Q=64$.
Each panel shows the maxima of $|\Delta_{S,64}|$ and $|G|$ over pairs of centers
in each nonempty bin of $2^jD$. We use $30$ logarithmically spaced bins from
$1/2$ to $32\pi$, closed on the left and open on the right, with $32\pi$ included
in the last bin. Points mark geometric bin centers.
On each parallel we group the $128$ consecutive longitudes into blocks of size
$4$, $6$ or $7$ for $S=32$, $48$ or $56$, respectively, starting at longitude zero
and retaining the final block even when shorter. The first node of each block
is its center and receives the sum of the sampling weights in the block.}
\label{fig:abs_localization}
\end{figure}

\begin{samepage}
\emph{Spatial decay of the aliasing correction.}
Figure~\ref{fig:abs_localization} compares the envelopes of $|\Delta_{S,64}|$ and $|G|$
at $j=j'=5$ for three values of $S$ below the exactness threshold $64$.
Each panel uses the same centers and weights for the two matrices.
The envelopes need not be monotone, and for $S=32$ the largest entries of $|\Delta_{S,64}|$ in the last distance bin exceed those of $|G|$.
Theorem~\ref{thm:localization}\,(iii) controls the absolute
size of the entries and gives no bound on the ratio of these maxima.
It applies also at $S=32$, where $2S-2^{j+1}=0$ and the resolution condition
\textup{(H2$'$)} of part~(ii) fails.\par
\end{samepage}

{\interlinepenalty=10000
\emph{Aliasing bias of the power spectrum estimator.}
For $C_\ell=\ell^{-3}$ truncated at degree $40$, Proposition~\ref{prop:ps_bias_exact} agrees to rounding level with direct sector sums $\sum_m\mathbb E|\widetilde a_{\ell,m}|^2$ on several grids with $j=1,2$, including cases with $Q<S$.\par}

For the lower bound in Proposition~\ref{prop:ps_bias_sharp}\,(b), we took $\alpha\in\{2.5,3,4\}$, $n=2^j$ with $j=1,2,3$, and
$(S,Q)\in\{(3n,3n),(3n+4,6n),(4n,n),(5n,5n),(n,n),(n,3n)\}$.
We truncated $C_{\ell'}=(\ell')^{-\alpha}$ at degree $2S+2n+8$.
The proof of~(b) uses only the term $L=2S$, for which the triangle rule restricts the source degrees to $2S-\ell\leq\ell'\leq2S+\ell$.
Since $\ell\leq2n-1$ and $S\geq n$, this interval lies entirely within the retained spectrum, so the same lower bound holds with $c_T'=1$.
The computed bias exceeded the lower bound in all $54$ cases, and when $Q\geq S$ the term $L=2S$ accounted for at least half of it.

For the untruncated power law $C_\ell=\ell^{-\alpha}$, we evaluated the bias numerically using~\eqref{eq:tight_kernel}.
For the off-diagonal covariance we combined the generating function of $(2\ell+1)P_\ell(t)$ with the Laplace representation of $\ell^{-\alpha}$.
Over $j=1,2,3$ and $24\leq S=Q\leq40$, the scaled bias $\mathrm{bias}\cdot S^\alpha/4^j$ varies by less than $20\%$ for each $\alpha\in\{2.5,3,4\}$,
in agreement with the order $4^jS^{-\alpha}$ of Propositions~\ref{prop:ps_bias_rate} and~\ref{prop:ps_bias_sharp}\,(c).

\subsection{Comparison of the sampling schemes}
\label{subsec:numerical_healpix}

\begin{figure}[htbp]
\centering
\includegraphics[width=\textwidth]{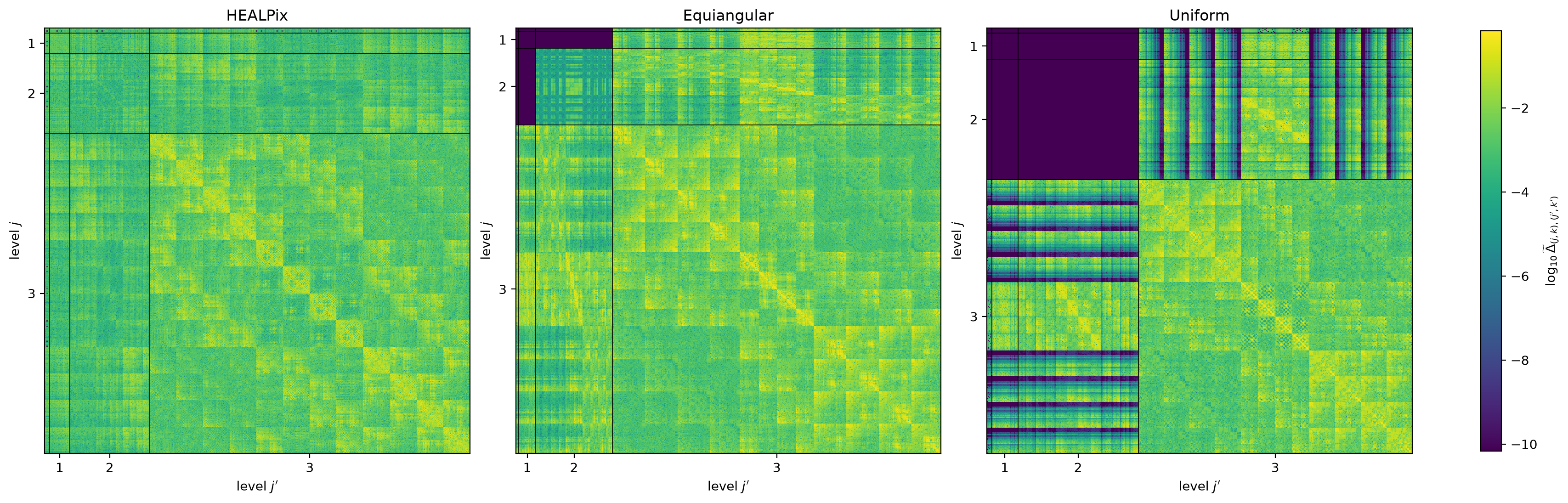}
\caption{Normalized aliasing correction $|\Delta(j,k;j',k')|/\sqrt{G(j,k;j,k)\,G(j',k';j',k')}$, in $\log_{10}$ scale, for
the needlet levels $j,j'\leq3$, on sampling grids too coarse for these levels: HEALPix with $N_{\mathrm{side}}=4$ ($192$
points, $1020$ needlets), the equiangular scheme with $L=14$ ($196$ points, $1244$ needlets) and the uniform grid
$\mathcal G_{12,8}$ ($192$ points, $795$ needlets, centers on $\mathcal G_{16,16}$). Within each level the centers are
ordered by their HEALPix NESTED index at $N_{\mathrm{side}}=64$; the black lines separate the levels, and the level $j=0$ is
not labeled. Each matrix is drawn on the same square.}
\label{fig:aliasing-comparison}
\end{figure}

Figure~\ref{fig:aliasing-comparison} shows the aliasing correction of the three schemes for the levels $j\leq3$, on sampling
grids of about $192$ points, too coarse for these levels: HEALPix with $N_{\mathrm{side}}=4$, the equiangular scheme with
$L=14$ and the uniform grid with $(S,Q)=(12,8)$, for which $J_N=2$ and $Q<S$, so that both primary and secondary aliases are
present (Theorem~\ref{thm:final_needlet_coupling}). To make the matrices comparable, the entries are normalized by the
diagonal of $G$, which removes the cubature weights, and the centers of each level are ordered by their HEALPix NESTED index at
$N_{\mathrm{side}}=64$. This gives a common ordering convention for the three panels.
Large entries tend to cluster near the block diagonals in these plots.
The localization bounds of Theorem~\ref{thm:localization} and Proposition~\ref{prop:universal_localization}
concern geodesic distance. Nearby centers on opposite sides of a cell boundary can be far apart in the NESTED ordering.
In the computed HEALPix matrix all ten blocks with $0\leq j\leq j'\leq3$ are nonzero.
On the square Fej\'er grid with $L=14$, Corollary~\ref{cor:eq_sharp} shows that precisely
the blocks with $L_j+L_{j'}\leq13$ vanish. For $j\leq j'$ these are
$(0,0)$, $(0,1)$, $(0,2)$, $(1,1)$ and $(1,2)$.
For the uniform grid the blocks with $j,j'\leq J_N=2$ vanish (Lemma~\ref{lem:grid_exactness}).
The blocks between level $3$ and levels $j'\leq2$ carry only secondary aliases, which couple $m$ to $m\pm2Q$.
Their entries are of order one near the equator and many orders of magnitude smaller near the poles (dark bands).

To investigate the dependence of the block norms on the sampling resolution, we also consider HEALPix
sampling with exact needlet center cubatures, as in Remark~\ref{rem:healpix_implications}.
In this setting Proposition~\ref{prop:isometric_reduction} gives
\[
  \|\Delta_H^{(j\to j')}\|_{\mathrm{op}}\geq\|F_j E^{(0)} F_{j'}\|_{\mathrm{op}},
  \qquad
  E^{(0)}:=[\mathcal E_H(\ell0;\ell'0)]_{\ell\in\Lambda_j,\,\ell'\in\Lambda_{j'}} ,
\]
where the filters on the right are restricted to the zonal modes.
For $j=j'=4$, Proposition~\ref{prop:healpix_fixed} gives the same limit for the scaled full block norm and its scaled zonal compression,
\[
 \lim_{N\to\infty} N^2\|\Delta_H^{(4\to4)}\|_{\mathrm{op}}
 =\lim_{N\to\infty} N^2\|F_4E^{(0)}F_4\|_{\mathrm{op}}
 =\|Z\|_{\mathrm{op}}\simeq 12.48 .
\]
Here $N=N_{\mathrm{side}}$. The two norms can differ at finite resolution.
We evaluated the full filtered matrix using~\eqref{eq:healpix_error}, grouping orders modulo four.
At $N=8$ the scaled full norm is more than twice the zonal one, while at $N=1024$ both agree with the limit to four significant figures.

For $N=2^J$, $J=1,\ldots,10$, we also computed, for $(j,j')=(J,J),(J-1,J),(J-1,J-1)$, the zonal compressions and
the rank-one submatrices on even degrees with orders $(-2,2)$ used in the proof of Proposition~\ref{prop:healpix_growing}.
Each of them gives a positive lower bound for the full norm with exact center cubatures.
Proposition~\ref{prop:healpix_growing} proves that the full norms stay bounded away from zero in all three regimes, including for equal-weight pixel centers.

The experiments thus illustrate the distinction between exactness and localization in
Section~\ref{sec:comparison}. On the uniform grid the Gram matrices agree at the predicted threshold.
Below it the correction is spatially localized, and Theorem~\ref{thm:two_sided} bounds the block norms
in its stated range. The equiangular scheme integrates the same needlet products exactly with about twice as many points
in Figure~\ref{fig:alias_free_threshold}. For HEALPix the correction remains spatially localized
(Proposition~\ref{prop:universal_localization}), although the Gram discrepancy stays positive.

\section{Discussion and Outlook}
\label{sec:conclusions}

\subsection{Conclusions}
\label{subsec:conclusions_summary}

The analysis separates two properties of a sampling rule that are often identified:
exactness on the products of needlets at a given level, and exact recovery of the needlet
coefficients at that level. The first does not imply the second, because finer levels of the
field still contribute to the error. With exact center cubatures this contribution
biases the band power upwards by the mean squared coefficient error divided by $4\pi$
(Proposition~\ref{prop:ps_bias_exact}).

On the uniform grid the bias is set by the number of colatitudes. Increasing the
number of longitudes removes the secondary aliases, but for power-law spectra the relative bias
has exact order $(2^j/S)^\alpha$ for every $Q\geq S$
(Propositions~\ref{prop:ps_bias_rate} and~\ref{prop:ps_bias_sharp}). The exactness threshold is
sharp: one missing colatitude already produces a nonzero block, whose norm is governed by the
window near the edge of its support (Theorem~\ref{thm:two_sided}).

Spatial localization, on the other hand, is robust: it holds for the uniform grid,
direct equiangular quadrature and HEALPix, since it only requires regular positive
weights. What distinguishes the three schemes is exactness. The equiangular rules need roughly
one more dyadic level than the uniform grid, while HEALPix has no exactness threshold, with block
norms of order $N_{\mathrm{side}}^{-2}$ at fixed levels and of order one at levels
comparable to $N_{\mathrm{side}}$.

\subsection{Generalizations}
\label{subsec:generalizations}

Two extensions of the scalar theory on $\mathbb S^2$ appear natural.
For product grids on $\mathbb S^d$, $d\geq2$, the classification of primary and secondary
harmonic aliases in~\cite{durpat19} gives the exactness thresholds, and the needlet amplitudes
$2^{jd/2}$ together with caps of volume $\rho^d$ suggest the cross-scale factor $2^{-d|j-j'|/2}$.
A weighted Schur argument as in Corollary~\ref{cor:operator_norm} would then require a packing
bound in dimension $d$ and a decay exponent greater than $d$, while the count of nested centers
and the Gauss--Legendre remainder estimate need separate arguments.
For spin fields on $\mathbb S^2$, the harmonic aliasing matrix is given in~\cite{durastanti26}.
For two sections $F,H$ of the same spin-$s$ bundle~\cite{gelmar}, the frame phases cancel in
$F\overline H$, which is a scalar spherical polynomial of degree at most $K+L$ when the degrees
are bounded by $K$ and $L$~\cite[Lemma~3]{gelmar2010}; scalar cubature through this degree
therefore suffices. Pure spin needlets, however, depend on the local frames chosen at the
centers, mixed needlets have scalar coefficients~\cite{gelmar2010}, and in both cases the
spectral cutoffs, the lowest modes, localization and sharpness must be revisited.

\subsection{Open problems}
\label{subsec:open_problems}

\begin{itemize}
\item \emph{Individual entries.}
Theorem~\ref{thm:two_sided} controls the block norm near exactness, but a sharp estimate for
individual entries of $\Delta_{S,Q}$ remains open, particularly for $j\leq j'$ and
$B=2S-2^{j+1}<c_0\,2^{j'}$, where only the absolute localization of
Theorem~\ref{thm:localization}\,(iii) is available.

\item \emph{HEALPix.}
The scaling of the diagonal block norm when $2^j\to\infty$ and $2^j/N_{\mathrm{side}}\to0$,
and the sharp rate of the (nonnegative) band-power bias, are unknown; weighted and iterative
HEALPix analysis~\cite{healpix_iterative_docs} requires separate study.

\item \emph{Statistical error.}
The bias should be compared with the standard deviation of the estimator, whose variance and
limiting distribution remain to be determined, and the model of noiseless point observations
on the full sphere should be extended to masks, beam smoothing and pixel averaging.

\item \emph{Applications.}
The effect of the discrepancy $\Gamma_{S,Q}-G$ on needlet-based generative
models~\cite{mari26} and on tests of non-Gaussianity in CMB data~\cite{rudjord1} remains to be
quantified.
\end{itemize}

\section*{Funding}
C. Durastanti is supported by Sapienza University of Rome
through the Bandi di Ateneo programme (grants RM123188F69A66C1 and RG1241907D2FF327). He is also a member of the Gruppo Nazionale per l'Analisi Matematica, la Probabilit\`a e le loro
Applicazioni (GNAMPA) of the Istituto Nazionale di Alta Matematica (INdAM).

\section*{Declaration of generative AI and AI-assisted technologies in the manuscript preparation process}

During the preparation of this work, the authors used Claude (Anthropic) for suggestions on the numerical experiments, critical examination of the localization arguments in Section~\ref{sec:coupling}, and language support, and Codex (OpenAI) for an adversarial review of the mathematical arguments and support with bibliographic research and citation verification. The authors reviewed and edited the content as needed and take full responsibility for the article.

\clearpage
\appendix
\section{Sampling geometry, alternative sampling schemes and numerical checks}\label{app:examples}
\setcounter{figure}{0}
\renewcommand{\thefigure}{\thesection.\arabic{figure}}
\renewcommand{\theHfigure}{appendix.\thesection.\arabic{figure}}
\setcounter{theorem}{0}
\renewcommand{\thetheorem}{\thesection.\arabic{theorem}}
\renewcommand{\theHtheorem}{appendix.\thesection.\arabic{theorem}}
\setcounter{remark}{0}
\renewcommand{\theremark}{\thesection.\arabic{remark}}
\renewcommand{\theHremark}{appendix.\thesection.\arabic{remark}}
\setcounter{equation}{0}
\renewcommand{\theequation}{\thesection.\arabic{equation}}
\renewcommand{\theHequation}{appendix.\thesection.\arabic{equation}}

\subsection{Geometry and weights of strided center sets}\label{app:strides}

Take the sets $X_j$ of Remark~\ref{rem:strided} under its comparability and divisibility assumptions.
With $d_j=J_N-j$, the stride in both coordinates is $2^{d_j}$.
The numbers of retained colatitudes and longitudes are the integers
\[
N_j^{(\vartheta)}=\frac{S}{2^{d_j}},\qquad
N_j^{(\varphi)}=\frac{2Q}{2^{d_j}},\qquad
K_j=N_j^{(\vartheta)}N_j^{(\varphi)}=\frac{2SQ}{4^{d_j}}\asymp4^j,
\]
where we used $2^{J_N+1}\leq S<2^{J_N+2}$, which follows from the definition of $J_N$, and $S\leq Q\leq\kappa S$.
Consecutive retained colatitudes have separation $\asymp2^{d_j}/S\asymp2^{-j}$, while the longitudinal coordinate spacing is
\[
\Delta\varphi_j=\frac{\pi\,2^{d_j}}{Q}
\asymp\frac{S}{Q}\,2^{-j}\asymp2^{-j}.
\]
Thus the geodesic spacing along a parallel is $\asymp2^{-j}\sin\vartheta$ and the centers cluster near the
poles: for $Q\geq S$, the parallel $p=0$ alone has $N_j^{(\varphi)}\geq2^{j+2}$ centers, all within distance $2\cdot2^{-j}$ of the north pole.
Since the Gauss--Legendre colatitudes are symmetric about the equator but the stride starts at $p=0$, the set $X_j$ is not symmetric when $d_j>0$:
the parallel closest to the south pole is $p=S-2^{d_j}$. For $j<J_N$, each center $\xi_{p,q}\in X_j$ is the corner of the index cell
$[p,p+2^{d_j})\times[q,q+2^{d_j})$, which contains exactly four level-$(j+1)$ centers, $\xi_{p,q}$ itself included.

In particular,
\[
K_j=\frac{1}{4}K_{j+1}\quad(0\leq j<J_N),
\qquad
K_{J_N-r}=4^{-r}K_{J_N},
\qquad r=0,\ldots,J_N,
\]
consistently with $K_j\asymp4^j$.
Figure~\ref{fig:dyadic_centers} in Section~\ref{subsec:needlet_centers} illustrates this selection.

Suppose that positive weights exact through $2L_j$ are available on $X_j$, and let $\mathcal C_j$ index the centers on the northernmost parallel $p=0$. Under the assumptions above, $|\mathcal C_j|=N_j^{(\varphi)}\asymp2^j$, and these centers lie within distance $2^{1-j}$ of the north pole. Lemma~\ref{lem:packing} therefore gives
\[
\sum_{k\in\mathcal C_j}\lambda_{j,k}\lesssim4^{-j},
\qquad
\frac{1}{|\mathcal C_j|}\sum_{k\in\mathcal C_j}\lambda_{j,k}\lesssim8^{-j}.
\]
The $O(8^{-j})$ estimate controls the average weight on this parallel.
For individual weights, Proposition~\ref{prop:nested_positive}\,(i) with $n=L_j$ gives $\lambda_{j,k}\leq\pi\,4^{-j}$.
Nevertheless, a lower bound $\lambda_{j,k}\geq c\,4^{-j}$ for every $k\in\mathcal C_j$, with $c>0$ independent of $j$, $S$ and $Q$, would imply $\sum_{k\in\mathcal C_j}\lambda_{j,k}\gtrsim2^{-j}$, contradicting the packing bound as $j$ grows. Thus the two-sided estimate $\lambda_{j,k}\asymp4^{-j}$ cannot hold uniformly over all centers and resolutions; the pointwise upper bound $\lambda_{j,k}\lesssim4^{-j}$ is the one used in Section~\ref{sec:coupling}.

For arbitrary integers $Q\geq S\geq2$, the same selection still defines nested sets, with
\[
N_j^{(\vartheta)}=\left\lceil\frac{S}{2^{d_j}}\right\rceil,\qquad
N_j^{(\varphi)}=\left\lceil\frac{2Q}{2^{d_j}}\right\rceil,\qquad
K_j=N_j^{(\vartheta)}N_j^{(\varphi)}\asymp\frac{Q}{S}\,4^j,
\]
with absolute comparison constants. Thus $Q\geq S$ alone does not give $K_j\asymp4^j$ uniformly in $Q/S$. Without divisibility, the last retained colatitude has index $2^{d_j}\lfloor(S-1)/2^{d_j}\rfloor$, the longitude spacing across $2\pi$ can differ from the other gaps, and, for $j<J_N$, boundary index cells can have fewer than four children.

\subsection{HEALPix}\label{app:healpix}

We use the notation of Section~\ref{subsec:healpix}, with $N=N_{\mathrm{side}}$.
Number the rings $r=1,\ldots,4N-1$ from north to south.
The height $z_r=\cos\vartheta_r$ and the number $n_r$ of pixels on each ring are given by~\cite[Section~5.1]{gorski_healpix}
\[
 (z_r,n_r)=
 \begin{cases}
 (1-r^2/(3N^2),\,4r), & 1\leq r<N,\\
 ((4N-2r)/(3N),\,4N), & N\leq r\leq3N,\\
 (-1+(4N-r)^2/(3N^2),\,4(4N-r)), & 3N<r<4N .
 \end{cases}
\]
Thus $z_{4N-r}=-z_r$ and $n_{4N-r}=n_r$. For $N=1$ all three rings lie in the equatorial belt.
Summing over the two caps and the belt gives
\[
\frac{1}{N_{\mathrm{pix}}}\sum_{r=1}^{4N-1} n_r z_r^2
=\frac{1}{12N^2}\left[8\sum_{i=1}^{N-1}i\left(1-\frac{i^2}{3N^2}\right)^2
 +\frac{32}{9N}\sum_{k=1}^N k^2\right]
=\frac13-\frac{5N^2+1}{162N^4}.
\]
Hence $\mathcal E_H(1,0;1,0)=-(5N^2+1)/(54N^4)\ne0$ for every $N$.

The longitudes on ring $r$ are $\varphi_{q,r}=2\pi(q+\phi_r)/n_r$, $0\leq q<n_r$.
In the caps $\phi_r=\tfrac12$. In the belt $\phi_r=\tfrac12$ for $r-N$ even and $\phi_r=0$ for $r-N$ odd.
In particular $\phi_{4N-r}=\phi_r$.
All weights equal $4\pi/N_{\mathrm{pix}}$. Writing $Y_{\ell,m}=c_{\ell,m}P_{\ell,m}(\cos\vartheta)e^{im\varphi}$ and summing first over the pixels of ring $r$, with
$\sum_{q=0}^{n_r-1}e^{i(m'-m)\varphi_{q,r}}=n_r\,e^{2\pi i(m'-m)\phi_r/n_r}\,\mathbf 1\bigl[n_r\mid(m'-m)\bigr]$, one finds
\begin{equation}\label{eq:healpix_error}
\mathcal{E}_H(\ell m;\ell'm')
=\frac{4\pi}{N_{\mathrm{pix}}}\,c_{\ell,m}c_{\ell',m'}\sum_{r:\ n_r\mid(m'-m)} n_r\,e^{2\pi i(m'-m)\phi_r/n_r}\,
P_{\ell,m}(\cos\vartheta_r)\,P_{\ell',m'}(\cos\vartheta_r)\;-\;\delta_{\ell\ell'}\delta_{mm'} .
\end{equation}
For $N\geq2$ and $m'-m=\pm4$ the divisibility condition selects only $r=1$ and $r=4N-1$.
They have $n_r=4$, heights $\pm z_1$ with $z_1=1-1/(3N^2)$ and phase factor $-1$ in~\eqref{eq:healpix_error}.
Since $\overline{Y_{\ell,-2}}=Y_{\ell,2}$ and $P_{\ell,2}(-t)=(-1)^\ell P_{\ell,2}(t)$, for $\ell,\ell'\geq2$ with $\ell+\ell'$ even we get
the two polar rings give~\eqref{eq:healpix_polar}, and they cancel for $\ell+\ell'$ odd.
For $\ell+\ell'$ even, the entry in~\eqref{eq:healpix_polar} is strictly negative whenever $2\leq\ell,\ell'\leq4N$.
Indeed, Rodrigues' formula gives $P_\ell^{(q)}(1)=(\ell+q)!/[2^q q!(\ell-q)!]$ for $0\leq q\leq\ell$.
In the Taylor expansion of $P_\ell''(1-t)$ at $t=0$, with $t=1/(3N^2)$, the terms alternate in sign.
For $0\leq k<\ell-2$, the ratio of successive absolute values is
\[
 \frac{t(\ell-k-2)(\ell+k+3)}{2(k+1)(k+3)}
 \leq\frac{(\ell-2)(\ell+3)}{18N^2}
 \leq\frac{(4N-2)(4N+3)}{18N^2}<1 .
\]
Thus $P_\ell''(z_1)>0$ (for $\ell=2$ it equals $3$), so $P_{\ell,2}(z_1)=(1-z_1^2)P_\ell''(z_1)>0$,
and likewise for $\ell'$.

\begin{lemma}[Regularity of the HEALPix weights]
\label{lem:H1_healpix}
The HEALPix pixel centers, with the weights $4\pi/N_{\mathrm{pix}}=\pi/(3N_{\mathrm{side}}^2)$,
satisfy \textup{(H1)} with $S=N_{\mathrm{side}}$ and $C_W=4\pi^3/3$.
\end{lemma}

\begin{proof}[Proof of Lemma~\ref{lem:H1_healpix}]
We claim that any two distinct pixel centers are at distance at least $\rho:=1/(2N)$.
In each cap let $i=\min(r,4N-r)$ count rings from the nearer pole, including $i=N$ for the adjoining belt ring.
\emph{Different rings.} The absolute difference in $z$ between consecutive rings is $2/(3N)$
within the belt and $(2i+1)/(3N^2)$ for local indices $i,i+1$ with $1\leq i<N$,
including the transition to the belt. Since $|dz|=\sin\vartheta\,d\vartheta$,
$\Delta\vartheta\geq\Delta z/\sup\sin\vartheta$. In the belt this gives $\Delta\vartheta\geq2/(3N)$.
In the northern cap the maximum of $\sin\vartheta$ on this interval is at $i+1$,
where $1-z_{i+1}^2\leq2(1-z_{i+1})=2(i+1)^2/(3N^2)$. Thus
$\Delta\vartheta\geq(2i+1)/(\sqrt6\,N(i+1))\geq0.6/N$ for $i\geq1$.
Reflection gives the same bound in the south.
The geodesic distance is at least $|\Delta\vartheta|$.
\emph{Same ring.} Using $2\sin(\Delta\varphi/2)\geq2\Delta\varphi/\pi$, the distance between consecutive
centers on a ring is at least $\frac2\pi\sin\vartheta_r\,\Delta\varphi$. In either cap the azimuthal
step is $\pi/(2i)$ and $\sin\vartheta_r\geq i/(\sqrt3N)$, which gives $\geq1/(\sqrt3N)$. In the belt the step is
$\pi/(2N)$ and $\sin\vartheta\geq\sqrt5/3$, which gives $\geq\sqrt5/(3N)$.
Hence the balls $B(x,\rho/2)$ around the centers are pairwise disjoint. Since $\frac{4s^2}{\pi}\leq|B(s)|\leq\pi s^2$
for $0\leq s\leq\pi$, the number of centers in $B(\xi,r)$ is at most $\pi^2(r+\rho/2)^2/\rho^2$, and
\[
\sum_{d(x,\xi)\leq r}\mathsf W(x)\leq\frac{\pi^2(r+\rho/2)^2}{\rho^2}\cdot\frac{\pi}{3N^2}
=\frac{4\pi^3}{3}\Bigl(r+\frac1{4N}\Bigr)^2 .
\]
\end{proof}

\begin{remark}[Implications for needlet aliasing under HEALPix]
\label{rem:healpix_implications}
We collect here the formal consequences of the two failures described in Section~\ref{subsec:healpix}. Throughout, the needlet system satisfies the standing assumption of Section~\ref{subsec:needlet_coupling_structure}.
Only the data are sampled at the HEALPix pixel centers.
\begin{enumerate}
\item \emph{No general exact-recovery threshold.}
  By Proposition~\ref{prop:isometric_reduction}, $\Delta_H^{(j\to j')}=0$ if and only if
  \[
  b(\ell/2^j)\,b(\ell'/2^{j'})\,\mathcal{E}_H(\ell m;\ell'm')=0
  \]
  for all $\ell\in\Lambda_j$, $\ell'\in\Lambda_{j'}$, $m,m'$.
  For any $j,j'\geq1$, choose $\ell=2^j$ and $\ell'=2^{j'}$. Both degrees are even and at least two, and $b(1)=1$ by the partition of unity. Thus~\eqref{eq:healpix_polar} gives
  \[
  \Delta_H^{(j\to j')}\neq0
  \quad\text{if}\quad
  N_{\mathrm{side}}\geq2,\qquad 2^{\max(j,j')}\leq4N_{\mathrm{side}}.
  \]
  In particular, increasing the sampling resolution does not eventually make these fixed blocks zero.

  At level zero there is an exact formula. Put $N=N_{\mathrm{side}}$ and $\delta_N:=(5N^2+1)/(54N^4)$.
  Since $\Lambda_0=\{1\}$ and $b(1)=1$, the harmonic error matrix on this level, in the order $m=-1,0,1$, is
  \[
  \boldsymbol{\mathcal E}_H^{(0,0)}
  =\operatorname{diag}(\delta_N/2,-\delta_N,\delta_N/2).
  \]
  Indeed, the selection rule modulo four makes the off-diagonal entries zero; the zonal entry is the second-moment defect computed above, and the other two diagonal entries are equal and have sum $\delta_N$ by the addition theorem and the total mass $4\pi$.
  Proposition~\ref{prop:isometric_reduction} therefore gives
  \[
  \|\Delta_H^{(0\to0)}\|_{\mathrm{op}}
  =\delta_N>0\quad\text{for every }N\geq1,
  \qquad \delta_N\sim\frac5{54}N^{-2}.
  \]

  Individual off-diagonal blocks can nevertheless vanish by symmetry. For example, the standing assumptions permit $b(3/2)=0$:
  choose $a\in(1,3/2)$ and a smooth nondecreasing function $\rho$ equal to $0$ on $(-\infty,1]$ and to $\pi/2$ on $[a,\infty)$, and set
  \[
  b(u)=\begin{cases}
  \sin\rho(2u),&1/2\leq u\leq1,\\
  \cos\rho(u),&1\leq u\leq2,\\
  0,&\text{otherwise}.
  \end{cases}
  \]
  This is a smooth nonnegative window satisfying the dyadic partition of unity, since the two overlapping terms have squared sum $\sin^2\rho(u)+\cos^2\rho(u)=1$ for $1\leq u\leq2$.
  Level zero then contains only degree one and level one only degree two. Their products are antipodally odd, so both the integral and the equal-weight HEALPix rule give zero. Consequently $\Delta_H^{(0\to1)}=0$ at every resolution.
  The absence of a general exact-recovery threshold must therefore be distinguished from non-vanishing of every individual block.
\item \emph{Uniform operator-norm bound.} The nonzero quadrature defects described in part~(1) prevent the use of the exactness argument of Corollary~\ref{cor:operator_norm}.
  The weighted Schur argument in its proof, applied to the bound with $\sqrt{\lambda_{j,k}\lambda_{j',k'}}\,4^{\min(j,j')}$ of
  Proposition~\ref{prop:universal_localization} (that is, to~\eqref{eq:aliasing_bound_lam} with $M=3$ and $\varepsilon_{S,\theta}$ replaced by~$1$), gives
  $\|\Delta_H^{(j\to j')}\|_{\mathrm{op}}\leq C$ for $N_{\mathrm{side}}\geq c_02^{\max(j,j')}$,
  a bound independent of $N_{\mathrm{side}}$. Proposition~\ref{prop:healpix_fixed} below gives the decay at fixed levels.
  For exact center cubatures through $2L_j$ and $2L_{j'}$, Proposition~\ref{prop:isometric_reduction} identifies this norm with that of $F_j\boldsymbol{\mathcal E}_H^{(j,j')}F_{j'}$. It is therefore at least the norm of the compression to $m=m'=0$ used in Section~\ref{subsec:numerical_healpix}.
  The packing of the centers required by the Schur argument is provided by Lemma~\ref{lem:packing} for centers with positive weights exact through degree $L_j$, and, for the HEALPix needlet centers of Section~\ref{sec:numerical}
  (pixel centers with $N_{\mathrm{side}}=2^j$), by Lemma~\ref{lem:H1_healpix}.
\end{enumerate}
\end{remark}

We next determine the rate at fixed levels. In addition to exact center cubatures, we consider the pixel centers used in Section~\ref{sec:numerical}, whose resolution at each level stays fixed as the sampling resolution $N$ increases.

\begin{proposition}[HEALPix sampling at fixed levels]\label{prop:healpix_fixed}
Fix $j,j'\geq0$. At each level $h\in\{j,j'\}$ choose either a positive center cubature exact through degree $2L_h$ or the equal-weight HEALPix pixel centers of resolution $2^h$. Keep the choice of rule at each level fixed.
As $N=N_{\mathrm{side}}\to\infty$,
\[
 \|\Delta_H^{(j\to j')}\|_{\mathrm{op}}
 =\frac{\kappa_{jj'}}{N^2}+O(N^{-4}),
\]
where the constants may depend on the levels, the window and the choice of center rule.
The coefficient $\kappa_{jj'}$ is positive if and only if there are active degrees $\ell\in\Lambda_j$ and $\ell'\in\Lambda_{j'}$ of the same parity.
Otherwise the block vanishes for every $N$.
In particular $\kappa_{jj'}>0$ whenever $j,j'\geq1$.

Put $s_\ell=\sqrt{(2\ell+1)/2}$ and $t=2/3$.
For exact center cubatures $\kappa_{jj'}=\|Z\|_{\mathrm{op}}$, where the rows and columns of $Z$ are indexed by $\ell\in\Lambda_j$ and $\ell'\in\Lambda_{j'}$ and
\[
 Z_{\ell\ell'}=\mathbf1_{\{\ell+\ell'\ {\rm even}\}}\,
 \frac{s_\ell s_{\ell'}}9\,b(\ell/2^j)b(\ell'/2^{j'})
 \bigl[1-P_\ell(t)P_{\ell'}(t)\bigr].
\]
\end{proposition}

\begin{proof}
Write $p_{\ell m}(z)=\sqrt{2\pi}\,c_{\ell,m}P_{\ell,m}(z)$, so $p_{\ell 0}=s_\ell P_\ell$.
For $m=m'$ the product $f=p_{\ell m}p_{\ell'm}$ is a polynomial and~\eqref{eq:healpix_error} becomes
\[
 \mathcal E_H(\ell m;\ell'm)
 =\sum_{r=1}^{4N-1}\frac{n_r}{6N^2}f(z_r)-\int_{-1}^1 f(z)\,dz .
\]
Interpolate the ring heights by $z(r/N)=z_r$, using $z(u)=1-u^2/3$ on $[0,1]$,
$z(u)=(4-2u)/3$ on $[1,3]$ and $z(u)=-z(4-u)$ on $[3,4]$.
Since $n_r/(6N^2)=-z'(r/N)/N$, the sum is the composite trapezoidal rule of step $1/N$ for
$g(u)=-z'(u)f(z(u))$. This function is continuous, polynomial on each piece and zero at both endpoints.
On each of the three intervals $[a,b]$, Euler--Maclaurin gives the trapezoidal sum minus the integral as
$(g'(b^-)-g'(a^+))/(12N^2)+O_f(N^{-4})$.
In $g'=-z''f-(z')^2f'$, the terms involving $f'$ cancel at the joins and vanish at the endpoints.
The three values of $z''$ are $-2/3,0,2/3$, so
\begin{equation}\label{eq:healpix_fixed}
 \mathcal E_H(\ell m;\ell'm)
 =\frac{f(t)+f(-t)-f(1)-f(-1)}{18N^2}+O_f(N^{-4}).
\end{equation}

For $d=m'-m\ne0$ and $4N>|d|$, only polar rings with $4i\mid d$, $i=\min(r,4N-r)$, can contribute.
There are finitely many such indices independent of $N$. Each ring has mass $O_d(N^{-2})$ and $\sin\vartheta_r=O_d(N^{-1})$.
Thus the error is $O_{\ell,\ell'}(N^{-2-|m|-|m'|})$ and hence $O_{\ell,\ell'}(N^{-6})$ whenever $4\mid d$. For other shifts it vanishes.

The bands are fixed, so these entrywise estimates give, in operator norm,
\[
 X_N:=F_j\boldsymbol{\mathcal E}^{(j,j')}_H F_{j'}
 =N^{-2}D+O(N^{-4}),\qquad D=\bigoplus_m D_m ,
\]
after grouping rows and columns by order. Each $D_m$ is the filtered coefficient of $N^{-2}$ in~\eqref{eq:healpix_fixed}.
Parity gives $D_0=-Z$. For $m\ne0$ the endpoint values vanish, so
\[
 (D_m)_{\ell\ell'}=\mathbf1_{\{\ell+\ell'\ {\rm even}\}}\,
 \frac{b(\ell/2^j)b(\ell'/2^{j'})}{9}\,p_{\ell m}(t)p_{\ell'm}(t),
\]
with zero padding for missing orders when comparing $D_m$ with $Z$.
By the addition theorem~\eqref{eq:addition_theorem},
\[
 2|p_{\ell m}(t)|^2\leq s_\ell^2\bigl[1-P_\ell(t)^2\bigr],
\]
since the two orders $\pm m$ have the same modulus. In particular $|P_\ell(t)|<1$ for $\ell\geq1$, as $p_{\ell\ell}(t)\ne0$.
Using $\sqrt{(1-x^2)(1-y^2)}\leq1-xy$ for $x,y\in[-1,1]$ gives
$|(D_m)_{\ell\ell'}|\leq Z_{\ell\ell'}/2$ for every $m\ne0$.
Since $Z$ is entrywise nonnegative, applying this bound to the absolute values of the components of a vector yields
$\|D_m\|_{\mathrm{op}}\leq\|Z\|_{\mathrm{op}}/2$.
Hence $\|D\|_{\mathrm{op}}=\|Z\|_{\mathrm{op}}$.
Proposition~\ref{prop:isometric_reduction} proves the assertion for exact centers.

For either center rule the factorization $\Delta_H^{(j\to j')}=A_j X_N A_{j'}^*$ in~\eqref{eq:generic_delta} holds.
For pixel centers at level $h$, set $n=2^h$.
The $2n+1$ belt rings each contain $4n>2L_h$ equispaced longitudes, since $L_h=2n-1$.
If a spherical polynomial of degree at most $L_h$ vanishes at these pixel centers, its longitudinal Fourier coefficients vanish on each belt ring.
After division by $\sin^{|m|}\vartheta$, each coefficient is a polynomial of degree at most $L_h-|m|$ in $\cos\vartheta$ with $2n+1$ distinct zeros.
Thus $A_h$ has full column rank. These pixel matrices are fixed, while exact center matrices are isometries.
Consequently $\Delta_H^{(j\to j')}=N^{-2}A_j D A_{j'}^*+O(N^{-4})$ in operator norm.
The reverse triangle inequality gives $\kappa_{jj'}=\|A_j D A_{j'}^*\|_{\mathrm{op}}$, positive exactly when $D\ne0$ by left invertibility of $A_j$ and $A_{j'}$.
By the formula for $Z$ this is precisely the stated parity condition. If it fails, every active pair cancels by reflection at every $N$.
For $j,j'\geq1$ the even degrees $2^j$ and $2^{j'}$ are active since $b(1)=1$.
\end{proof}

The constants in Proposition~\ref{prop:healpix_fixed} may depend on the levels. To study levels growing with $N$, we use the two polar rings in~\eqref{eq:healpix_polar}.
For pixel centers we first need a sampling estimate for functions that change sign under a quarter turn.

\begin{lemma}[Sampling on HEALPix rings]
\label{lem:ring_sampling}
Let $H_n$ denote the HEALPix pixel centers of resolution $n$ and $R$ rotation through $\pi/2$ about the polar axis.
There is an absolute constant $C$ such that every spherical polynomial $p$ of degree at most $2n-1$ satisfying $p\circ R=-p$ obeys
\[
 \|p\|_\infty\leq C\max_{\xi\in H_n}|p(\xi)|.
\]
\end{lemma}

The symmetry forces $p$ to vanish at both poles. We can thus include both poles when estimating the covering radius without changing the sampled maximum.

\begin{proof}[Proof of Lemma~\ref{lem:ring_sampling}]
Both poles are zeros of $p$. We show that the covering radius $\rho_n$ of $H_n$ augmented by the two poles satisfies
$\limsup_{n\to\infty} n\rho_n<\pi/4$.
For a point at colatitude $\theta$, consider a center at colatitude $\theta'$ with longitudinal separation $\delta$.
Its geodesic distance $d$ satisfies
\[
 4\sin^2(d/2)=4\sin^2((\theta-\theta')/2)
     +4\sin\theta\sin\theta'\sin^2(\delta/2).
\]
In the estimates below the right-hand side is $O(n^{-2})$, so replacing it by $d^2$ costs $O(n^{-4})$ uniformly.

\emph{Caps.} By reflection it suffices to consider the north. Write
$\cos\theta=1-x^2/(3n^2)$, $0\leq x\leq n$, and $q=6-(x/n)^2\in[5,6]$.
For an integer $1\leq k\leq n$ with $|x-k|\leq1$, the nearest center on ring $k$ has $\delta\leq\pi/(4k)$.
Since $d\theta/dx=2/(n\sqrt q)$ and $\sin\theta=x\sqrt q/(3n)$,
\[
 n^2d_k^2\leq \frac{4(x-k)^2}{q}+\frac{\pi^2 q}{144}\frac{x}{k}+O(n^{-1}).
\]
Here $d_k$ denotes the distance to that center. The remainder is uniform since $x/k\leq2$ and $|q(x)-q(k)|\leq2/n$, with $q(x)=6-(x/n)^2$.
For $x\leq1/2$ use the pole, giving $n^2d^2\leq1/6+O(n^{-1})$.
For $1/2\leq x\leq1$ use $k=1$, giving at most $1/6+\pi^2/24+O(n^{-1})$.

For $1\leq x\leq n$, write $x=i+u$ with $1\leq i<n$ and $0\leq u\leq1$.
Average the bounds for $k=i,i+1$ with weights $i(1-u)/x$ and $(i+1)u/x$.
These sum to one and give mean $1$ for $x/k$. The mean of $(x-k)^2$ is
\[
 u(1-u)\frac{i+1-u}{i+u}\leq\frac8{27}.
\]
Indeed it is at most $1/4$ for $u\geq1/2$ and at most $2u(1-u)^2$ otherwise.
The smaller squared distance, multiplied by $n^2$, is thus at most
$32/(27q)+\pi^2 q/144+O(n^{-1})$. The leading bound is convex in $q$ and below $0.612$ at both endpoints.

\emph{Belt.} Put $s=\sin\theta$, so $5/9\leq s^2\leq1$.
The two bracketing rings have colatitude gap $2/(3ns)+O(n^{-2})$.
Choose the closer ring in colatitude. Its nearest pixel has $\delta\leq\pi/(4n)$, giving
\[
 n^2d^2\leq \frac1{9s^2}+\frac{\pi^2s^2}{16}+O(n^{-1}).
\]
For $s^2\leq3/4$, convexity in $s^2$ bounds the leading term by its endpoint maximum, below $0.612$.
For $s^2\geq3/4$, if $\delta\leq5\pi/(24n)$ the leading bound is at most $4/27+25\pi^2/576$.
Otherwise the half-step stagger gives a center on the other ring within $\pi/(24n)$ in longitude.
Using the full colatitude gap gives at most $16/27+\pi^2/576$ to leading order.
Both bounds are below $0.612<\pi^2/16$, proving the covering estimate.

Finally a real trigonometric polynomial $T$ of degree at most $L\geq1$ with $T(0)=\|T\|_\infty=1$ satisfies $T(t)\geq\cos(Lt)$ for $0\leq t\leq\pi/L$.
Indeed a strict violation persists on replacing $T$ by $(1-\epsilon)T+\epsilon(1+\cos t)/2$ for small $\epsilon>0$.
The difference from $\cos(Lt)$ then has a zero of multiplicity at least two at $0$, a zero between the violation and $\pi/L$, and at least $2L-2$ further zeros by alternating signs at $k\pi/L$, $1\leq k\leq2L-1$. This exceeds $2L$ zeros counted with multiplicity in one period.
Apply the comparison along a great circle from a maximum of $|p|$ to the nearest augmented node for $p\not\equiv0$, taking the normalized real part after a phase rotation.
For sufficiently large $n$, $\cos((2n-1)\rho_n)$ is bounded below by a positive constant.
The poles give zero, so the claimed estimate follows. For the finitely many smaller $n$ use injectivity on the belt as in Proposition~\ref{prop:healpix_fixed} and equivalence of norms.
\end{proof}

\begin{proposition}[HEALPix sampling at growing levels]\label{prop:healpix_growing}
Let $n=2^j$, $n'=2^{j'}$, with $2\leq n,n'\leq N=N_{\mathrm{side}}$.
At each level use either of the two center rules of Proposition~\ref{prop:healpix_fixed}.
There exist $c_b,C_b>0$ independent of $j,j'$ and $N$ such that
\[
 c_b\left(\frac{nn'}{N^2}\right)^3
 \leq\|\Delta_H^{(j\to j')}\|_{\mathrm{op}}\leq C_b .
\]
In particular, for $N=2^J$, $j=J-a$ and $j'=J-a'$ with fixed nonnegative integers $a,a'$, the norm is of order one as $J\to\infty$.
\end{proposition}

\begin{proof}
The upper bound follows from the weighted Schur argument in Remark~\ref{rem:healpix_implications}(2) with $c_0=1$.
For the lower bound write $\zeta_s=1-1/(3s^2)$ and $p_\ell(s)=c_{\ell,2}P_{\ell,2}(\zeta_s)$.
For $2\leq\ell\leq2s-1$, $s\geq2$, the ratio bound following~\eqref{eq:healpix_polar} is below $1/2$.
Hence $P_\ell''(\zeta_s)\geq P_\ell''(1)/2=(\ell+2)!/[16(\ell-2)!]$.
Since $c_{\ell,2}\asymp\ell^{-3/2}$ and $1-\zeta_s^2\asymp s^{-2}$, we have
\[
 p_\ell(s)\gtrsim\ell^{5/2}s^{-2}.
\]
Choose $0<\delta<1/2$ such that $b\geq1/2$ on $[1,1+\delta]$.
There are at least $\delta n/2$ even degrees in $[n,(1+\delta)n]$ since $n$ is even.

For exact center cubatures one can already conclude from Proposition~\ref{prop:isometric_reduction}.
Indeed the submatrix of $X_N=F_j\boldsymbol{\mathcal E}_H^{(j,j')}F_{j'}$ on even degrees with orders $m=-2$, $m'=2$ is
$-8\pi v_n v_{n'}^\top/(3N^2)$ by~\eqref{eq:healpix_polar}, where $(v_n)_\ell=b(\ell/n)p_\ell(N)$.
The selected interval gives $\|v_n\|_2\gtrsim_b n^3/N^2$ and likewise for $n'$, proving the lower bound.

To allow pixel centers, we represent two Fourier coefficients by vectors of controlled norm.
For $m=\pm2$ define
\[
 T_{n,m}f=\frac1{2\pi}\int_0^{2\pi} f(\arccos \zeta_n,\varphi)e^{-im\varphi}\,d\varphi .
\]
For $f=\sum_{\ell\in\Lambda_j}\sum_{k=-\ell}^{\ell}u_{\ell k}Y_{\ell,k}$ we claim that
$|T_{n,m}f|\leq Cn\|A_j u\|_2$, with $A_j$ as in Proposition~\ref{prop:isometric_reduction}.
For exact centers this follows from the addition theorem, $\|f\|_\infty\leq 2n\|f\|_2/\sqrt{4\pi}$ and $\|f\|_2=\|A_j u\|_2$.
For pixel centers put $P f=\tfrac14\sum_{r=0}^3(-1)^r f\circ R^r$.
Then $T_{n,m}Pf=T_{n,m}f$ and $(Pf)\circ R=-Pf$.
Since $H_n$ is invariant under $R$, Lemma~\ref{lem:ring_sampling} gives
\[
 |T_{n,m}f|\leq\|Pf\|_\infty\leq C\max_{H_n}|Pf|
 \leq C\max_{H_n}|f|\leq C\sqrt{3/\pi}\,n\|A_j u\|_2 ,
\]
using the pixel weight $\pi/(3n^2)$.
By the Riesz representation theorem on the range of $A_j$ there exists $w_{n,m}$ with
$\|w_{n,m}\|_2\leq Cn$ and
\[
 w_{n,m}^*A_j u=T_{n,m}f=\sum_{\ell\in\Lambda_j}p_\ell(n)u_{\ell m}.
\]
For $e=0,1$ put
\[
 B_{n,e}=\sum_{\substack{\ell\in\Lambda_j\\\ell\equiv e\pmod2}}
 b(\ell/n)p_\ell(n)p_\ell(N).
\]
All summands are nonnegative, and the same interval of even degrees gives $B_{n,0}\gtrsim_b n^4/N^2$.
Using $\Delta_H^{(j\to j')}=A_j X_N A_{j'}^*$ and~\eqref{eq:healpix_polar} now yields
\[
 \left|w_{n,-2}^*\Delta_H^{(j\to j')}w_{n',2}\right|
 =\frac{8\pi}{3N^2}\sum_{e=0}^1 B_{n,e}B_{n',e}
 \gtrsim_b\frac{n^4(n')^4}{N^6}.
\]
The product of the two vector norms is at most $C^2nn'$. This proves the lower bound, which for fixed offsets is $c_b\,2^{-3(a+a')}$ independently of $J$.
\end{proof}

{\emergencystretch=3em
\begin{remark}[Equal-weight HEALPix pixel centers]
\label{rem:healpix_open}
Injectivity at each fixed level does not settle the full tightness defect of the needlet system with equal-weight HEALPix pixel centers used in Figures~\ref{fig:alias_free_threshold} and~\ref{fig:aliasing-comparison}.
The size of this defect over all levels remains open.
At level zero the center resolution is $1$. By Remark~\ref{rem:healpix_implications}(1),
the matrix $A_0$ in~\eqref{eq:generic_delta} satisfies
\[
  D:=A_0^*A_0=\operatorname{diag}(19/18,8/9,19/18).
\]
Since only level zero contributes at degree one, the energy identity already fails on this subspace.
For data sampled at resolution $N=N_{\mathrm{side}}$, write $E=\boldsymbol{\mathcal E}_H^{(0,0)}$
and $\delta_N=(5N^2+1)/(54N^4)$. As $b(1)=1$ and $A_0D^{-1/2}$ is an isometry,
\[
  \|\Delta_H^{(0\to0)}\|_{\mathrm{op}}
  =\|A_0 E A_0^*\|_{\mathrm{op}}
  =\|D^{1/2} E D^{1/2}\|_{\mathrm{op}}
  =\tfrac89\,\delta_N
  =\frac{4(5N^2+1)}{243N^4}.
\]
Thus the norm with pixel centers is strictly smaller than the zonal error $\delta_N$,
which equals the block norm for exact center cubatures. This calculation concerns only level zero.
\end{remark}}

\subsection{Equiangular sampling}\label{app:equiangular}

We first consider the Fej\'er grid with $L(2L-1)$ points, formed by $L$ equispaced colatitudes
$\vartheta_p = \pi(2p+1)/(2L)$ for $p=0,\ldots,L-1$, combined with
$2L-1$ equiangular longitudinal points $\varphi_q = 2\pi q/(2L-1)$
for $q=0,\ldots,2L-2$.
(The grid of the sampling theorem of~\cite{mcewenwiaux} is slightly different: $\vartheta_t=\pi(2t+1)/(2L-1)$, $t=0,\ldots,L-1$, which includes $\vartheta=\pi$; both grids are covered by Lemma~\ref{lem:H1_equiangular}.)

The $2L-1$ equiangular longitudinal nodes satisfy
\[
  \sum_{q=0}^{2L-2} e^{i(m-m')\varphi_q}
  = (2L-1)\,\mathbf{1}\bigl[(2L-1)\mid(m-m')\bigr].
\]
For $|m-m'|\leq2L-2$ the sum equals $(2L-1)\,\delta_{mm'}$. Harmonics of level $j$ have $|m|\leq2^{j+1}-1$, so the phase cancellation holds for all
harmonics in the needlet band as soon as $2^{j+2}-2\leq2L-2$, that is $L\geq2^{j+1}$ (for two levels $j,j'$: $L\geq2^j+2^{j'}$).

The colatitudinal nodes are equiangularly spaced, not Gauss--Legendre.
The interpolatory colatitudinal rules considered here integrate polynomials in
$\cos\vartheta$ exactly at least through degree $L-1$, compared to degree
$2L-1$ for a GL rule with the same number of nodes.
For Fej\'er's rule with odd $L$, symmetry also gives exactness through degree $L$. Using the common guarantee through $L-1$, exact colatitudinal integration of the product
$P_{\ell,m}P_{\ell',m'}$ for needlets at scale $j$
(for $m=m'$ and $\ell,\ell'\leq L_j=2^{j+1}-1$ a polynomial of degree at most $2^{j+2}-2$ in $\cos\vartheta$) is guaranteed as soon as
\[
  L \;\geq\; 2^{j+2}-1,
\]
roughly twice the threshold $S \geq 2^{j+1}$ of the uniform
spherical sampling scheme (where $2S-1\geq2^{j+2}-2$).

\begin{lemma}[Regularity of the equiangular weights]
\label{lem:H1_equiangular}
Consider the equiangular schemes with $2L-1$ equispaced longitudes $2\pi q/(2L-1)$ and weights
$\mathsf W(x_{t,q})=\frac{2\pi}{2L-1}\,w_t$, where $w_t$ are the weights of the unique $L$-point rule on the colatitudes
exact on polynomials of degree at most $L-1$ in $\cos\vartheta$, for either of the following colatitudes:
\textup{(i)} $\vartheta_t=\pi(2t+1)/(2L)$, $t=0,\ldots,L-1$ (the grid of Section~\ref{subsec:equiangular}; the rule is Fej\'er's first rule);
\textup{(ii)} $\vartheta_t=\pi(2t+1)/(2L-1)$, $t=0,\ldots,L-1$, which includes $\vartheta_{L-1}=\pi$ (the grid of the sampling theorem of~\cite{mcewenwiaux}).
Then $w_t>0$ and \textup{(H1)} holds with $S=L$, with an absolute constant $C_W$ ($L\geq2$).
\end{lemma}

\begin{proof}[Proof of Lemma~\ref{lem:H1_equiangular}]
(i) The weights of Fej\'er's first rule are (see~\cite{waldvogel06})
$w_p=\frac2L\bigl(1-2\sum_{k=1}^{\lfloor L/2\rfloor}\frac{\cos2k\vartheta_p}{4k^2-1}\bigr)$.
By the Fourier series of $|\sin\vartheta|$, $\sum_{k\geq1}\frac{\cos2k\vartheta}{4k^2-1}=\frac12-\frac\pi4\sin\vartheta$,
and $\sum_{k>K}\frac1{4k^2-1}=\frac1{2(2K+1)}$; with $K=\lfloor L/2\rfloor$ (so that $2K+1\geq L$) this gives
$|w_p-\frac\pi L\sin\vartheta_p|\leq\frac2{L^2}$. Since $\vartheta_p\in[\frac\pi{2L},\pi-\frac\pi{2L}]$, we have
$\sin\vartheta_p\geq\frac1L$, hence
\[
(\pi-2)\,\frac{\sin\vartheta_p}{L}\;\leq\;w_p\;\leq\;(\pi+2)\,\frac{\sin\vartheta_p}{L}.
\]
In particular $w_p>0$. Let $h=\pi/(2L)$ and let $C_{p,q}=[\vartheta_p-h,\vartheta_p+h]\times[\varphi_q-\frac\pi{2L-1},\varphi_q+\frac\pi{2L-1}]$.
These cells tile the sphere, and
$|C_{p,q}|=2\sin\vartheta_p\sin h\cdot\frac{2\pi}{2L-1}\geq\frac{2\sin\vartheta_p}{L}\cdot\frac{2\pi}{2L-1}$,
so that $\mathsf W(x_{p,q})\leq\frac{\pi+2}2\,|C_{p,q}|$. Each cell has diameter at most $8/L$, so the cells whose
node lies in $B(\xi,r)$ are disjoint subsets of $B(\xi,r+8/L)$, and
$\sum_{d(x,\xi)\leq r}\mathsf W(x)\leq\frac{\pi+2}2\,\pi\,(r+8/L)^2\leq C(r+L^{-1})^2$.

(ii) Put $N=2L-1$. The points $\vartheta_{t'}=\pi(2t'+1)/N$, $t'=0,\ldots,N-1$, are equispaced on $[0,2\pi)$ and
$\vartheta_{N-1-t}=2\pi-\vartheta_t$. Polynomials of degree at most $L-1$ in $\cos\vartheta$ are the even trigonometric polynomials of degree at most $L-1$.
Integrating their trigonometric interpolant at these $N$ nodes against $\frac12|\sin\vartheta|$ gives an exact quadrature with weights determined by the Fourier moments of this density. Folding the nodes
$\vartheta_{N-1-t}$ onto $\vartheta_t$ gives $w_t=\omega_t$ for $t\leq L-2$ and $w_{L-1}=\frac12\omega_{L-1}$, with
\[
\omega_t=\frac4N\Bigl(1-2\sum_{m=1}^{K}\frac{\cos2m\vartheta_t}{4m^2-1}\Bigr),\qquad K=\Bigl\lfloor\frac{L-1}2\Bigr\rfloor.
\]
(Up to the azimuthal factor $2\pi/L$ these are the weights $q(\vartheta_t)$ of~\cite{mcewenwiaux}; this follows from uniqueness
of the interpolatory rule.) As in (i), $\omega_t=\frac4N\bigl(\frac\pi2\sin\vartheta_t+\tau_t\bigr)$ with $|\tau_t|\leq\frac1{2K+1}\leq\frac1{L-1}$.
For $t\leq L-2$ we have $\sin\vartheta_t\geq\sin\frac\pi N\geq\frac2N$, so $\frac1{L-1}\leq\frac32\sin\vartheta_t$ and
$\frac4N(\frac\pi2-\frac32)\sin\vartheta_t\leq w_t\leq\frac4N(\frac\pi2+\frac32)\sin\vartheta_t$; in particular $w_t>0$.
At $\vartheta_{L-1}=\pi$, $\cos2m\pi=1$ and $w_{L-1}=\frac{2}{N(2K+1)}>0$, with $w_{L-1}\leq\frac2{N(L-1)}$.
Let $h=\pi/N$ and let $C_{t,q}$ be the cell $\{|\vartheta-\vartheta_t|\leq h\}\cap\{\vartheta\leq\pi\}\times\{|\varphi-\varphi_q|\leq\pi/N\}$;
these cells tile the sphere, and have diameter at most $9/L$. For $t\leq L-2$,
$|C_{t,q}|=2\sin\vartheta_t\sin h\cdot\frac{2\pi}N\geq\frac{8\pi\sin\vartheta_t}{N^2}$, hence $\mathsf W\leq\frac{\pi+3}2|C_{t,q}|$;
for $t=L-1$, $|C_{L-1,q}|=(1-\cos h)\frac{2\pi}N\geq\frac{4\pi}{N^3}$ and $\mathsf W=w_{L-1}\frac{2\pi}N\leq\frac{4\pi}{N^2(L-1)}\leq3|C_{L-1,q}|$.
The conclusion follows as in (i).
\end{proof}

\begin{proposition}[Aliasing correction for the equiangular scheme]
\label{prop:eq_localization}
Consider either equiangular scheme of Lemma~\ref{lem:H1_equiangular}, with $S:=L$, and the aliasing correction
$\Delta_L(j,k;j',k')=\mathcal R_L[\psi_{j',k'}\overline{\psi_{j,k}}]$, where $\mathcal R_L[g]:=\sum_x\mathsf W(x)g(x)-\int_{\mathbb S^2}g$ is the quadrature remainder of the scheme (as in~\eqref{eq:Delta_as_remainder}).
Let $j\leq j'$, $\theta\in(0,1)$, $M\geq1$, let $\kappa=\kappa(M)$ be as in Lemma~\ref{lem:kernel}, put $B_L:=L-2^{j+1}$ and assume $B_L\geq c_02^{j'}$. Then
\begin{gather*}
|\Delta_L(j,k;j',k')|\leq C\,\varepsilon^{\mathrm{eq}}_{L,\theta}(j,j')\,\sqrt{\lambda_{j,k}\lambda_{j',k'}}\,4^{j}(1+2^jD(j,k;j',k'))^{-M},\\
\varepsilon^{\mathrm{eq}}_{L,\theta}(j,j'):=\sum_{i=0}^{\kappa}\sup_{t\geq\theta B_L/2^{j'}}|b^{(i)}(t)|,
\end{gather*}
with $C=C(M,b,c_0,\theta)$. Moreover $\Delta_L(j,k;j',k')=0$ whenever $L\geq2^{j+1}+2^{j'+1}-1$.
If the positive center weights at both levels satisfy the levelwise packing bound of Lemma~\ref{lem:packing}, then
$\|\Delta_L^{(j\to j')}\|_{\mathrm{op}}\leq C\,\varepsilon^{\mathrm{eq}}_{L,\theta}(j,j')$ with $M=3$, where $C$ also depends on the packing constant.
\end{proposition}

\begin{proof}
The proof is that of Theorem~\ref{thm:localization}\,(ii), with two changes.
\par\smallskip\noindent First, as in the proof of Lemma~\ref{lem:grid_exactness}, if $p,q$ are spherical polynomials with $\deg p+\deg q\leq L-1$, then
\begin{equation}\label{eq:low_exact_eq}
\mathcal R_L[p\bar q]=0:
\end{equation}
the azimuthal sum over the $2L-1$ equispaced longitudes kills all $m\neq m'$ because $|m-m'|\leq L-1<2L-1$, and
for $m=m'$ the colatitudinal factor is a polynomial of degree at most $L-1$ in $\cos\vartheta$, integrated exactly by
the colatitudinal rule $w_t$ of Lemma~\ref{lem:H1_equiangular} (Fej\'er's rule in part~(i)). Since $\deg\psi_{j,k}\leq2^{j+1}-1$, this already gives $\Delta_L=0$ for $L\geq2^{j+1}+2^{j'+1}-1$.
\par\smallskip\noindent Second, cut $\psi_{j',k'}$ at $B_L$ (with $\chi(\ell/B_L)$) instead of $B$: its low part has degree at most
$B_L-1$, and $(2^{j+1}-1)+(B_L-1)=L-2$, so~\eqref{eq:low_exact_eq} applies. The pointwise bound~\eqref{eq:pointwise_split} and the conclusion of the proof of~(ii) are unchanged, with (H1) provided by
Lemma~\ref{lem:H1_equiangular} and $L\geq B_L\geq c_02^{j'}$.
\emph{Operator norm.} Under the additional positivity and packing assumptions on the center weights, the weighted Schur argument~\eqref{eq:schur_test} applies to the entrywise bound with $M=3$ and gives the stated block-norm estimate (for $j>j'$ by transposition).
\end{proof}

\paragraph{The square Fej\'er grid.}
For the experiments in Section~\ref{sec:numerical} we retain the colatitudes and weights $w_t$
of Lemma~\ref{lem:H1_equiangular}\,(i) and take $\varphi_q=2\pi q/L$, $0\leq q<L$,
with $\mathsf W(x_{t,q})=2\pi w_t/L$.
Lemma~\ref{lem:H1_equiangular}\,(i) and Proposition~\ref{prop:eq_localization} still apply.
Indeed, taking cells of longitude width $2\pi/L$ leaves the ratio of weight to cell area unchanged
and gives diameter at most $3\pi/L$, which proves \textup{(H1)} as in the proof of Lemma~\ref{lem:H1_equiangular}.
For~\eqref{eq:low_exact_eq}, all nonzero shifts satisfy $0<|m-m'|\leq L-1<L$,
so the sum over the $L$ longitudes still vanishes.

\begin{corollary}[Sharp threshold for direct equiangular quadrature]\label{cor:eq_sharp}
Let $L\geq2$ and consider either rule of Lemma~\ref{lem:H1_equiangular} or the square Fej\'er rule above.
Let $j,j'\geq0$, assume $b>0$ on $[1,2)$ and suppose the center cubatures are positive and
exact through degrees $2L_j$ and $2L_{j'}$, respectively. Then
\[
  \Delta_L^{(j\to j')}=0
  \quad\Longleftrightarrow\quad
  L>L_j+L_{j'}
  \quad\Longleftrightarrow\quad
  L\geq2^{j+1}+2^{j'+1}-1 .
\]
\end{corollary}

\begin{proof}
Sufficiency follows from~\eqref{eq:low_exact_eq}. Set $N=L_j+L_{j'}$ and suppose $L\leq N$.
Every integer $d$ with $N/2<d\leq N$ is a sum $\ell+\ell'$ with
$2^j\leq\ell\leq L_j$ and $2^{j'}\leq\ell'\leq L_{j'}$, since $2^j+2^{j'}=N/2+1$.
Both window factors are positive. By Proposition~\ref{prop:isometric_reduction} it suffices to find
one such pair and orders $m,m'$ for which quadrature fails.
Write $R$ for the number of longitudes.

If $R\leq N$, take $d=R\lfloor N/R\rfloor$. Then $d>N/2$, since otherwise $2d$ would be
a larger multiple of $R$ still bounded by $N$. For $m=-\ell$ and $m'=\ell'$,
\[
  \overline{Y_{\ell,-\ell}}Y_{\ell',\ell'}
    =c\,(\sin\vartheta)^d e^{id\varphi},\qquad c\neq0 .
\]
The integral is zero. Every sampled phase is one, and the positive weights and the presence
of an interior colatitude give a nonzero quadrature sum.

If $R>N$, then $R=2L-1$ and $N/2<L\leq N$. Take the least even $d\geq L$,
which is at most $N$ since $N$ is even. For $m=m'=0$ the product is proportional to
$P_\ell P_{\ell'}$, an even polynomial of degree $d$ in $x=\cos\vartheta$.
It is a nonzero multiple of the Chebyshev polynomial $T_d(x)=\cos(d\vartheta)$ plus a polynomial of degree
at most $d-2\leq L-1$, integrated exactly. Yet $\int_{-1}^1T_d(x)\,dx=2/(1-d^2)<0$.
At the Fej\'er nodes $T_d$ equals zero for even $L$ and $-T_{L-1}$ for odd $L$,
so its quadrature sum is zero or positive. At the nodes of Lemma~\ref{lem:H1_equiangular}\,(ii),
$T_d=-T_{2L-1-d}$, whose sum is zero by exactness for odd polynomials of degree below $L$.
Thus both rules fail on this pair.
\end{proof}

\subsection{Exactness and the sampling budget}\label{app:discrepancy}

\begin{figure}[!htbp]
    \centering
    \includegraphics[width=0.72\textwidth]{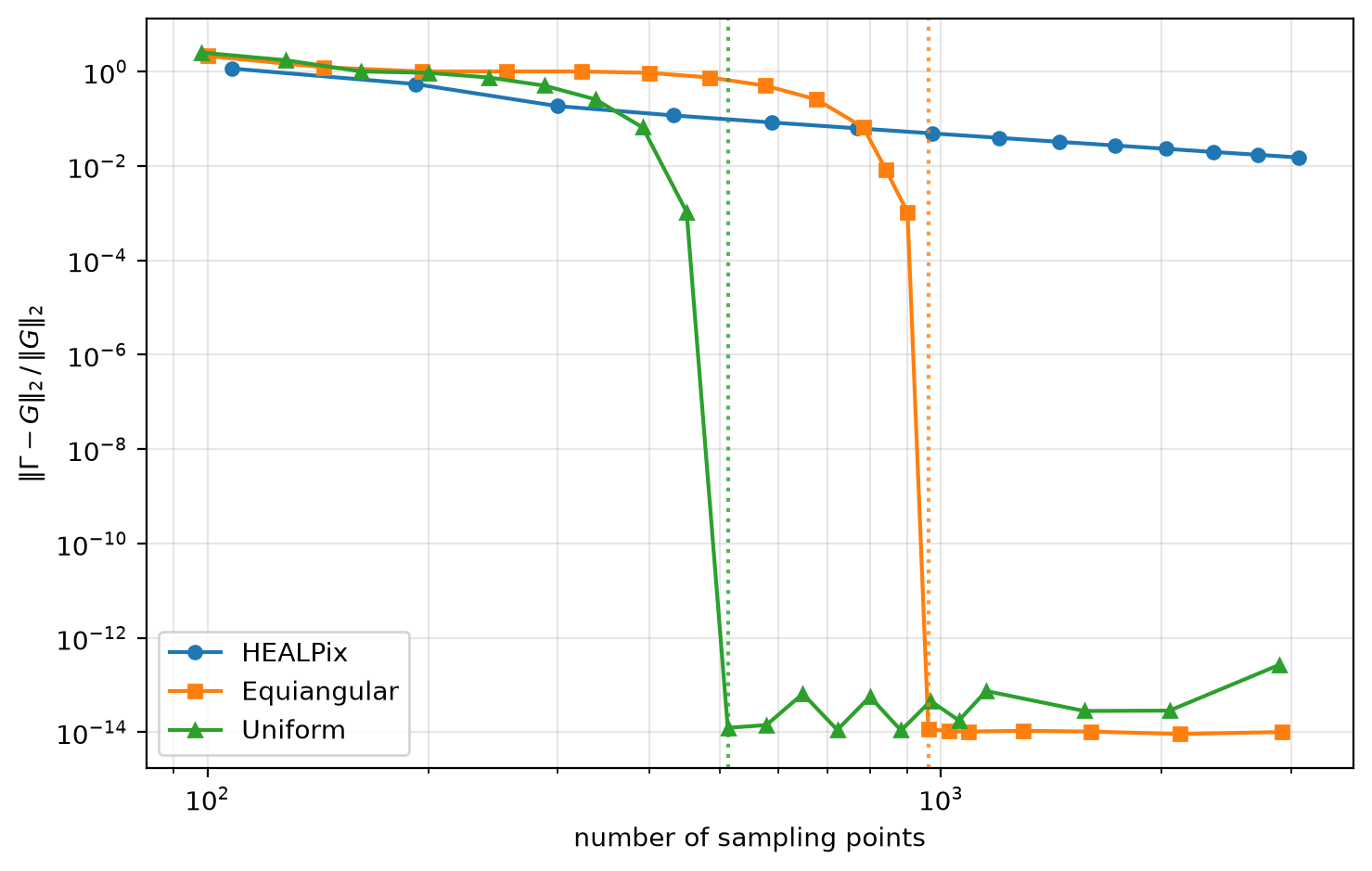}
 \caption{
Relative spectral discrepancy $\|\Gamma-G\|_2/\|G\|_2$ between the Gram matrices for $0\leq j\leq3$ as a function of the number of sampling
points, for HEALPix ($N_{\mathrm{side}}=3,\dots,16$), the equiangular scheme ($L^2$ points) and the uniform grid
($Q=S$, $2S^2$ points). The dotted lines mark the thresholds for $\Gamma=G$ at $S=16$ ($512$ points, uniform) and $L=31$
($961$ points, equiangular). Values at rounding level are drawn at machine precision.}
    \label{fig:alias_free_threshold}
\end{figure}

Figure~\ref{fig:alias_free_threshold} uses the centers and sampling rules of Section~\ref{sec:numerical} with $J=3$.
For the uniform and equiangular systems, the exact center cubatures give $\|G\|_2=1$ by Remark~\ref{rem:tightness}.
For a nonzero field supported on $1\leq\ell\leq 2^J$, the coefficients above $J$ vanish, so~\eqref{eq:needlet_aliasing_error} gives
$\|\widetilde{\boldsymbol\beta}-\boldsymbol\beta\|_2/\|\boldsymbol\beta\|_2\leq\|\Gamma-G\|_2$
on levels $0\leq j\leq J$. The bound need not be attained since these coefficient vectors lie in a proper subspace.

For centers selected on $\mathcal G_{16,16}$, the discrepancy drops from $1.05\cdot10^{-3}$ at $S=Q=15$ ($450$ points) to rounding level ($10^{-14}$) at $S=Q=16$.
At this threshold, products through degree $2L_J=30$ are integrated exactly and recovery holds through $\ell_{\max}=15$ (Lemma~\ref{lem:grid_exactness} and Theorem~\ref{thm:bandlimited_recovery}).
For a field of degree at most $8$, the products with needlets through level $3$ have degree at most $23$. Thus $S=Q=12$ already gives exact coefficients by Remark~\ref{rem:bandlimited_sharp}(d), even though block $(3,3)$ is nonzero by Theorem~\ref{thm:two_sided}\,(iii).

On the square Fej\'er grid, the same drop occurs between $L=30$ ($900$ points) and $L=31$, the first resolution giving a zero block $(3,3)$ by Corollary~\ref{cor:eq_sharp}.
For $L=2S$ and $S=15,14,13$, the two discrepancies agree to the precision shown with the $(3,3)$ norms in Figure~\ref{fig:two_sided} ($1.05\cdot10^{-3}$, $6.50\cdot10^{-2}$ and $0.256$).
The equiangular grid uses twice as many points (Section~\ref{subsec:equiangular}).

HEALPix gives the smallest discrepancy only up to about $350$ points, where all three discrepancies exceed $10^{-1}$.
For $N_{\mathrm{side}}\geq8$ the observed decay is approximately $N_{\mathrm{side}}^{-2}$, with a discrepancy of $1.5\cdot10^{-2}$ at $3072$ points. The level-zero block remains nonzero even with pixel centers (Remark~\ref{rem:healpix_open}).

\subsection{Decomposition of the discrete coupling}\label{app:decomposition}

For Theorem~\ref{thm:final_needlet_coupling}\,(a) we computed $\Gamma_{S,Q}$ directly and by grouping~\eqref{eq:Gamma_harmonic} into zero-shift, secondary and primary terms using Section~\ref{subsec:harmonic_aliasing}.
The centers and weights for levels $0\leq j\leq4$ are constructed on $\mathcal G_{32,32}$ as in Section~\ref{sec:numerical}.
This keeps the needlet system fixed while allowing source levels $j'>J_N$ on the fourteen sampling grids with $S\in\{12,16,20\}$, $6\leq Q\leq32$ and $J_N\in\{2,3\}$. The target levels satisfy $j\leq J_N$.

\begin{figure}[!htbp]
\centering
\includegraphics[width=\textwidth]{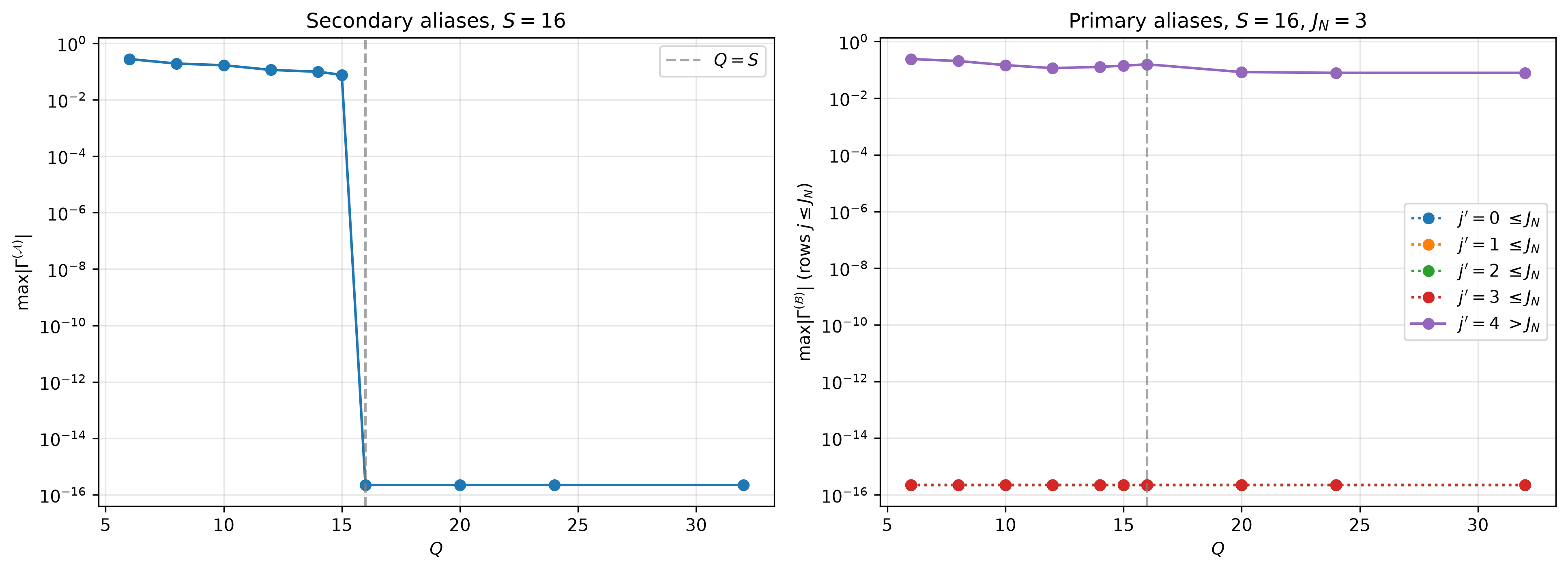}
\caption{Largest absolute entries of the secondary (left) and primary (right) contributions in Theorem~\ref{thm:final_needlet_coupling} for $S=16$, $j\leq J_N=3$.
The right panel separates $j'\leq J_N$ (dotted lines) from $j'=4$.
Centers and weights are from Proposition~\ref{prop:nested_positive} on $\mathcal G_{32,32}$. Exact zeros are drawn at machine precision.}
\label{fig:structure_Q}
\end{figure}

The coefficients $I_{S,Q}$ that the selection rules of Section~\ref{subsec:harmonic_aliasing} set to zero (those with
$m'-m\notin2Q\mathbb Z$, with $\ell+\ell'$ odd, or with $r=0$ and $s\neq0$ in the exactness region) are below
$2\cdot10^{-14}$ in modulus. On every grid, $\Gamma^{(0)}_{S,Q}$ coincides with $G$ up to $6\cdot10^{-15}$, and the directly
computed $\Gamma_{S,Q}$ coincides with $\Gamma^{(0)}_{S,Q}+\Gamma^{(\mathcal A)}_{S,Q}+\Gamma^{(\mathcal B)}_{S,Q}$ up to
$4\cdot10^{-14}$, the largest entry of $G$ being $0.67$. For $(S,Q)=(16,10)$ and $(12,8)$, where all three components are
present, no block $(j,j')$ of any of them is nonzero (above $10^{-12}$) outside the corresponding set $\mathcal H_0(j)$,
$\mathcal H_{\mathcal A}(j,S)$ or $\mathcal H_{\mathcal B}(j,S)$ of~\eqref{eq:support_conditions}.

Figure~\ref{fig:structure_Q} illustrates parts~(b) and~(c) of Theorem~\ref{thm:final_needlet_coupling} for $S=16$, $J_N=3$.
For $Q<S$ the secondary aliases are of order $10^{-1}$; for $Q\ge S$ no harmonic pair belongs to their class, and,
correspondingly, the block of the directly computed $\Delta_{S,Q}$ on the levels $j,j'\le J_N$, which equals
$\Gamma^{(\mathcal A)}_{S,Q}$ there by part~(c), drops from $2.7\cdot10^{-5}$ at $Q=15$ to below $10^{-14}$ at $Q=16$.
The primary aliases vanish identically on the levels $j'\le J_N$, for every $Q$, whereas through the level $j'=4>J_N$ they
range between $0.11$ and $0.24$ for $Q\le16$ and settle at $0.078$ for $Q\ge24$. A term with $r\neq0$ requires
$2|r|Q=|m'-m|\le\ell+\ell'\le L_3+L_4=46$, so for $Q\ge24$ only the term $r=0$ is left: it is produced by the
Gauss--Legendre rule alone, and no refinement of the longitudinal sampling removes it.
On the grid $(S,Q)=(12,8)$ the secondary aliases are of order $10^{-1}$, while the block of $\Delta_{S,Q}$ on the levels
$j,j'\le J_N=2$ is at rounding level: there, all the secondary aliases couple the target levels with the levels $j'>J_N$.
\clearpage
\section{Proofs of auxiliary estimates}\label{app:auxiliary}
\setcounter{equation}{0}
\renewcommand{\theequation}{\thesection.\arabic{equation}}
\renewcommand{\theHequation}{appendix.\thesection.\arabic{equation}}

\subsection{Exactness, packing and regularity of the grid weights}\label{app:grid}

\begin{proof}[Proof of Lemma~\ref{lem:grid_exactness}]
By linearity it suffices to take $f=Y_{\ell,m}$ and $g=Y_{\ell',m'}$ with $\ell+\ell'\leq\deg f+\deg g$. The sum factorizes into a longitudinal and a latitudinal sum.
The longitudinal one is $\frac{2\pi}{2Q}\sum_qe^{i(m-m')\varphi_q}$, which equals $2\pi\delta_{m,m'}$ by~\eqref{eq:phase_cancel}, because $|m-m'|\leq\ell+\ell'<2Q$.
For $m=m'$ the latitudinal factor is $(1-t^2)^{|m|}$ times a polynomial of degree $\ell+\ell'-2|m|$ in $t=\cos\vartheta$, that is, a polynomial of degree $\ell+\ell'\leq2S-1$,
which the Gauss--Legendre rule integrates exactly. Hence the discrete sum coincides with the integral.
\end{proof}

\begin{proof}[Proof of Lemma~\ref{lem:packing}]
Let
\begin{equation*}
K_n(t)=\sum_{\ell\leq n}\frac{2\ell+1}{4\pi}P_\ell(t)
\end{equation*}
be the reproducing kernel of polynomials of degree at most $n$,
so that $\int K_n(x\cdot\eta)^2dx=K_n(1)=\frac{(n+1)^2}{4\pi}$, and $|K_n|\leq K_n(1)$.
As a trigonometric polynomial of degree $n$ in $\vartheta=\arccos t$, Bernstein's inequality gives
$K_n(\cos\vartheta)\geq K_n(1)(1-n\vartheta)\geq\frac12K_n(1)$ for $\vartheta\leq\frac1{2n}$.
Hence $P_\eta(x):=4K_n(x\cdot\eta)^2/K_n(1)^2$ is a nonnegative polynomial of degree $2n$, with $P_\eta\geq1$ on
$B(\eta,\frac1{2n})$ and $\int P_\eta=4/K_n(1)=16\pi/(n+1)^2$. By positivity and exactness,
\begin{equation*}
\sum_{\xi_k\in B(\eta,1/(2n))}\lambda_k\leq\sum_k\lambda_kP_\eta(\xi_k)=\int_{\mathbb S^2}P_\eta\,dx=\frac{16\pi}{(n+1)^2}.
\end{equation*}
A maximal $\frac1{2n}$-separated subset of $B(\xi,r)$ has at most $C(1+rn)^2$ points (disjoint balls of radius
$\frac1{4n}$ inside $B(\xi,r+\frac1{4n})$), and the balls of radius $\frac1{2n}$ around them cover $B(\xi,r)$. Summing,
the mass of $B(\xi,r)$ is at most $C(1+rn)^2(n+1)^{-2}\leq C(r^2+n^{-2})$.
\end{proof}

\begin{proof}[Proof of Lemma~\ref{lem:H1}]
Put $s:=\min(S,Q)$. For $s=1$ the claim is trivial, since $\sum_x\mathsf W(x)=4\pi$. Let $s\geq2$.
By Lemma~\ref{lem:grid_exactness} (with $g\equiv1$) the positive weights $\mathsf W$ integrate exactly all spherical polynomials of degree at most $2s-1$, hence of degree at most $2n$ with $n:=s-1\geq1$.
Lemma~\ref{lem:packing} then gives $\sum_{x\in B(\xi,r)}\mathsf W(x)\leq C\,(r^2+n^{-2})$, and $n^{-1}\leq2/s$.
\end{proof}

\subsection{Integrability and localization of kernels}\label{app:kernels}

\begin{proof}[Proof of Lemma~\ref{lem:integrability}]
(a) Split $\mathbb{S}^2$ into $A_0=\{d<2^{-J}\}$ and the annuli
$A_i=\{2^{i-1-J}\leq d<2^{i-J}\}$, $i\geq1$. Since $S^{-1}\leq 2^{-J}/c_0
\leq2^{i-J}/c_0$, one has $\mu(A_i)\leq C_W(1+c_0^{-1})^24^{i-J}$, while the
integrand is at most $2^{-(i-1)M}$ on $A_i$. Hence the integral is at most
$C4^{-J}\bigl(1+\sum_{i\geq1}4^i2^{-(i-1)M}\bigr)$, which is finite
because $M>2$.

(b) If $D=0$ this is~(a) with exponent $M+2$. Let $D>0$.
On $\{d(x,\xi)\geq D/2\}$, the first factor is at most
$C(1+2^jD)^{-M-2}$, and the integral of the second factor is at most
$C2^{-2j'}$ by~(a) with exponent $M+2>2$.
On $\{d(x,\xi)<D/2\}$ one has $d(x,\xi')>D/2$, so the second factor is at most
$C(1+2^{j'}D)^{-M-2}$, while
$\mu(B(\xi,D/2))\leq C(D^2+2^{-2j'})$ by the assumption on $\mu$ and
$S^{-1}\leq 2^{-j'}/c_0$.
The contribution of this region is therefore at most
$C2^{-2j'}(1+2^{j'}D)^{-M-2}\bigl((2^{j'}D)^2+1\bigr)
\leq C2^{-2j'}(1+2^{j'}D)^{-M}\leq C2^{-2j'}(1+2^jD)^{-M}$.
\end{proof}

\begin{proof}[Proof of Lemma~\ref{lem:kernel_sum}]
Split $\mathbb S^2$ into $A_0=\{d<\rho\}$ and $A_i=\{2^{i-1}\rho\leq d<2^i\rho\}$, $i\geq1$. Then
\begin{equation*}
\mu(A_0)\leq C_W(\rho+\eta)^2,\qquad
\mu(A_i)\leq C_W(2^i\rho+\eta)^2\leq4^iC_W(\rho+\eta)^2,
\end{equation*}
while the integrand is at most $2^{-(i-1)M}$ on $A_i$.
Hence
\begin{equation*}
\int_{\mathbb S^2}\bigl(1+\rho^{-1}d(x,\xi)\bigr)^{-M}d\mu(x)\leq C_W(\rho+\eta)^2\Bigl(1+\sum_{i\geq1}4^i2^{-(i-1)M}\Bigr),
\end{equation*}
and the series converges for $M>2$.
For the Lebesgue measure one uses $|B(\xi,r)|\leq\pi r^2$ and the same computation with $\eta=0$.
\end{proof}

\begin{proof}[Proof of Lemma~\ref{lem:kernel}]
The estimate is of the type of \cite[Theorem~3.5]{npw1} (see also~\cite[Theorem~3.2]{wlsw17}); we give a self-contained proof, which makes the linear dependence on $\|m\|_{C^\kappa}$ explicit and yields the decay exponent $\kappa\geq M+2$.
Write $n=2^J$, $h=1/n$, $k=\kappa/2$ and, for a finitely supported sequence $a=(a_\ell)_{\ell\geq0}$, $\mathcal K[a](t):=\sum_\ell a_\ell\frac{2\ell+1}{4\pi}P_\ell(t)$, $t\in[-1,1]$.
We bound $\mathcal K[a](\cos\theta)$, $\theta=d(x,\xi)$, for $a_\ell=m(\ell/n)$. We may assume $n\geq16k$: for $n<16k$ the bound is trivial, because $|P_\ell|\leq1$, the sum has at most $8n+1$ terms, and $(1+n\theta)^{M+2}\leq(1+16k\pi)^{M+2}$.

\par\smallskip\noindent Let us first derive an identity for $(1-t)\,\mathcal K[a]$.
Legendre's recurrence $(2\ell+1)\,tP_\ell=(\ell+1)P_{\ell+1}+\ell P_{\ell-1}$ ($P_{-1}:=0$) and a shift of the summation index give $t\,\mathcal K[a]=\mathcal K[a^\sharp]$ with $a^\sharp_\ell=\frac{\ell a_{\ell-1}+(\ell+1)a_{\ell+1}}{2\ell+1}$ ($a_{-1}:=0$). Hence $(1-t)\,\mathcal K[a]=\mathcal K[\mathcal La]$, where
\begin{equation}\label{eq:kernel_identity}
(\mathcal La)_\ell:=a_\ell-a^\sharp_\ell=\frac{\ell\,(a_\ell-a_{\ell-1})-(\ell+1)\,(a_{\ell+1}-a_\ell)}{2\ell+1},
\qquad\text{and so}\qquad
(1-t)^k\,\mathcal K[a]=\mathcal K[\mathcal L^ka].
\end{equation}

\par\smallskip\noindent Next we show that $\mathcal L$ gains a factor $h^2$ on smooth symbols.
Let $0<h\leq\frac1{16}$ and let $f\in C^r(\mathbb R)$, $r\geq2$, be supported in $[\frac3{16},5]$. For $x>0$ put
\[
(\mathcal L_hf)(x):=\frac{x\,\bigl(f(x)-f(x-h)\bigr)-(x+h)\,\bigl(f(x+h)-f(x)\bigr)}{2x+h},
\]
and $\mathcal L_hf:=0$ on $(-\infty,0]$. If $a_\ell=f(\ell/n)$, then $(\mathcal La)_\ell=(\mathcal L_hf)(\ell/n)$ by~\eqref{eq:kernel_identity}.
Writing $f(x)-f(x-h)=h\,\partial^-\!f(x)$ with $\partial^-\!f(x):=\int_0^1f'(x-sh)\,ds$, and $g(x):=x\,\partial^-\!f(x)$, one finds
\[
(\mathcal L_hf)(x)=-\,\frac{h^2}{2x+h}\int_0^1g'(x+sh)\,ds .
\]
Now $\|\partial^-\!f\|_{C^{r-1}}\leq\|f\|_{C^r}$, hence $\|g\|_{C^{r-1}}\leq C_r\|f\|_{C^r}$ since $f$ is supported in $[\frac3{16},5]$; the integral has $C^{r-2}$ norm at most $\|g\|_{C^{r-1}}$ and is supported in $[\frac18,6]$, where $2x+h\geq\frac14$ and $x\mapsto(2x+h)^{-1}$ has derivatives of every order bounded by constants depending only on the order.
Therefore
\begin{equation}\label{eq:L_gain}
\|\mathcal L_hf\|_{C^{r-2}}\leq c_r\,h^2\,\|f\|_{C^r},\qquad\operatorname{supp}\mathcal L_hf\subset\operatorname{supp}f+[-h,h],
\end{equation}
with $c_r$ depending only on $r$. Put $f_0:=m$ and $f_i:=h^{-2}\mathcal L_hf_{i-1}$, $1\leq i\leq k$. Since $n\geq16k$, the supports stay in $[\frac14-kh,4+kh]\subset[\frac3{16},5]$, and~\eqref{eq:L_gain} gives $f_i\in C^{2k-2i}$, so that $f_k$ is continuous and
\begin{equation}\label{eq:Lk_symbol}
\|f_k\|_\infty\leq C_k\|m\|_{C^{2k}},\qquad(\mathcal L^ka)_\ell=h^{2k}f_k(\ell/n).
\end{equation}

\par\smallskip\noindent We conclude by iterating the identity.
{\emergencystretch=3em By~\eqref{eq:Lk_symbol} and the support statement in~\eqref{eq:L_gain}, $(\mathcal L^ka)_\ell$ vanishes unless $\frac{3n}{16}\leq\ell\leq5n$, and $|(\mathcal L^ka)_\ell|\leq C\,n^{-2k}\|m\|_{C^{2k}}$ for all $\ell$.
Since $|P_\ell|\leq1$ and the sum has at most $5n$ terms with $2\ell+1\leq11n$, $|\mathcal K[\mathcal L^ka](t)|\leq C\,n^{2-2k}\|m\|_{C^{2k}}$.\par}
For $n\theta\geq1$, $1-\cos\theta=2\sin^2(\theta/2)\geq2\theta^2/\pi^2$ and~\eqref{eq:kernel_identity} give
\begin{align*}
|\mathcal K[a](\cos\theta)|&\leq\Bigl(\frac{\pi^2}2\Bigr)^k\theta^{-2k}\,\bigl|\mathcal K[\mathcal L^ka](\cos\theta)\bigr|\\
&\leq C\,n^2\,(n\theta)^{-\kappa}\,\|m\|_{C^{\kappa}}\leq C\,n^2\,(1+n\theta)^{-\kappa}\,\|m\|_{C^{\kappa}},
\end{align*}
while for $n\theta<1$ the trivial bound $|\mathcal K[a]|\leq C\,n^2\|m\|_\infty$ has the same form. Since $\kappa\geq M+2$, the lemma follows.
\end{proof}

\subsection{Operator norm of an aliasing block}\label{app:opnorm}

\begin{proof}[Proof of Corollary~\ref{cor:operator_norm}]
Write $\lambda_k=\lambda_{j,k}$, $\lambda'_{k'}=\lambda_{j',k'}$, $D=D(j,k;j',k')$.
By~\eqref{eq:aliasing_bound_lam} with $M=3$,
\begin{equation*}
|\Delta_{S,Q}(j,k;j',k')|\leq a_{kk'}:=C\varepsilon\sqrt{\lambda_k\lambda'_{k'}}\,4^{j}(1+2^jD)^{-3},
\qquad \varepsilon=\varepsilon_{S,\theta}(j,j').
\end{equation*}
By Lemma~\ref{lem:packing} at level $j'$ (and $4^{-j'}\leq4^{-j}$), the mass of $\{k':D<\rho\}$
is at most $C(\rho^2+4^{-j})$. Splitting into $\{D<2^{-j}\}$ and the annuli $2^{i-1-j}\leq D<2^{i-j}$, $i\geq1$,
on which $(1+2^jD)^{-3}\leq2^{3-3i}$ and the mass is at most $C4^{i}4^{-j}$, we get
\begin{equation*}
\sum_{k'}\lambda'_{k'}(1+2^jD)^{-3}\leq C4^{-j}\sum_{i\geq0}2^{-i}\leq C4^{-j};
\end{equation*}
the same holds for $\sum_k\lambda_k(1+2^jD)^{-3}$, using the lemma at level $j$.
Hence, with the positive vectors $p_k=\sqrt{\lambda_k}$ and $q_{k'}=\sqrt{\lambda'_{k'}}$,
\begin{equation}\label{eq:schur_test}
\sum_{k'}a_{kk'}q_{k'}=C\varepsilon\,4^j\sqrt{\lambda_k}\sum_{k'}\lambda'_{k'}(1+2^jD)^{-3}\leq C\varepsilon\,p_k,
\qquad
\sum_{k}a_{kk'}p_{k}\leq C\varepsilon\,q_{k'}.
\end{equation}
{\emergencystretch=3em Schur's test with weights $p,q$ gives $\|(a_{kk'})\|_{\ell^2\to\ell^2}\leq C\varepsilon$, which
bounds $\|\Delta^{(j\to j')}_{S,Q}\|_{\mathrm{op}}$ since
$|\Delta_{S,Q}(j,k;j',k')|\leq a_{kk'}$ entrywise.\par}
\end{proof}

\subsection{Gauss--Legendre remainder at degree \texorpdfstring{$2S$}{2S}}\label{app:GL}

\begin{proof}[Proof of Lemma~\ref{lem:GL_remainder}]
(a) The nodes $t_p$ are the zeros of the monic Legendre polynomial $\pi_S=P_S/c_S$, where $c_n=\binom{2n}{n}2^{-n}=2^n\omega_n$ is the leading coefficient of $P_n$, and
\begin{equation*}
\|\pi_S\|_{L^2(-1,1)}^2=\frac{2}{(2S+1)\,c_S^2}.
\end{equation*}
Write a polynomial $f$ of degree $2S$ as $f=q\pi_S+r$ with $\deg q=S$ and $\deg r<S$. The rule is exact on $r$ and gives $0$ on $q\pi_S$. Since $\pi_S$ is orthogonal to the polynomials of degree less than $S$,
\begin{equation*}
\mathsf r_S[f]=-\int_{-1}^1q\,\pi_S\,dt=-\operatorname{lc}(f)\,\|\pi_S\|_{L^2(-1,1)}^2 .
\end{equation*}
For $f=\widetilde P_\ell\widetilde P_{\ell'}$ with $\ell+\ell'=2S$,
\begin{equation*}
\operatorname{lc}(f)=\tfrac12\sqrt{(2\ell+1)(2\ell'+1)}\,c_\ell c_{\ell'},
\qquad
\frac{c_\ell c_{\ell'}}{c_S^2}=\frac{\omega_\ell\,\omega_{\ell'}}{\omega_S^2},
\end{equation*}
and this is the identity in~(a).
For the bound, $\omega_{n+1}/\omega_n=\frac{2n+1}{2n+2}$. Hence $u_n:=\pi(n+\frac12)\omega_n^2$ and $v_n:=\pi(n+\frac14)\omega_n^2$ satisfy
\begin{equation*}
\frac{u_{n+1}}{u_n}=1-\frac1{4(n+1)^2},
\qquad
\frac{v_{n+1}}{v_n}=1+\frac1{16(n+\frac14)(n+1)^2},
\end{equation*}
so $u_n$ decreases and $v_n$ increases; both tend to $1$ by Wallis' formula $\pi n\,\omega_n^2\to1$. Therefore, for all $n\geq0$,
\begin{equation}\label{eq:wallis_bounds}
\frac1{\pi(n+\frac12)}\leq\omega_n^2\leq\frac1{\pi(n+\frac14)},
\end{equation}
and
\begin{equation*}
\gamma_S(\ell,\ell')\geq\frac{2\sqrt{(\ell+\frac12)(\ell'+\frac12)}}{2S+1}\cdot\frac{S+\frac14}{\sqrt{(\ell+\frac12)(\ell'+\frac12)}}=\frac{S+\frac14}{S+\frac12}=1-\frac1{4S+2}.
\end{equation*}

(b) Since $\int P_{2S}=0$ and $\widetilde P_{2S}=\sqrt2\,\widetilde P_{2S}\widetilde P_0$, part~(a) with $(\ell,\ell')=(2S,0)$ gives
\begin{equation*}
\sum_pW_p\widetilde P_{2S}(t_p)=-\sqrt2\,\gamma_S(2S,0),
\qquad
\Bigl(\sum_pW_p\widetilde P_{2S}(t_p)\Bigr)^2=\frac{2(4S+1)\,\omega_{2S}^2}{(2S+1)^2\,\omega_S^4}.
\end{equation*}
By~\eqref{eq:wallis_bounds}, $\omega_{2S}^2\geq\frac{2}{\pi(4S+1)}$ and $\omega_S^4\leq\frac{16}{\pi^2(4S+1)^2}$, which give the first inequality; the second follows from $\frac{4S+1}{2S+1}\geq\frac53$.
\end{proof}

\subsection{Sampling spherical polynomials on the uniform grid}\label{app:mz}

\begin{proof}[Proof of Lemma~\ref{lem:MZ_shell}]
Write $Vf=(\sqrt{\mathsf W(x)}f(x))_{x\in\mathcal G_{S,Q}}$ and split $f=f_0+f_1$ orthogonally
at degree $S-1$. Lemma~\ref{lem:grid_exactness} gives $\|Vf_0\|_2=\|f_0\|_{L^2}$.
Choose $J\geq0$ with $2^{J-1}<S\leq2^J$ and fix a smooth multiplier $\tilde m$ supported in
$[1/4,4]$ and equal to one on $[1/2,2]$. Every degree $S\leq\ell\leq2S-1$ satisfies
$\tilde m(\ell/2^J)=1$. Thus the kernel
\[
 \Pi_J(t)=\sum_{\ell\geq0}\tilde m(\ell/2^J)\frac{2\ell+1}{4\pi}P_\ell(t)
\]
reproduces $f_1$. Lemma~\ref{lem:kernel} with $M=2$ gives
$|\Pi_J(x\cdot y)|\leq C4^J(1+2^Jd(x,y))^{-4}$.
Applying Lemma~\ref{lem:kernel_sum} first to surface measure and then to the sampling measure
with $\eta=1/S$ by Lemma~\ref{lem:H1}, we obtain
\[
 \sup_x\int_{\mathbb S^2}|\Pi_J(x\cdot y)|\,dy\leq C,\qquad
 \sup_y\sum_x\mathsf W(x)|\Pi_J(x\cdot y)|\leq C(1+2^J/S)^2\leq9C .
\]
Cauchy--Schwarz in the reproducing formula gives
$|f_1(x)|^2\leq C\int_{\mathbb S^2}|\Pi_J(x\cdot y)|\,|f_1(y)|^2\,dy$.
Summing with weights $\mathsf W(x)$ yields $\|Vf_1\|_2^2\leq C\|f_1\|_{L^2}^2$.
The triangle inequality and the orthogonality of $f_0,f_1$ now give the claim.
\end{proof}

\medskip\noindent\emph{A computable upper bound.}
For the comparison in Figure~\ref{fig:two_sided} we give a second bound that can be evaluated
without knowing $C_{\mathrm{MZ}}$. Under the assumptions of Theorem~\ref{thm:two_sided}\,(ii),
let $V_\ell$ be the restriction of the weighted sampling operator to harmonics of degree $\ell$ and put
$\Theta_\ell=\|V_\ell\|^2$, $\Theta_{\max}=\max_{\ell\in\Lambda_j\cup\Lambda_{j'}}\Theta_\ell$.
Then
\begin{equation}\label{eq:computable_block_bound}
 \|\Delta^{(j\to j')}\|\leq\Theta_{\max}\|U_S\|,\qquad
 (U_S)_{\ell\ell'}=b_\ell b'_{\ell'}\,\mathbf 1_{\{\ell+\ell'\geq2S\}} .
\end{equation}
Indeed, for distinct degrees $\|V_\ell^*V_{\ell'}\|\leq\sqrt{\Theta_\ell\Theta_{\ell'}}$.
For equal degrees, the addition theorem and $\sum_x\mathsf W(x)=4\pi$ give
$\operatorname{tr}(V_\ell^*V_\ell)=2\ell+1$, so $\Theta_\ell\geq1$ and
$\|V_\ell^*V_\ell-I\|\leq\Theta_\ell$.
By Lemma~\ref{lem:grid_exactness} the error vanishes when $\ell+\ell'<2S$.
Thus the norms of the degree blocks of $F_j E F_{j'}$ are bounded entrywise by $\Theta_{\max}U_S$,
with $E$ as in the proof of Theorem~\ref{thm:two_sided}.
Applying the triangle inequality to each block row and taking the Euclidean norm gives~\eqref{eq:computable_block_bound}
by Proposition~\ref{prop:isometric_reduction}.

The quantity $\|U_S\|$ can grow with $\nu$ even for the standard window.
For $n=2^j$, $j=j'\geq2$ and $S=3n/2$, restrict both indices to $[3n/2,7n/4]$.
Each entry of this square submatrix is at least $b^2(7/4)>0$, so testing on a constant vector gives
$\|U_S\|\geq(n/4+1)b^2(7/4)$. Here $\nu=n/2$, whereas the upper bound in
Theorem~\ref{thm:two_sided}\,(ii) is at most $C_{\mathrm{MZ}}$.

\subsection{Diagonal weights on the support of a matrix}\label{app:diag}

\begin{proof}[Proof of Lemma~\ref{lem:diag_weights}]
If $u=0$ the product vanishes. For $u>0$ and $t>0$, let $P_t$ and $Q_t$ project onto the coordinates
with $a_i>t$ and $b_k\leq u/t$, respectively. The support condition gives $P_tE=P_tEQ_t$.
Since $a_i^2=\int_0^{a_i}2t\,dt$, for every vector $v$ we have
\[
\begin{aligned}
 \|AEBv\|_2^2
 &=\int_0^\infty 2t\,\|P_t E Q_t Bv\|_2^2\,dt\\
 &\leq \|E\|_{\mathrm{op}}^2\int_0^\infty 2t\,\|Q_t Bv\|_2^2\,dt\\
 &=\|E\|_{\mathrm{op}}^2\sum_{k:b_k>0}b_k^2|v_k|^2
        \int_0^{u/b_k}2t\,dt
 \leq u^2\|E\|_{\mathrm{op}}^2\|v\|_2^2 .
\end{aligned}
\]
\end{proof}

\subsection{Explicit windows}\label{app:explicit_window}

\begin{proof}[Proof of Corollary~\ref{cor:explicit_window}]
Put $r=2^{j+1}-\ell$ and $r'=2^{j'+1}-\ell'$. The condition $\ell+\ell'\geq2S$ is equivalent to
$r+r'\leq2\nu$. All positive integer pairs in this range correspond to degrees in the two bands,
since $r,r'\leq2\nu-1<v_0\,2^{\min(j,j')}$.
Writing $H(r,r')=2^j/r+2^{j'}/r'$, we obtain from~\eqref{eq:window_edge}
\[
 a_1^2 e^{-c_2H(r,r')}\leq b_\ell b'_{\ell'}\leq a_2^2 e^{-c_1H(r,r')}.
\]
As $H$ decreases in each variable, its minimum over $r+r'\leq2\nu$ is attained on
$r+r'=2\nu$. Thus $\overline\varepsilon_S\leq a_2^2 e^{-c_1\varrho(\nu)}$, and a minimizing pair gives
$\underline\varepsilon_S\geq a_1^2 e^{-c_2\varrho(\nu)}$.
The bounds follow from Theorem~\ref{thm:two_sided}\,(i)--(ii).
Finally, Cauchy--Schwarz gives $(2^{j/2}+2^{j'/2})^2\leq H(r,r')(r+r')$.
For $j=j'$ the pair $r=r'=\nu$ attains equality.
\end{proof}

\subsection{Bias bound for band-limited fields}\label{app:ps_bias}

\begin{proof}[Proof of Corollary~\ref{cor:ps_bias}]
Let $\boldsymbol\beta_{\leq J}:=(\beta_{h,k})_{0\leq h\leq J,\,1\leq k\leq K_h}$.
The finite reconstruction gives
$\widetilde{\boldsymbol\beta}_j-\boldsymbol\beta_j=\Delta_{\mathcal X}^{(j;\leq J)}\boldsymbol\beta_{\leq J}$.
By Proposition~\ref{prop:ps_bias_exact} and the Parseval identity,
\[
\begin{aligned}
\mathbb E\bigl[\widehat{\widetilde C}_j^{\,N}\bigr]-\mathbb E\bigl[\widehat C_j^{\,N}\bigr]
&=\frac1{4\pi}\,\mathbb E\bigl\|\Delta_{\mathcal X}^{(j;\leq J)}\boldsymbol\beta_{\leq J}\bigr\|^2\\
&\leq\frac{\eta_{j,J}^2}{4\pi}\,\mathbb E\|\boldsymbol\beta_{\leq J}\|^2
=\sigma_T^2\eta_{j,J}^2.
\end{aligned}
\]
\end{proof}

\bibliographystyle{plainurl}
\bibliography{biblio}

\end{document}